\documentclass{aims_arxiv}
\usepackage{amssymb,amsmath,amsfonts,latexsym}
\usepackage{mathptmx}
\DeclareSymbolFont{cmepsfont}{OML}{cmm}{m}{it}
\DeclareMathSymbol{\epsilon}{\mathord}{cmepsfont}{"0F}
\usepackage{mathtools}
\usepackage{setspace}
\usepackage{algorithm}
\usepackage{algpseudocode}
\usepackage{tikz}
\usetikzlibrary{
  decorations.pathreplacing,
  arrows.meta,
  positioning,
  calc
}
\usepackage{multirow}
\usepackage{booktabs}
\usepackage{ltablex}

\usepackage{pdfpages}
\usepackage[]{hyperref}
\usepackage{dsfont}
\usepackage{graphicx}
\graphicspath{{./Figures1/}}
\usepackage{xcolor}
\newcommand{\bl}[1]{{\color{black}#1}}
\newenvironment{bluetext}{\par\begingroup\color{black}}{\par\endgroup}
\definecolor{nwgreen}{rgb}{0,0,0}
\newenvironment{greentext}{\par\begingroup}{\par\endgroup}
\usepackage{float}

\def\typeofarticle{}

\def\ppages{xxx--xxx}
\def\DOI{10.3934/math.2024xxx}

\usepackage{calrsfs}
\DeclareMathAlphabet{\pazocal}{OMS}{zplm}{m}{n}
\numberwithin{equation}{section}

\makeatletter
\renewcommand{\@biblabel}[1]{#1\hfill \hspace{-0.2cm}}
\makeatother
\allowdisplaybreaks

\newtheorem{theorem}{Theorem}{\bfseries}{\itshape}
\newtheorem{corollary}[theorem]{Corollary}{\bfseries}{\itshape}
\newtheorem{lemma}[theorem]{Lemma}{\bfseries}{\itshape}
\newtheorem{proposition}[theorem]{Proposition}{\bfseries}{\itshape}
\newtheorem{definition}[theorem]{Definition}{\bfseries}{\itshape}
\newtheorem{remark}[theorem]{Remark}{\bfseries}{\upshape}
\newtheorem{assumption}[theorem]{Assumption}{\bfseries}{\itshape}
\counterwithin{theorem}{section}

\numberwithin{table}{section}
\numberwithin{figure}{section}

\def \1{{\bf 1}}
\def \0{{\bf 0}}

\renewcommand{\paragraph}[1]{{\smallskip\noindent\textbf{#1.}}}

\renewcommand{\top}{\prime}

\definecolor{myred}{rgb}{0.9,0,0}
\definecolor{mygreen}{rgb}{0,0.7,0}
\definecolor{myblue}{rgb}{0.2,0,0.8}
\definecolor{orange}{rgb}{1,0.6,0}
\definecolor{olive}{rgb}{0.5,0.5,0}  
\definecolor{mylila}{rgb}{0.8,0.5,0.2}

\begin{document}
	
	\title{\bl{Optimal Quantization for the Cost-Optimal Control of a Photovoltaic-Based Microgrid under Uncertainty}}
	\author{%
	Paul Honore Takam \affil{1}
	Kessel Wilson Mbouche Nzali \affil{2,3}
}

\shortauthors{ P. H. Takam, K. W. Mbouche Nzali}

\address{%
	\addr{\affilnum{1}}{Brandenburg University of Technology Cottbus-Senftenberg, Institute of Mathematics, P.O. Box 101344, 03013 Cottbus, Germany; }
	\addr{\affilnum{2}}{African Institute of Mathematical Sciences (AIMS), P.O. Box 608 Limbe, Cameroon; }
	\addr{\affilnum{3}}{University of Luxembourg, Kirchberg Campus, 6 Rue Richard Coudenhove-Kalergi, 1359 Kirchberg, Luxembourg}}
\corraddr{paulhonoret@gmail.com}

\begin{abstract}
We investigate the cost-optimal management of a photovoltaic-based microgrid with battery storage that is connected to the main grid. Photovoltaic production, household demand and electricity price are modelled by Ornstein--Uhlenbeck-type processes with deterministic seasonal components calibrated on real data. The battery state-of-charge (SoC) is described by an ODE with self-discharge and  state-dependent efficiencies, for which we derive an exact energy-content time-stepping scheme. The stochastic optimal control problem is discretized in time into a finite-horizon Markov decision process whose Bellman equation is solved by backward recursion. The conditional expectations are approximated by a classical Markov chain scheme and by optimal quantization of the Gaussian noise. We establish invariance and well-posedness of the discrete problem, prove a bound on the total approximation error, and analyse numerically the convergence of the quantization scheme for up to $N_q=1000$ quantization points, using the Markov chain scheme and an independent Monte Carlo evaluation of the computed policies as references. The numerical results describe the value function and the optimal decision rule in winter and summer. They quantify the individual error sources.  For $N_q\ge100$, the value function of quantization is within about $1\%$ of the Markov chain benchmark, and below $0.25\%$ for $N_q=1000$. The policy cost is identical. The interpolation in the battery SoC, the terminal cost and the model assumptions are more important error sources than the quantization error.
\end{abstract}

\keywords{
	{Renewable energy, Photovoltaic microgrid, Battery storage, Stochastic optimal control, Markov decision process, Dynamic programming, Optimal quantization, Error analysis}
	\\[1ex]
}
\maketitle

\section{Introduction}
\label{intro}
During the past decade, increasing attention has been paid to the environmental and economic costs of energy production, particularly its contribution to climate change~\cite{ipccAR6WG3SPM}. This has accelerated the transition from fossil-based systems toward renewable energy, which reduces greenhouse gas emissions while ensuring long-term energy sustainability. Renewable sources such as solar, hydro, and biomass are naturally replenished, enhance energy security by reducing dependence on imported fuels, and contribute to resource conservation~\cite{wang}. However, high renewable penetration introduces significant operational challenges. The variability and uncertainty of solar generation complicate energy planning and the balance between supply and demand, directly affecting reliability and economic performance. Consequently, advanced forecasting, optimization, and control strategies are required for the efficient management of modern energy systems.

In this work, we consider a microgrid operating under such uncertainties, as illustrated in Fig.~\ref{figmicro}, where electricity is produced by photovoltaic (PV) panels to meet a stochastic demand. Mismatches between local generation and demand are addressed through a battery storage system and energy exchange with the main grid, while stochastic electricity prices add another layer of uncertainty. The system manager must decide sequentially on battery charging and discharging while ensuring that demand is always satisfied. This leads to a finite-horizon stochastic optimal control problem aimed at minimizing the expected total operating cost, including energy trading costs and battery degradation. This continuous-time problem admits no closed-form solution, and standard numerical methods suffer from the curse of dimensionality. We therefore adopt a discrete-time approximation, which transforms the problem into a Markov decision process (MDP) amenable to dynamic programming. The state has dimension three in the numerical experiments (battery state of charge (SoC), PV latent factor, demand), and four in the model when the price is stochastic.

In this work, we apply \emph{optimal quantization} to approximate the conditional expectations arising in the Bellman equation. Rather than relying solely on classical discretization or Monte Carlo methods, we approximate the distribution of the underlying Gaussian noise by a finite set of optimally selected representative points. We compare this approach with a classical Markov chain scheme, which serves as benchmark. {Our objective is not to establish the computational superiority of quantization in the present setting. For independent noise components, the Markov chain scheme factorizes and is very cheap, see Section~\ref{subsec:complexity}. Rather, the purpose of this study is threefold: first, to provide an \emph{error analysis} for both schemes; second, to quantify the convergence of the quantization scheme as the number $N_q$ of quantization points increases up to $1000$; and third, to document when quantization is the method of choice, that is, for correlated or higher-dimensional noise, described in Section~\ref{sec:conclusion}.}

\paragraph{Literature review}
A microgrid is a small network of loads and energy resources controlled by an energy management system~\cite{heymann2016stochastic}. The concept was introduced in the 2000s by Lasseter~\cite{lasseter2002microgrids}, and Tabatabaei et al.~\cite{tabatabaei2019microgrid} later examined energy storage strategies and optimal control applications in this context. Further works address the technical challenges of integrating renewable energy sources into microgrids~\cite{khorasany2021microgrids,takam2025stochastic}. The need for cost-optimal management under uncertainty has motivated the use of stochastic optimal control theory~\cite{khodabakhsh2016optimal,kriett2012optimal,takam2025cost}, including storage control under a changing economic environment and partial information~\cite{shardin}. For instance, Pacaud et al.~\cite{pacaud2018stochastic} determined optimal charging and discharging policies for the battery of a domestic microgrid equipped with photovoltaic panels. Optimal management of stored energy can further improve financial performance by exploiting price fluctuations in electricity markets~\cite{lindholm2017mean}.
\\
Stochastic control has evolved as a central field in applied mathematics, economics, engineering, and finance. Detailed treatments are provided by Pham~\cite{PhamHuyen}, with an emphasis on applications in mathematical finance, and by Fleming and Soner~\cite{Flemingandsunner}, who develop the analytic formulation of continuous-time control based on viscosity solutions of HJB equations, a tool for problems where classical differentiability fails. The core of optimal control theory lies in dynamic programming, introduced by Bellman~\cite{bellman1958dynamic}, which solves decision problems recursively through the Bellman equation; its theoretical foundations and algorithmic implementations are treated by Bertsekas~\cite{bertsekas1995dynamic}. The computational demands of dynamic programming in high-dimensional spaces~\cite{denardo2012dynamic} make time discretization resulting in a Markov decision process a standard tool~\cite{bauerle2011markov}.

Markov decision processes emerged in the 1960s as a foundational framework for sequential decision-making under uncertainty~\cite{puterman1994markov}, in which outcomes depend on both the current action and probabilistic state transitions. This makes them highly relevant for microgrid energy management, where solar and wind generation introduce significant variability~\cite{virg}. MDPs represent microgrid operation through states, actions, transitions, and rewards. They yield control strategies that respond dynamically to demand fluctuations, weather conditions, and storage levels. These strategies reduce energy costs and enhance system reliability~\cite{bauerle2011markov,Jain,Xiong}. MDPs are often coupled with optimal quantization to facilitate numerical integration and reduce computational costs~\cite{mbouandi2025stochastic,pilling2024stochastic}.

\paragraph{Our contributions}
First, applied microgrid papers~\cite{Jain,khodabakhsh2016optimal,kriett2012optimal,pacaud2018stochastic,virg,Xiong} use stylized dynamics with illustrative parameters. Control textbooks, in turn, are agnostic to calibration. We couple the control formulation with a reproducible calibration. We use quantile regression for the PV envelope, least squares for the seasonalities, and autoregressive/maximum-likelihood fits for the Ornstein--Uhlenbeck parts. The calibration uses open data sets for PV production (Open Power System Data), household energy consumption and German wholesale electricity prices (Appendix~\ref{sec:calibration}). We also report where the calibration is weakly identified.
Second, numerical treatments of microgrid MDPs~\cite{Jain,virg,Xiong} rely on a single approximation of the conditional expectation, without benchmark. We compare a Markov chain scheme with optimal quantization~\cite{pages1998space}, provide an error bound in Section~\ref{subsec:erroranalysis} and a convergence study in $N_q$ against two references: the Markov chain scheme and an independent Monte Carlo evaluation of the computed policies in the exact discrete-time model.
Third, battery models in the microgrid control literature typically assume a constant round-trip efficiency, whereas the battery models reviewed in~\cite{parambat,temp} show that the efficiency is not always constant. Following~\cite{takam2025stochastic}, we use state-of-charge-dependent charging and discharging efficiencies and embed them through an \emph{exact energy-content time-stepping scheme} that is consistent with the terminal cost formulation (Sections~\ref{subsec:battery} and~\ref{Sec-contol-Discre}).

In summary, the contributions are: (i)~stochastic models and the discrete-time MDP together with invariance and well-posedness results; (ii)~a calibration of the models on open data sets; (iii)~two numerical schemes for the Bellman equation, a total-error bound and a numerical convergence analysis up to $N_q=1000$.

\paragraph{Organization of the paper}
The paper is organized as follows. Section~\ref{sec:mathematicalmodel} describes the microgrid and the control process and states the energy balance that ensures that the demand is met at all times. Section~\ref{sec:dynamicsstate} introduces the stochastic dynamics of the state variables, namely the PV production, the household demand, the electricity price and the battery SoC with self-discharge and SoC-dependent efficiencies, and the state and control constraints. Section~\ref{subsec:discretstochastic} discretizes time and introduces the transition operator, the state-dependent control constraints and the performance criterion, and derives the Bellman equation of the resulting MDP. Section~\ref{sec:numerical_bellman} presents the numerical solution of the Bellman equation: the state-space discretization, the Markov chain scheme, optimal quantization, the resulting backward algorithm, its complexity and a total error bound. Section~\ref{sec:numerical_results} reports the numerical results, that is, the value function and the optimal decision rule, the convergence of the quantization scheme, an error budget and sensitivity analysis, a comparison along simulated trajectories and the choice of the battery capacity. Section~\ref{sec:conclusion} summarizes the findings and discusses extensions. Appendix~\ref{sec:calibration} describes the calibration of the PV, demand and price models from open data sets, Appendix~\ref{appendix:TB} derives the battery transition, and Appendix~\ref{appendix:proofs} collects the proofs of the propositions and lemmas.

\section{Mathematical model of a microgrid}
\label{sec:mathematicalmodel}
This section develops the mathematical framework underlying the microgrid 
considered in this work. We begin, in Section~\ref{sec:microgridmodel}, by 
describing the structure of the microgrid and introducing the key variables 
governing its operation, namely the photovoltaic power production, the 
electricity demand, the battery state of charge, and the electricity price. 
We then formulate, in Section~\ref{sec:controlprocess}, the control process 
governing the energy flows between the production unit, the battery storage 
system, and the main utility grid, and establish the balance equation 
ensuring that demand is met at all times.
\subsection{Microgrid model and management}
\label{sec:microgridmodel}
\begin{figure}[h]
	\centering
	\includegraphics[width=17cm]{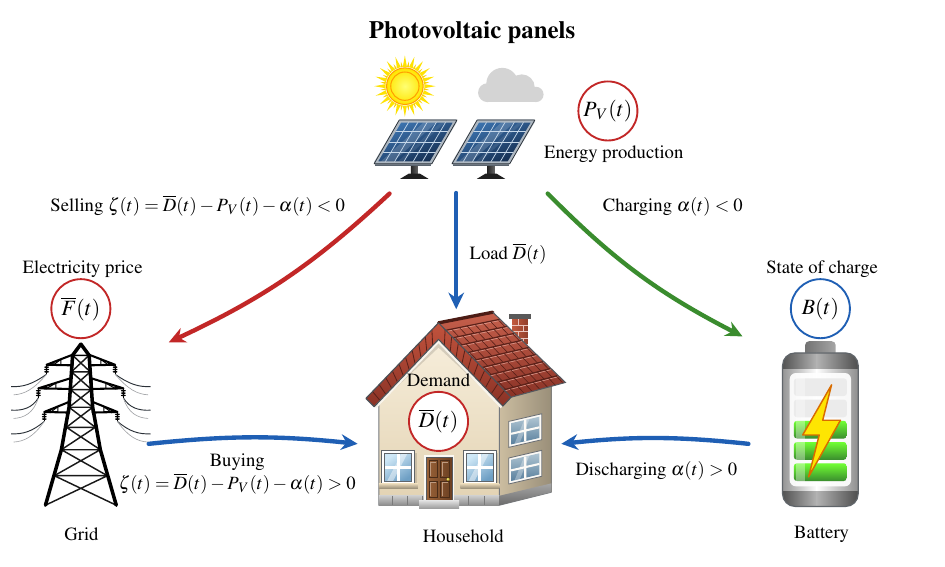}
	\caption{Microgrid model with photovoltaic (PV) generation, battery storage device, household demand and grid connection. The PV production and the battery supply the demand; the residual demand is imported from, or the surplus is fed into, the grid.}
	\label{figmicro}
\end{figure}

A microgrid is a localized energy system that incorporates an energy generation unit together with a storage device capable of supplying electricity to a structure while being able to operate independently from the main power grid. The microgrid considered in this work includes photovoltaic panels as the sole source of local electricity generation together with a battery storage system. The battery allows energy to be stored or withdrawn in order to balance electricity supply and demand. Due to the intermittent nature of photovoltaic generation, local production may not always satisfy the demand and periods of overproduction may also occur. For this reason, we assume that the microgrid is connected to the main utility grid, allowing electricity to be purchased when production is insufficient and sold during surplus periods. The overall structure of the considered system is illustrated in Figure~\ref{figmicro}. We work on a finite time horizon $[0,T]$, where $T>0$.

\noindent \textbf{Production.}
The electricity production is entirely ensured through photovoltaic panels. Since solar generation is strongly influenced by seasonal variations and random environmental conditions such as solar irradiation and cloudiness, we model the production by a stochastic process $P_V=(P_V(t))_{t\in[0,T]}$.
The parameters governing the photovoltaic production dynamics are calibrated using real-world datasets in order to reproduce realistic seasonal patterns and stochastic fluctuations observed in practice. The generated electricity is used to satisfy the energy demand.

\par\noindent
\textbf{Demand.}
The demand represents the total amount of electricity required by the considered structure to function properly. Electricity consumption varies according to usage patterns and temporal effects such as daily and weekly variations. We denote the demand process by
\[
\overline{D}=(\overline{D}(t))_{t\in[0,T]},
\]
whose dynamics are modeled through a stochastic differential equation. The corresponding model parameters are calibrated using realistic consumption datasets in order to capture practical operating conditions and stochastic variability.

\par\noindent
\textbf{State of charge of the battery.}
Energy storage is ensured by a battery, used to balance electricity supply and demand. We work with the relative battery capacity, taking values $\underline{b}$ when the battery is empty and $\overline{b}$ when the battery is fully charged. Typical values are $\underline{b}=0$ and $\overline{b}=1$. The absolute battery capacity corresponding to $\overline{b}$ is denoted by $B_c$. We denote by $B(t)$ the relative battery level at time $t$, often referred to as the state of charge (SoC) of the battery. The evolution of $B(t)$ is modeled through an ordinary differential equation.

\par\noindent
\textbf{Electricity price.}
The connection to the main utility grid allows the system manager to always satisfy the electricity demand by purchasing electricity whenever local production is insufficient. Conversely, excess electricity can either be stored in the battery or sold back to the grid in order to generate profit. Since electricity prices exhibit significant fluctuations, we denote the electricity price process by $\overline{F}=(\overline{F}(t))_{t\in[0,T]},$
whose dynamics are modeled using a stochastic differential equation. The corresponding model parameters are estimated from real-world market data in order to capture realistic price fluctuations and market behaviors.

\noindent\textbf{Units and conventions.} The powers $P_V$, $\overline D$, $\alpha$, $\zeta$ and $r$ are expressed in kW. The energy capacity $B_c$ is expressed in kWh. Prices are in EUR/kWh. The variable $\zeta(t) = r(t) - \alpha(t)$ denotes the net energy exchanged with the grid. It is positive when energy is purchased and negative when it is sold. Decisions are taken on an hourly grid. A power of $1$~kW held over one step therefore corresponds to $1$~kWh. The sign convention for the battery control is $\alpha>0$ for discharge and $\alpha<0$ for charge.

\subsection{Control process}
\label{sec:controlprocess}

The control process represents the rate at which energy is injected
into, or withdrawn from, the battery storage system: $\alpha(t) \ge 0$
corresponds to discharging (withdrawing stored energy to help cover
demand), while $\alpha(t) < 0$ corresponds to charging (injecting
surplus production into the battery). To account for the physical
limitations of the battery, we introduce the maximum charging and
discharging power ratings
\begin{equation}
	\label{eq:powerratings}
	\overline{C}_{ch} = C_{charge}\,B_c,
	\qquad
	\overline{C}_{dis} = C_{discharge}\,B_c,
\end{equation}
determined by the battery's charging and discharging C-rates,
$C_{charge}$ and $C_{discharge}$, and its absolute capacity
$B_c$\footnote{\url{https://www.power-sonic.com/what-is-a-battery-c-rating}}.
Allowing $\overline{C}_{ch} \neq \overline{C}_{dis}$ accounts for
batteries whose charging and discharging power ratings differ, in
line with the state-of-charge-dependent efficiency functions
$\eta_E^C$ and $\eta_E^D$ introduced in Section~\ref{subsec:battery}.
The power ratings $\overline{C}_{ch}$
and $\overline{C}_{dis}$ are fixed, deterministic constants that do
not depend on $t$, nor on the (possibly unbounded) processes
$\overline{D}$ and ${P_V}$.

We denote the control process by $(\alpha(t))_{t \in [0,T]}$. Its admissible range at each time $t$ is constrained by two requirements. First, the battery cannot be charged or discharged faster than its respective power rating $\overline{C}_{ch}$ or $\overline{C}_{dis}$. Second, it is never useful to charge or discharge the battery beyond what is needed to cover the instantaneous residual demand $r(t) = \overline{D}(t) - P_V(t)$. It only discharges up to a deficit, and it only charges up to a surplus. Combining both requirements pointwise in time yields
\begin{equation}
	\label{eq:controlbounds0}
	\underline{\alpha}(t)
	= \max\bigl(\min(0,\,r(t)),\, -\overline{C}_{ch}\bigr)
	\ \le\ \alpha(t)\ \le\
	\overline{\alpha}(t)
	= \min\bigl(\max(0,\,r(t)),\, \overline{C}_{dis}\bigr).
\end{equation}
These bounds are evaluated \emph{pointwise} in $t$, using the current
residual demand $r(t) = \overline{D}(t) - P_V(t)$, never
as a supremum or infimum over the horizon so that
$\underline{\alpha}(t)$ and $\overline{\alpha}(t)$ remain adapted.
Since demand must be satisfied at all times, the system balance
equation is given by
\begin{equation}
	\overline{D}(t) = P_V(t) + \alpha(t) + \zeta(t),
\end{equation}
where $\zeta(t) = r(t) - \alpha(t)$ denotes the net energy exchanged
with the grid (positive when purchased, negative when sold).
Depending on the sign of the residual demand $r(t)$ and on whether the
battery is available to act, three operating regimes arise:
\begin{itemize}
	\item[$\bullet$] \textbf{Deficit ($r(t) > 0$).} Production alone
	is insufficient to meet demand. If the battery is not empty
	($B(t) > \underline{b}$), it is discharged at rate
	$\alpha(t) = \min\bigl(r(t),\,\overline{C}_{dis}\bigr) \geq 0$,
	up to its maximum discharging power $\overline{C}_{dis}$; any part
	of the deficit not covered by the battery,
	$\zeta(t) = r(t) - \alpha(t) \geq 0$, is purchased from the grid.
	If the battery is already empty ($B(t) = \underline{b}$), no
	energy can be withdrawn, so $\alpha(t) = 0$ and the entire deficit
	is purchased from the grid, $\zeta(t) = r(t)$.

	\item[$\bullet$] \textbf{Surplus ($r(t) < 0$).} Production exceeds
	demand. If the battery is not full ($B(t) < \overline{b}$), the
	surplus is used to charge it at rate
	$\alpha(t) = \max\bigl(r(t),\,-\overline{C}_{ch}\bigr) \leq 0$, up
	to its maximum charging power $\overline{C}_{ch}$; any remaining
	surplus, $\zeta(t) = r(t) - \alpha(t) \leq 0$, is sold back to the
	grid. If the battery is already full ($B(t) = \overline{b}$), no
	energy can be injected, so $\alpha(t) = 0$ and the entire surplus
	is sold to the grid, $\zeta(t) = r(t)$.

	\item[$\bullet$] \textbf{Balance ($r(t) = 0$).} Demand and
	production are exactly equal. No battery action is required and
	no grid exchange takes place, that is, $\alpha(t) = 0$ and
	$\zeta(t) = 0$.
\end{itemize}
The bounds $-\overline{C}_{ch}$ and $\overline{C}_{dis}$ prevent
$\alpha(t)$ from being dictated solely by the residual demand process
$r(t)$.

\section{Dynamics of state variables}
\label{sec:dynamicsstate}

This section develops the stochastic dynamics of the four state 
variables governing the microgrid model introduced in 
Section~\ref{sec:mathematicalmodel}, namely the photovoltaic 
production, the electricity demand, the electricity price, and the 
battery state of charge. Each variable is subject to a distinct 
source of randomness, and their joint evolution is driven by a 
common probabilistic framework described below.

\par\noindent
Throughout this section, we work on a filtered probability space 
$(\Omega, \mathcal{G}, \mathbb{G}, \mathbb{P})$, where the filtration 
$\mathbb{G} = \{\mathcal{G}_t\}_{t \in [0,T]}$ is generated by a 
three-dimensional standard Wiener process
\begin{equation}
	\label{eq:Wiener}
	W(t) = \bigl(W_L(t),\, W_D(t),\, W_F(t)\bigr)^\top, 
	\qquad t \in [0,T],
\end{equation}
that is, $\mathcal{G}_t = \sigma(W(s),\, s \leq t)$ for all 
$t \in [0,T]$. The three components $W_L$, $W_D$, and $W_F$ drive 
the stochastic fluctuations of the photovoltaic production, the 
electricity demand, and the electricity price, respectively, and are 
assumed to be mutually independent. The battery state of charge, 
governed by an ordinary differential equation, does not introduce 
an additional source of randomness but inherits the stochasticity 
of the system through the control process $\alpha(t)$.

\par\noindent
The remainder of this section is organized as follows. 
Section~\ref{subsec:PVproduction} presents the stochastic model for 
photovoltaic production. Section~\ref{subsec:demand} develops the 
demand model. The residual demand, defined as the difference between 
demand and production, is analyzed in 
Section~\ref{subsec:residualdemand}. The electricity price dynamics 
are introduced in Section~\ref{subsec:electricityprice}, and the 
battery state of charge equation is formulated in 
Section~\ref{subsec:battery}.

\subsection{Stochastic model for photovoltaic production}
\label{subsec:PVproduction}

Stochastic modeling of electricity production from photovoltaic panels is a 
part of the framework, since it allows for an accurate representation 
of energy output under varying environmental conditions. The variability of 
solar production is largely driven by atmospheric factors, particularly cloud 
cover, which can induce rapid and irregular deviations from expected 
irradiance levels. Additional sources of uncertainty arise from system-specific 
characteristics such as panel efficiency degradation, soiling effects, and 
partial shading.

\par\noindent
We denote the electric power production at time $t \in [0,T]$ by $P_V(t)$. It is measured in kW as an hourly mean power. Over one hour of the numerical time grid, $1$~kW corresponds to $1$~kWh. It takes the form
\begin{equation}
	P_V(t) = \mu_{P}(t)\bigl(1 - \widetilde{L}(t)\bigr),
\end{equation}
where $\mu_{P}(t)$ represents the maximum achievable production at time $t$, 
and $\widetilde{L} = (\widetilde{L}(t))_{t\in[0,T]}$ is a stochastic process 
modeling the random fluctuations of energy production. We further set
\begin{equation}
	\widetilde{L}(t) = \exp\bigl(L(t)\bigr),
\end{equation}
where $L = (L(t))_{t\in[0,T]}$ is an Ornstein--Uhlenbeck (OU) process 
governed by the stochastic differential equation
\begin{equation}
	\label{eq:LOU}
	dL(t) = \beta_{L}\bigl(\mu_{L}(t) - L(t)\bigr)\,dt 
	+ \sigma_{L}(t)\,dW_L(t), 
	\qquad L(0) = l_0 \in \mathcal{L} \subset \mathbb{R},
\end{equation}
where $\beta_{L} > 0$ is the mean-reversion rate, $\mu_{L}(t)$ is the 
time-dependent seasonality function of $L$, and $\sigma_{L}(t)$ denotes 
the volatility. The exponential specification of $\widetilde{L}(t)$ is 
motivated by the need to ensure that the production $P_V(t)$ remains 
non-negative and does not exceed the maximum $\mu_{P}(t)$, which requires 
$0 \leq \widetilde{L}(t) \leq 1$ almost surely. This condition reduces to 
requiring $L(t) \leq 0$ almost surely, a property that is established 
in Proposition~\ref{prop2}.

\par\noindent
The maximum production profile $\mu_P(t)$ is defined by
\begin{equation}
	\label{eq:muP}
	\mu_{P}(t) = 
	\begin{cases}
		\exp\bigl({\theta(t)}\bigr)\bigl(t - {t^{\rm rise}(t)}\bigr)\bigl({t^{\rm set}(t)} - t\bigr), & t \in [{t^{\rm rise}(t)},\, {t^{\rm set}(t)}], \\
		0, & \text{otherwise},
	\end{cases}
\end{equation}
{where ${t^{\rm rise}(t)}$ and ${t^{\rm set}(t)}$ denote the times of sunrise and sunset on day $t$, which depend on the season $s \in \{wint, spr, sum, aut\}$ (winter, spring, summer, autumn).}
{The quadratic factor $(t-{t^{\rm rise}(t)})({t^{\rm set}(t)}-t)$ reflects the well-known bell-shaped daily irradiance profile.}
{In order to account for the different seasons, each of which is characterized by different sunrise and sunset times, we introduce for  $s \in \{wint, spr, sum, aut\}$ the following seasonal dummy variables:}
$$
{\chi_{s}(t)}=
\begin{cases}
1, & \text{if } t \text{ in season s},\\
0, & \text{otherwise},
\end{cases}
$$

The sunrise and sunset times are then modeled as
\begin{equation}
	\label{eq:sun}
	\begin{aligned}
	{t^{\rm rise}(t)}&=5.5\,{\chi_{\mathrm{spr}}}(t)+4.5\,{\chi_{\mathrm{sum}}}(t)+6.5\,{\chi_{\mathrm{aut}}}(t)+8\,{\chi_{\mathrm{wint}}}(t),\\
	{t^{\rm set}(t)}&=19.40\,{\chi_{\mathrm{spr}}}(t)+21.2\,{\chi_{\mathrm{sum}}}(t)+18.1\,{\chi_{\mathrm{aut}}}(t)+16.1\,{\chi_{\mathrm{wint}}}(t),
	\end{aligned}
\end{equation}
where the numerical values represent the average sunrise and sunset times (in hours) for Germany (Berlin) during each season obtained through the website \url{https://www.worlddata.info/europe/germany/sunset.php?}.

Solar irradiance, ambient temperature, and atmospheric conditions fluctuate throughout the year. We therefore incorporate seasonal effects into the model. Indeed, peak production typically occurs during summer and spring. This is due to longer daylight hours, clear skies, and high solar irradiance. Winter and autumn months exhibit reduced output. This is due to shorter days, increased cloud cover, and precipitation. To account for these variations, the function ${\theta(t)}$ is modeled using harmonic components as
\begin{equation}
	\label{eq:seasonality}
	{\theta(t)} = {\theta_0(t)}
	+{\theta_1} \cos\!\left(\frac{2\pi t}{24 \times 365}\right)
		+ {\theta_2} \sin\!\left(\frac{2\pi t}{24 \times 365}\right)
	+ {\theta_3} \cos\!\left(\frac{2\pi t}{24}\right)
		+ {\theta_4} \sin\!\left(\frac{2\pi t}{24}\right),
\end{equation}
where ${\theta_0(t)}$ is a season-dependent intercept modeled through the seasonal dummy variables as
\begin{equation}
    {\theta_0(t)} = \sum\limits_{s\in \{wint, spr, sum, aut\} } {\chi_s(t)}\,{\theta_0^s}, \notag
\end{equation}
 while ${\theta_1},\ldots,{\theta_4}$ are common harmonic coefficients (harmonic regression, see~\cite{Ramanathan}).
The coefficients ${\theta_0^s}, ~s \in \{wint, spr, sum, aut\}$ and ${\theta_1}, {\theta_2}, {\theta_3}, {\theta_4}$ are  estimated from real-world photovoltaic production data so as to reproduce
the observed seasonal patterns. Combining the above, the photovoltaic 
production process is given by
\begin{equation}
	\label{phequ}
	P_V(t) = \mu_{P}(t)\bigl(1 - \exp(L(t))\bigr).
\end{equation}

\noindent
The SDE for $L(t)$ is linear with deterministic coefficients. Applying It\^o's formula to $e^{\beta_L t}L(t)$ gives the explicit solution
$$
L(t)=l_0\,e^{-\beta_{L} t}+\int_{0}^{t}\beta_{L}\,e^{\beta_{L}(s-t)}\,\mu_{L}(s)\,ds+\int_{0}^{t}e^{\beta_{L}(s-t)}\,\sigma_{L}(s)\,dW_L(s),
$$
and consequently $P_V(t)=\mu_P(t)\bigl(1-e^{L(t)}\bigr)$ is explicit as well.

\noindent The explicit solution shows that $L(t)$ is Gaussian for each fixed $t$. A Gaussian variable is positive with positive probability. The requirement $e^{L(t)}<1$ means non-negative production bounded by $\mu_P(t)$. It can therefore only hold with a probability $1-\delta$ smaller than one. For the sample path, it can only hold up to an exceptional event. The following proposition gives a necessary and sufficient condition on the parameters for $\mathbb{P}(L(t)<0)\ge 1-\delta$ at a fixed time $t$.

\begin{proposition}
	\label{prop2}
	Let $t \in [0,T]$ and $\delta \in (0,1)$. Assume that 
	$\mu_L \in \mathbb{R}$, $\beta_L > 0$, and $\sigma_L > 0$ are 
	constants. Then, a necessary and sufficient condition for
$	\mathbb{P}\!\bigl(e^{L(t)} < 1\bigr) 
= \mathbb{P}\!\bigl(L(t) < 0\bigr) \geq 1 - \delta$
	is
	\begin{equation}
		\frac{-\bigl(\mu_L - e^{-\beta_L t}(\mu_L - l_0)\bigr)
			\sqrt{2\beta_L}}
		{\sigma_L\sqrt{1 - e^{-2\beta_L t}}} \geq \gamma_{\delta},
	\end{equation}
	where $\gamma_\delta = -\Phi^{-1}(\delta)$ and $\Phi^{-1}$ denotes 
	the quantile function of the standard normal distribution.
\end{proposition}

\begin{proof}
	See Appendix~\ref{appendix:prop2}.
\end{proof}

\noindent
Figures~\ref{fig:pvproduction} and~\ref{fig:pvproduction1} in Appendix~\ref{subsec:calib_pv} compare simulated and observed PV production at the weekly, annual and seasonal scales.

\subsection{Stochastic model for electricity demand}
\label{subsec:demand}

Having established the photovoltaic production model in 
Section~\ref{subsec:PVproduction}, we now turn to the modeling of 
electricity demand. Accurate representation of demand is an important
component of the microgrid framework, as it directly governs the 
balance between production, storage, and grid exchange. A central 
requirement in our demand model is the preservation of positivity, 
since negative demand is not permitted in the present setting.
We assume that the electric power demand, measured in kW (hourly mean power), at time
$t \in [0,T]$ is given by
\begin{equation}
	\label{eq:logdemand}
	\overline{D}(t) = \exp\bigl(Y(t)\bigr), \qquad 	Y(t) = \mu_{D}(t) + D(t),
\end{equation}
and $D(t)$ satisfies the stochastic differential equation
\begin{equation}
	\label{eq:demandOU}
	dD(t) = -\beta_D\, D(t)\,dt + \sigma_{D}(t)\,dW_D(t), 
	\qquad D(0) = d_0 \in \mathcal{D} \subset \mathbb{R}.
\end{equation}
The exponential specification ensures that $\overline{D}(t)$ remains 
strictly positive for all $t \in [0,T]$. The stochastic component 
$D(t)$ is a mean-reverting Ornstein--Uhlenbeck process centered at 
zero, intended to capture residual variability in consumption, such 
as behavioral randomness or unforeseen demand shocks. The 
deterministic component $\mu_D(t)$ encodes the seasonal and daily 
structure of demand, as described below.

\par\noindent
\textbf{Seasonality.} Electricity consumption in residential 
households exhibits structured temporal patterns at multiple 
timescales. At the annual level, demand is driven by temperature 
effects, with higher consumption during winter months due to heating 
needs and, to a lesser extent, during summer due to cooling. At the 
daily level, consumption follows characteristic intraday profiles 
that differ between working days and weekends or public holidays. 
To capture this behavior simultaneously across multiple timescales, 
we model the seasonality function $\mu_D(t)$ as
\begin{equation}
	\label{eq:seasonalitydemand}
	\mu_D(t) = \mu_0 
	+ \mu_1 \cos\!\left(\frac{2\pi t}{365 \times 24}\right) 
	+ \mu_{\mathrm{daily}}(t),
\end{equation}
where the constant $\mu_0$ sets the baseline consumption level 
and the cosine term captures slow annual variations associated with 
temperature-driven demand. The daily component $\mu_{\mathrm{daily}}(t)$ 
reflects the heterogeneous consumption patterns of households across 
different times of day and types of days, and is defined as
\begin{equation}
	\label{eq:dailydemand}
	\mu_{\mathrm{daily}}(t) 
	= {\mu_{2,\mathrm{wd}}(t)}\,{\Xi_{\mathrm{wd}}(t)} 
	+ {\mu_{2,\mathrm{we}}(t)}\,{\Xi_{\mathrm{we}}(t)},
\end{equation}
where ${\mu_{2,\mathrm{wd}}(t)}={\Pi_{\mathrm{wd}}}\,
\mathds{1}_{\{t\in[5,9]\cup[17,22]\}}$ and
${\mu_{2,\mathrm{we}}(t)}={\Pi_{\mathrm{we}}}\,
\mathds{1}_{\{t\in[7,22]\}}$ are activation functions distinguishing 
working days (${\Pi_{\mathrm{wd}}}=1$) from weekends and public 
holidays (${\Pi_{\mathrm{we}}}=1$). The intra-day shape functions 
${\Xi_\dagger(t)}$, $\dagger\in\{\mathrm{wd},\mathrm{we}\}$, are second-order Fourier expansions of the form
\begin{equation}
	\label{eq:Fourier}
	{\Xi_{\dagger}(t)} 
	= a_{1,\dagger}\cos\!\left(\frac{2\pi t}{24}\right) 
	+ b_{1,\dagger}\sin\!\left(\frac{2\pi t}{24}\right) 
	+ a_{2,\dagger}\cos\!\left(\frac{4\pi t}{24}\right) 
	+ b_{2,\dagger}\sin\!\left(\frac{4\pi t}{24}\right),
\end{equation}
whose coefficients are estimated from real consumption data, as 
detailed in Section~\ref{subsec:calib_demand}.

\par\noindent
\par\noindent
\textbf{Volatility.} To reflect the observed heterogeneity in 
consumption intensity across different periods of the day, the 
volatility function $\sigma_D(t)$ is specified as
\begin{equation}
	\label{eq:demandvol}
	{\sigma_D(t) = \bar\sigma_{D}\,\bigl(\mu_{2,\mathrm{wd}}(t) + \mu_{2,\mathrm{we}}(t)\bigr)
	+ \lambda_D\,\bar\sigma_{D}\,\Bigl(1 - \bigl(\mu_{2,\mathrm{wd}}(t) + \mu_{2,\mathrm{we}}(t)\bigr)\Bigr),}
\end{equation}
where ${\lambda_D} \in (0,1)$ is a constant scaling factor and 
{the sum $\mu_{2,\mathrm{wd}}(t)+\mu_{2,\mathrm{we}}(t)\in\{0,1\}$ of the activation functions defined above is equal to one during active household periods and zero otherwise.} This specification 
captures the empirical observation that, during off periods when 
the household is unoccupied, electricity consumption is relatively 
stable and low, whereas active periods, including weekends and public 
holidays, are characterized by higher and more variable demand. The 
scaling factor ${\lambda_D}$ thus allows the model to modulate the 
magnitude of random fluctuations in accordance with the activity 
level of the household. All model parameters are calibrated from 
real consumption data, as described in Section~\ref{subsec:calib_demand}.
\par\noindent
Figure~\ref{fig:demand} in Appendix~\ref{subsec:calib_demand} illustrates the performance of the 
calibrated demand model by comparing simulated trajectories against 
observed consumption data over both a representative week and a full year.
This figure confirms that the simulated 
trajectories closely reproduce the observed household consumption 
at the yearly, weekly, and daily scales.

\subsection{Residual demand}
\label{subsec:residualdemand}

Having modeled both the photovoltaic production and the electricity 
demand in Sections~\ref{subsec:PVproduction} and~\ref{subsec:demand}, 
respectively, we now introduce the residual demand, which constitutes 
the central quantity linking production and consumption in the 
microgrid. The residual demand at time $t \in [0,T]$ is defined as 
the difference between the electricity demand and the local 
photovoltaic production, and is given by
\begin{equation}
	\label{eq:residualdemand}
	R(t) = \overline{D}(t) - P_V(t), \qquad R(0) = r_0 \in \mathbb{R}.
\end{equation}
Due to the stochastic nature of both the demand and the production 
processes, the residual demand fluctuates randomly over time. When 
$R(t) > 0$, demand exceeds local production, and the energy deficit 
must be covered either by discharging the battery or by purchasing 
electricity from the main grid. Conversely, when $R(t) \leq 0$, 
local production exceeds demand, resulting in a surplus that can 
be stored in the battery or sold back to the grid.

\par\noindent
Substituting the photovoltaic production model~\eqref{phequ} into 
\eqref{eq:residualdemand}, the residual demand takes the explicit form
\begin{equation}
	\label{residual1}
	R(t) = \overline{D}(t) - \mu_{P}(t)\bigl(1 - \exp(L(t))\bigr).
\end{equation}

\begin{remark}
	The residual demand $R(t)$ is the part of the demand that photovoltaic production cannot meet. It must be covered by the battery or the main grid. Its expectation $\mathbb{E}[R(t)]$ gives the average load the grid must supply, or the average surplus available for sale. Its fluctuations quantify the impact of intermittent solar generation. Both guide the sizing of the storage and the planning of energy procurement.
\end{remark}

\subsection{Electricity price}
\label{subsec:electricityprice}

The final stochastic input to the microgrid model is the electricity 
price, which governs the cost of purchasing energy from the grid and 
the revenue obtained from selling surplus production. The modeling 
of electricity prices has been an active area of research since the 
liberalization of electricity markets in the early 1990s. Empirical 
studies have documented that spot electricity prices exhibit both 
mean-reverting behavior and seasonal patterns at multiple timescales, 
including daily and annual {periodicities}~\cite{cartea,lucia2002electricity}.

\par\noindent
Following the approach of~\cite{lucia2002electricity}, we decompose the electricity 
price process $\overline{F}(t)$ into a deterministic seasonality 
component and a mean-reverting stochastic component. For all 
$t \in [0,T]$, we write
\begin{equation}
	\label{eq:electricityprice}
	\overline{F}(t) = \mu_F(t) + F(t),
\end{equation}
where $\mu_F(t)$ is the deterministic bounded seasonality and the stochastic component $F(t)$ is the deseasonalized price satisfying the 
Ornstein--Uhlenbeck equation
\begin{equation}
	\label{eq:priceOU}
	dF(t) = -\beta_F\,F(t)\,dt + \sigma_{F}(t)\,dW_F(t), 
	\qquad F(0) = f_0 \in \mathcal{F} \subset \mathbb{R},
\end{equation}
with $\beta_F > 0$ the mean-reversion rate and $\sigma_F(t)$ the 
volatility function. The deterministic seasonality function is 
specified as
\begin{equation}
	\label{eq:priceseasonality}
	\mu_F(t) = {\theta_{0}^{F}} 
	+ {\theta_{1}^{F}}\cos\!\left(\frac{2\pi t}{24}\right) 
	+ {\theta_{2}^{F}}\cos\!\left(\frac{2\pi t}{365 \times 24}\right),
\end{equation}
where the first cosine term captures daily price periodicity, 
reflecting intraday supply and demand fluctuations, and the second 
captures annual seasonality, associated with longer-term variations 
in energy consumption and renewable generation. The model parameters 
are estimated from real-world electricity market data, as detailed 
in Section~\ref{subsec:calib_price}.
\par\noindent
Figure~\ref{fig:electricityprice} in Appendix~\ref{subsec:calib_price} illustrates the performance of the 
calibrated price model by comparing simulated trajectories against 
observed electricity prices over the year 2023.

\begin{remark}
	Since $F(t)$ follows an Ornstein--Uhlenbeck process, the electricity 
	price $\overline{F}(t)$ may take negative values with positive 
	probability. This does not constitute a modeling deficiency; on the 
	contrary, negative electricity prices are an observed phenomenon in 
	liberalized electricity markets, arising when instantaneous supply 
	exceeds demand, particularly during periods of low consumption 
	combined with high renewable generation. In modeling contexts where 
	strictly positive prices are required, the exponential transformation 
	$\exp(\overline{F}(t))$ may be adopted as an alternative price 
	process.
\end{remark}

\subsection{Battery state of charge}
\label{subsec:battery}

 The battery helps to balance supply and
demand by absorbing surplus production and releasing stored energy 
during periods of deficit. In practice, battery dynamics are 
influenced by several physical factors, including operating 
temperature and battery aging~\cite{temp}. Two phenomena are of 
particular importance in this context.

\par\noindent
The first is \textit{self-discharge}, whereby a battery gradually 
loses stored energy over time even in the absence of any load. 
Self-discharge rates can be substantial~\cite{storage1}. 
The second is \textit{cycling efficiency}, which quantifies the 
energy losses incurred during charge and discharge cycles and depends 
on the current state of charge of the battery.

\par\noindent
We denote by $B(t) \in [\underline{b}, \overline{b}]$ the relative 
state of charge of the battery at time $t$, by $B_c$ the absolute 
battery capacity, and by $\eta_0 > 0$ the constant self-discharge 
rate. The evolution of $B(t)$ is governed by the ordinary 
differential equation
\begin{equation}
	\label{eq:battery}
	dB(t) = \left(
	- \frac{\alpha(t)}{B_c}\,\eta_{E}(B(t))
	- \eta_{0}\,B(t)
	\right)dt, 
	\qquad B(0) = b_0 \in \mathcal{B} \subset \mathbb{R},
\end{equation}
where the first term accounts for energy injected into or withdrawn 
from the battery through the control process $\alpha(t)$, adjusted 
for cycling efficiency, and the second term models the continuous 
energy loss due to self-discharge.

\par\noindent
The efficiency function $\eta_E$ is introduced in~\cite{takam2025stochastic}. It distinguishes between the charging and discharging regimes according to the sign of the control $\alpha(t)$:
\begin{equation}
	\label{eq:efficiency}
	\eta_{E}(b) =
	\begin{cases}
		\eta_{E}^{C}(b), & \text{if } \alpha < 0 
		\quad \text{(charging)}, \\[4pt]
		\dfrac{1}{\eta_{E}^{D}(b)}, & \text{if } \alpha \geq 0 
		\quad \text{(discharging)}.
	\end{cases}
\end{equation}
The charging efficiency $\eta_{E}^{C}$ and discharging efficiency 
$\eta_{E}^{D}$ are modeled as state-of-charge-dependent functions 
of the form
\begin{equation}
	\label{eq:efficiencyfunctions}
	\eta_{E}^{C}(b) = C_0^{C} + C_{1}^{C}\,b^{l_c}(1-b)^{m_c},
	\qquad
	\eta_{E}^{D}(b) = C_0^{D} + C_{1}^{D}\,b^{l_d}(1-b)^{m_d},
\end{equation}
with parameters satisfying $C_0^{C}, C_0^{D} > 0$, 
$C_1^{C}, C_1^{D} \geq 0$, and $l_c, m_c, l_d, m_d \geq 1$.

\par
\begin{figure}[H]
	\centering
	\includegraphics[width=0.6\linewidth, height=0.35\linewidth]{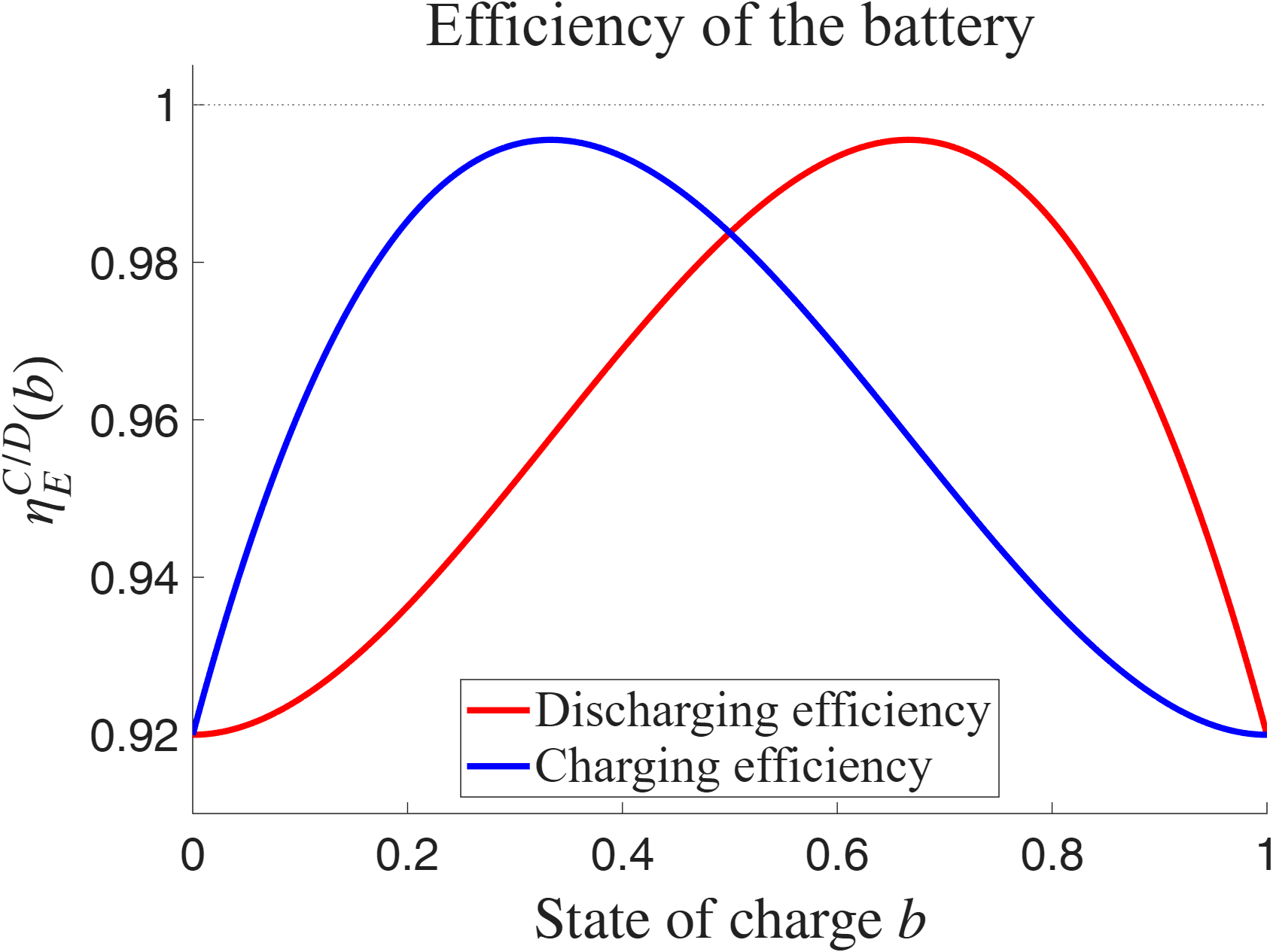}
	\caption{Illustrative charging efficiency $\eta_E^C(b)$ ($C_0^C=0.92$, $C_1^C=0.51$, $l_c=1$, $m_c=2$, maximum at $b=1/3$) and discharging efficiency $\eta_E^D(b)$ ($C_0^D=0.92$, $C_1^D=0.51$, $l_d=2$, $m_d=1$, maximum at $b=2/3$). For the parameters of Table~\ref{tab:params}, which are equal for charging and discharging, the two curves coincide.}
	\label{fig:bat}
\end{figure}

\noindent
The dependence on $b$ follows~\cite{takam2025stochastic} and is physically motivated: for $l=m=1$ and $C_1>0$ each efficiency is hump-shaped, with its maximum at intermediate states of charge and lower values near the empty and the full battery (saturation effect of lithium-based batteries). Experimental studies report efficiencies that depend on the state of charge and differ between charging and discharging~{\cite{redondo2022efficiency,su2023charging}}. Both functions have this shape; with the parameters of Table~\ref{tab:params} they coincide, and different $(C_0,C_1,l,m)$ for charging and discharging allow an asymmetric behaviour, see Figure~\ref{fig:bat}. Constant efficiencies are the special case $C_1^C=C_1^D=0$.
\paragraph{Energy-content form and exact flow} Define
\begin{equation}
	\label{eq:energycontent}
	H_C(b)=\int_0^b\frac{d\nu}{\eta_E^C(\nu)},\qquad
	H_D(b)=\int_0^b\eta_E^D(\nu)\,d\nu .
\end{equation}
$B_cH_C(b)$ is the energy that must be bought to charge the battery from empty to $b$, and $B_cH_D(b)$ the energy that can be delivered when discharging from $b$ to empty. Both maps are strictly increasing and hence invertible on $[\underline b,\overline b]$.
\begin{lemma}[Exact flow]\label{lem:exactflow}
Let $\eta_0=0$ and let $a$ be constant on $[s,s+\tau]$.\\ Then
$B(s{+}\tau)=H_C^{-1}\bigl(H_C(B(s))-a\tau/B_c\bigr)$ if $a<0$ and $B(s{+}\tau)=H_D^{-1}\bigl(H_D(B(s))-a\tau/B_c\bigr)$ if $a\ge 0$, provided the argument lies in the range of $H_C$, resp.\ $H_D$.
\end{lemma}
\begin{proof}
Write $\eta^C,\eta^D$ for $\eta_E^C,\eta_E^D$; they are smooth and positive on $[\underline b,\overline b]$, so the ODE has a unique solution by the Picard--Lindel\"of theorem. Let $a<0$, so that $\dot B=-(a/B_c)\,\eta^C(B)$. Since $H_C'=1/\eta^C$, the chain rule gives $\frac{d}{dt}H_C(B(t))=\dot B/\eta^C(B)=-a/B_c$, which is constant; integrating over $[s,s+\tau]$ gives $H_C(B(s+\tau))=H_C(B(s))-a\tau/B_c$, and applying $H_C^{-1}$ yields the claim. Let now $a\ge0$, so that $\dot B=-(a/B_c)/\eta^D(B)$. Since $H_D'=\eta^D$, we get $\frac{d}{dt}H_D(B(t))=\eta^D(B)\dot B=-a/B_c$, and the same integration and inversion give the second formula. \\For $a=0$ both formulas return $B(s)$. The argument of $H_C^{-1}$ (resp.\ $H_D^{-1}$) lies in the range of $H_C$ (resp.\ $H_D$) exactly when the battery stays in $[\underline b,\overline b]$ on $[s,s+\tau]$.
\end{proof}
\noindent{In particular, consider a decision interval $[t_n,t_{n+1}]$, $t_{n+1}=t_n+h_N$, with a constant control $a$ and, as in the lemma, $\eta_0=0$. Choosing $s=t_n$ and $\tau=h_N$ gives $B(t_{n+1})=g_a^{-1}\bigl(g_a(B(t_n))-ah_N/B_c\bigr)$, where $g_a=H_C$ if $a<0$ and $g_a=H_D$ if $a\ge0$.}

\noindent The lemma removes the need for the Euler approximation of the efficiency over a step and makes the dynamics consistent with the terminal valuation~\eqref{terminalval}: charging by a given energy in one step or in several steps leads to the same state, and to the same energy bill. With self-discharge, we apply the exponential decay over the step first and the exact flow afterwards (Lie splitting, global error ${O(h_N)}$, Section~\ref{subsec:timediscretization} and Appendix~\ref{appendix:TB}).

\subsection{State and control constraints}
\label{subsec:constraints}

Two fundamental ingredients of the stochastic optimal control 
problem formulated in Section~\bl{\ref{subsec:discretstochastic}} are the state and
control constraints, which encode the physical and operational 
limits of the microgrid system and ensure that the decisions of 
the system manager remain feasible at all times.

\par\noindent
\textbf{State constraints.} Since we work with the relative battery 
state of charge, the process $B(t)$ must remain within the 
admissible interval $[\underline{b}, \overline{b}]$ at all times, 
where $\underline{b} \geq 0$ and $\overline{b} \leq 1$ denote the 
minimum and maximum charge levels, respectively. Typical values are 
$\underline{b} = 0$ and $\overline{b} = 1$, corresponding to a 
fully depleted and a fully charged battery, respectively. The 
remaining state variables, namely the cloud cover $L(t)$, the 
demand process $D(t)$, and the electricity price $F(t)$, evolve in 
their respective state spaces without additional constraints. 
Accordingly, the state vector
\begin{equation}
	\label{eq:statevector}
	X(t) = \bigl(B(t),\, L(t),\, D(t),\, F(t)\bigr)^\top
\end{equation}
is required to remain in the admissible state domain
\begin{equation}
	\label{eq:stateconstraint}
	\mathcal{K} = \bigl\{\, x = (b, l, d, f) \in \mathcal{X} 
	\;\big|\; b \in [\underline{b},\, \overline{b}]\,\bigr\},
\end{equation}
where $\mathcal{X} = \mathbb{R} \times \mathcal{L} \times \mathcal{D} \times \mathcal{F}$ denotes the full state space of the system, with $\mathcal{L}=\mathcal{D}=\mathcal{F}=\mathbb{R}$. By Proposition~\ref{prop:invariance}(i), the transition operator of Section~\ref{subsec:timediscretization} maps $\mathcal{K}$ into $\mathcal{K}$ under every admissible control.
\par\noindent
\par\noindent
\textbf{Control constraints.} The control process $\alpha(t)$ is
subject to two types of constraints. The first is the hardware
constraint of Section~\ref{sec:controlprocess}, namely
$\alpha(t) \in [-\overline{C}_{ch},\, \overline{C}_{dis}]$ with
$\overline{C}_{ch} = C_{charge}B_c$ and
$\overline{C}_{dis} = C_{discharge}B_c$, which prevents the battery
from being charged or discharged faster than its physical power
rating. The second is an operational constraint that prevents the
battery from being charged beyond its maximum capacity, discharged
below its minimum level, or from injecting/withdrawing more energy
than is actually required to cover the instantaneous residual demand.
Combining both requirements pointwise in time, as in
Section~\ref{sec:controlprocess}, the control must satisfy the bounds \eqref{eq:controlbounds0}.
 Let $r = r(t) = \overline{D}(t) - P_V(t)$ denote the
residual demand at time $t$. In addition, we assume that the control is Markovian,
that is, $\alpha(t) = \widetilde{\alpha}(t, X(t))$ for some measurable
function $\widetilde{\alpha} \colon [0,T] \times \mathcal{K} \to
\mathbb{R}$. Then the set of feasible controls is
described by the set-valued mapping
$\mathcal{V} \colon [0,T] \times \mathcal{K} \to \mathbb{R}$ (compact-interval-valued, $\mathcal V(t,x)\subset\mathbb R$) defined,
for all $t \in [0,T]$ and $x = (b, l, d, f) \in \mathcal{K}$, by
\begin{equation}
	\label{eq:feasiblecontrols}
	\mathcal{V}(t, x) =
	\begin{cases}
		\{0\},
		& \text{if } r=0,\ \text{or } \bigl(b = \underline{b},\ r > 0\bigr)
		\text{ or } \bigl(b = \overline{b},\ r < 0\bigr), \\[4pt]
		\bigl[\max(r,\, -\overline{C}_{ch}),\ 0\bigr],
		& \text{if } b < \overline{b} \text{ and } r < 0, \\[4pt]
		\bigl[0,\ \min(r,\, \overline{C}_{dis})\bigr],
		& \text{if } b > \underline{b} \text{ and } r > 0.
	\end{cases}
\end{equation}
The three cases correspond to the operating regimes of Section~\ref{sec:controlprocess}: balance ($r=0$, no battery action), deficit ($r>0$) and surplus ($r<0$), each restricted when the battery is empty or full.
\begin{remark}[Continuous-time formulation]\label{rem:continuous}
In continuous time the feedback induced by~\eqref{eq:feasiblecontrols} is discontinuous in $b$ at $\underline b$ and $\overline b$, because the allowed interval jumps there; the closed-loop ODE must then be understood in the Carath\'eodory/Filippov sense (the battery reaches the boundary in finite time and slides along it). The state constraint is nevertheless invariant: at $b=\underline b$ the drift $-\alpha\eta_E/B_c-\eta_0 b$ is $\ge0$ and at $b=\overline b$ it is $\le0$ for every $\alpha\in\mathcal V(t,x)$ (Nagumo condition). A continuous-time dynamic programming principle, a viscosity formulation of the HJB equation with state constraints and the convergence of the discrete-time problem as ${h_N\to0}$ are beyond the scope of this paper. We therefore treat the discrete-time problem of Section~\ref{subsec:discretstochastic} as the primary model, for which the state constraint is enforced exactly and a rigorous analysis is given (Propositions~\ref{prop:invariance} and~\ref{prop:error}). As the dimension of the state increases, classical grid methods quickly become expensive; this motivates a discrete-time Markov decision process framework.
\end{remark}

\section{Discrete-time stochastic optimal control problem}
\label{subsec:discretstochastic}

In this section, we derive the discrete-time dynamics associated with the microgrid model of Section~\ref{sec:dynamicsstate}. The continuous-time formulation is approximated by a time discretization in which decisions are taken at finitely many dates and the state evolves according to an explicit transition operator. For the three linear SDEs the transitions are exact; for the battery we use an \emph{exact} scheme: exponential decay for the self-discharge followed by the exact energy-content flow of Lemma~\ref{lem:exactflow}. We then give the state-dependent feasible control sets, prove that the battery constraint is invariant and that the feasible-set correspondence is continuous, and derive the discrete-time performance criterion and the Bellman equation.

\subsection{Time discretization and transition operator}
\label{subsec:timediscretization}

Fix $N \in \mathbb{N}$ and partition the horizon $[0,T]$ into $N$ 
uniform subintervals of length $h_N = T/N$ by setting $t_n = n h_N$ 
for $n \in \{0, 1, \ldots, N\}$. The state sampled at each grid 
point is denoted $X_n = X(t_n)$. Rather than allowing the control 
to vary continuously, we restrict attention to piecewise constant 
strategies that remain fixed between consecutive decision dates.

\begin{assumption}[Piecewise constant control]
	\label{assumptran}
	The control process takes the form
	\begin{equation}
		\label{eq:piecewisecontrol}
		\alpha(t) = \alpha_n :=\widetilde{\alpha}(n, X_{n}), \quad \text{ for } t\in [t_n, t_{n+1}),
	\end{equation}
	where $\widetilde{\alpha} \colon \{0, \ldots, N-1\} \times \mathcal{K} \to \mathbb R$ is a 
	measurable decision rule with $\widetilde{\alpha}(n,x)\in\mathcal V(n,x)$, the feasible set~\eqref{eq:discretefeasible} of Section~\ref{Sec-contol-Discre}.
\end{assumption}

\begin{assumption}[Piecewise constant coefficients]
	\label{assumtran2}
	The time-varying coefficients $\sigma_{L}$, $\sigma_{D}$, 
	$\sigma_{F}$, $\mu_D$, $\mu_P$, $\mu_{L}$, and $\mu_F$ are \emph{replaced} by their values at the decision dates, that is,
	\begin{equation}
		\label{eq:piecewiseparams}
		\sigma_{\dagger_1}(t) :=\sigma_{\dagger_1}(t_n) =: 
		\sigma_{\dagger_1, n},
		\qquad
		\mu_{\dagger_2}(t) := \mu_{\dagger_2}(t_n)=:
		\mu_{\dagger_2, n}\, ~~\text{ for } t\in [t_n, t_{n+1}),
	\end{equation}
	with $\dagger_1 \in \{L, D, F\}$ and $\dagger_2 \in \{D, P, L, F\}$. This is an approximation of the continuous coefficients (left-point rule) and a source of time-discretization error, see Section~\ref{subsec:budget}.
\end{assumption}

\noindent Proposition~\ref{prop2} in Section~\ref{subsec:PVproduction} is a pointwise statement. For each fixed $t$, it gives a condition for $\mathbb P(L(t)<0)\ge 1-\delta$. It does not give $e^{L(t)}<1$ almost surely, nor uniformly in $t\in[0,T]$. We therefore work under the following assumption.

\begin{assumption}
	\label{assum:Lneg}
	The parameters $\mu_L<0$, $\beta_L>0$, $\sigma_L>0$ satisfy the condition of Proposition~\ref{prop2} for a prescribed small $\delta$ at every decision date $t_n$, $n=0,\dots,N-1$.
\end{assumption}
Since the stochastic differential equations governing the cloud cover, the deseasonalized demand and the electricity price are linear, their solutions over one step are Gaussian with explicit mean and variance, so that the transition is exact. For the battery, the state-dependent efficiency is handled by Lemma~\ref{lem:exactflow}. Over one step, we first apply the self-discharge $b\mapsto be^{-\eta_0h_N}$. We then apply the exact flow of the controlled ODE. This is a Lie splitting scheme. Its local error is of order $O(h_N^2)$, with constant proportional to $\eta_0\,|a|/B_c$, and its global error is $O(h_N)$.  The decay itself is only $\eta_0h_N\approx0.4\%$ per step for $\eta_0=0.0041$~h$^{-1}$ and $h_N=1$~h, see Appendix~\ref{appendix:TB}. No Euler approximation of $\eta_E$ is needed, which matters because with a C-rate of $1$~h$^{-1}$ a single step may span almost the whole range of the state of charge.

\begin{proposition}[Transition operator]
	\label{prop:transition}
	{Let $x = (b, l, d, f)^\top \in \mathcal{K}$ be the state at time $t_n$, so that $b=B(t_n)$, and let $a \in \mathcal{V}(n,x)$.} For each $n \in \{0, \ldots, N-1\}$, 
	there exists a sequence $(\mathcal{E}_n)_{n=1,\ldots,N}$ of 
	independent identically distributed standard Gaussian vectors 
	in $\mathbb{R}^3$ such that
	\begin{equation}
		\label{eq:transitionoperator}
		X_{n+1} = \bigl(B_{n+1},\, L_{n+1},\, D_{n+1},\, 
		F_{n+1}\bigr)^\top 
		= \mathcal{T}(n, X_n, \alpha_n, \mathcal{E}_{n+1}),
		\qquad X_0 = x_0,
	\end{equation}
	where $\mathcal{T} = (\mathcal{T}^B, 
	\mathcal{T}^L, \mathcal{T}^D, \mathcal{T}^F)^\top$ is defined, 
	for $\varepsilon = (\varepsilon^L, \varepsilon^D, 
	\varepsilon^F)^\top \in \mathbb{R}^3$, by
	\begin{align}
		\label{eq:TB}
		\mathcal{T}^B(n,x,a) 
		&= g_a^{-1}\!\Bigl(g_a\bigl(b\,e^{-\eta_{0}h_N}\bigr) - \frac{a\,h_N}{B_c}\Bigr),
		\qquad g_a=\begin{cases}H_C,& a<0,\\ H_D,& a\ge0,\end{cases}\\[4pt]
		\label{eq:TL}
		\mathcal{T}^L(n,x,a,\varepsilon) 
		&= l\,e^{-\beta_L h_N} 
		+ \mu_{L,n}\bigl(1 - e^{-\beta_L h_N}\bigr) 
		+ \Sigma_{L}(n)\,\varepsilon^L, \\[4pt]
		\label{eq:TD}
		\mathcal{T}^D(n,x,a,\varepsilon) 
		&= d\,e^{-\beta_D h_N} 
		+ \Sigma_{D}(n)\,\varepsilon^D, \\[4pt]
		\label{eq:TF}
		\mathcal{T}^F(n,x,a,\varepsilon) 
		&= f\,e^{-\beta_F h_N} 
		+ \Sigma_{F}(n)\,\varepsilon^F,
	\end{align}
	where $H_C,H_D$ are given by~\eqref{eq:energycontent} and, for $\dagger \in \{L, D, F\}$,
	\begin{equation}
		\label{eq:Sigma}
		\Sigma_{\dagger}(n) = \sqrt{\frac{\sigma_{\dagger,n}^{2}}
			{2\beta_{\dagger}}\bigl(1 - e^{-2\beta_{\dagger}h_N}\bigr)}.
	\end{equation}
	For constant efficiencies, $\mathcal T^B(n,x,a)=be^{-\eta_0h_N}-a\,h_N\eta_{E}/B_c$ with $\eta_E=\eta_E^C$ for $a<0$ and $\eta_E=1/\eta_E^D$ for $a\ge0$.
\end{proposition}

\begin{proof}
By Assumption~\ref{assumtran2} the coefficients are constant on $[t_n,t_{n+1})$. The solutions of the linear SDEs for $L$, $D$ and $F$ are stochastic integrals of deterministic integrands against $W_L,W_D,W_F$, hence conditionally Gaussian with the means and variances in~\eqref{eq:TL}--\eqref{eq:Sigma}. Define $\mathcal E^\dagger_{n+1}$ as the normalized stochastic integral over $[t_n,t_{n+1}]$; independence of the Wiener processes gives independence of the components, and independence of the increments over disjoint intervals gives independence of the $\mathcal E_n$. The battery update is deterministic with state-dependent efficiency. We apply the Lie splitting scheme: the self-discharge $b\mapsto be^{-\eta_0h_N}$, followed by the exact flow of Lemma~\ref{lem:exactflow} over $[t_n,t_{n+1}]$. The derivation of~\eqref{eq:TB} is detailed in Appendix~\ref{appendix:TB}. Since $a\in\mathcal V(n,x)$, the argument of $g_a^{-1}$ lies in the range of $g_a$, see Proposition~\ref{prop:invariance}.
\end{proof}

\noindent
Note that $\mathcal{T}^B$ does not depend on the noise vector $\varepsilon$, as the battery SoC is governed by an ODE. Its randomness enters only indirectly through the control $\alpha_n$, which depends on the current state $X_n$.

\paragraph{Filtration}
As established in Proposition~\ref{prop:transition}, the random vectors
$\mathcal{E}_n = (\mathcal{E}_n^L, \mathcal{E}_n^D, \mathcal{E}_n^F)^\top$,
$n = 1, \ldots, N$, are i.i.d.\ standard Gaussian vectors in $\mathbb R^3$ and carry all stochastic variation of the transition law. {The discrete-time information structure is the filtration $\mathbb G=(\mathcal G_n)_{n=0,\ldots,N}$ with $\mathcal G_n:=\sigma(\mathcal E_1,\ldots,\mathcal E_n)$ for $n\ge1$ and $\mathcal G_0=\{\emptyset,\Omega\}$. It is contained in the Brownian filtration $(\mathcal G_t)$ of Section~\ref{sec:dynamicsstate} sampled at the decision dates, and the index $n$ refers to $t_n$.} {Each component of $X_n$ is $\mathcal G_n$-measurable}, also $B_n$: although $\mathcal T^B$ is deterministic given $(X_{n-1},\alpha_{n-1})$, the control $\alpha_{n-1}=\widetilde\alpha(n-1,X_{n-1})$ is {$\mathcal G_{n-1}$}-measurable. Since $\mathcal E_{n+1}$ is independent of {$\mathcal G_n$} and the controls are Markovian, $X$ is a controlled Markov chain and $\mathbb E[\,\cdot\mid{\mathcal G_n}]=\mathbb E[\,\cdot\mid X_n]$ for functionals of $(X_k)_{k\ge n}$; we write $\mathbb E_{n,x}[\,\cdot\,]=\mathbb E[\,\cdot\mid X_n=x]$.

\subsection{State-dependent control constraints}
\label{Sec-contol-Discre}
For the discrete-time problem the battery constraint $B_{n+1}\in[\underline b,\overline b]$ must hold exactly after every transition, since $B_{n+1}$ is deterministic given $(X_n,\alpha_n)$. We take $\underline b=0$ (the typical value; for $\underline b>0$, self-discharge alone could push the state below $\underline b$, and the lower level would have to be redefined as $\underline be^{-\eta_0h_N}$). Write $\tilde b=be^{-\eta_0h_N}$ for the state after self-discharge. By Lemma~\ref{lem:exactflow}, the largest energy rate that can be bought without exceeding $\overline b$, and the largest that can be delivered without going below $\underline b$, are
\begin{equation}
	\label{eq:discretebounds}
	\underline{a}_n(b)=-\frac{B_c}{h_N}\Bigl[H_C(\overline b)-H_C(\tilde b)\Bigr]\ \le 0,
	\qquad
	\overline{a}_n(b)=\frac{B_c}{h_N}\Bigl[H_D(\tilde b)-H_D(\underline b)\Bigr]\ \ge 0 .
\end{equation}
By~\eqref{eq:TB}, $B_{n+1}=g_a^{-1}\bigl(g_a(\tilde b)-ah_N/B_c\bigr)$ with $g_a$ strictly increasing. If $a<0$ ($g_a=H_C$) the battery rises, and $B_{n+1}\le\overline b$ is equivalent to $H_C(\tilde b)-ah_N/B_c\le H_C(\overline b)$, that is, $a\ge-\frac{B_c}{h_N}[H_C(\overline b)-H_C(\tilde b)]=\underline a_n(b)$; the lower bound $B_{n+1}\ge\underline b$ holds automatically since $B_{n+1}\ge\tilde b\ge\underline b$. If $a\ge0$ ($g_a=H_D$) the battery falls, and $B_{n+1}\ge\underline b$ is equivalent to $H_D(\tilde b)-ah_N/B_c\ge H_D(\underline b)$, that is, $a\le\frac{B_c}{h_N}[H_D(\tilde b)-H_D(\underline b)]=\overline a_n(b)$; the upper bound holds automatically since $B_{n+1}\le\tilde b\le\overline b$. Both are energy balances: $B_c[H_C(\overline b)-H_C(\tilde b)]$ is the energy to buy to fill the battery from $\tilde b$, $B_c[H_D(\tilde b)-H_D(\underline b)]$ the energy deliverable down to empty, divided by the step length $h_N$ (see also Appendix~\ref{appendix:invariance}). {In particular, since $\underline b=0$, we have $H_D(\underline b)=0$, and hence $H_D(\tilde b)-H_D(\underline b)=\int_0^{b\,e^{-\eta_0h_N}}\eta_E^D(\nu)\,d\nu$.}

These bounds are \emph{branch-specific}: the charging bound uses $\eta_E^C$ and the discharging bound uses $\eta_E^D$. Intersecting with the power ratings $[-\overline C_{ch},\overline C_{dis}]$ and with the operational requirement of Section~\ref{subsec:constraints} gives the feasible set, with $R_n=\overline D(t_n)-P_V(t_n)$,
\begin{equation}
	\label{eq:discretefeasible}
	\mathcal{V}(n, x) =
	\begin{cases}
		\{0\}, & \text{if } R_n = 0,\\[4pt]
		\bigl[\max\{R_n,\,\underline{a}_n(b),\, -\overline{C}_{ch}\},\;0\bigr],
		& \text{if } R_n < 0,\\[4pt]
		\bigl[0,\;\min\{R_n,\,\overline{a}_n(b),\, \overline{C}_{dis}\}\bigr],
		& \text{if } R_n > 0 .
	\end{cases}
\end{equation}
{The feasible set~\eqref{eq:discretefeasible} covers the empty and the full battery without any additional case. First, let the battery be empty, $b=\underline b=0$, with a deficit, $R_n>0$. Then $\tilde b=0$ and $\overline a_n(\underline b)=0$, so that $\mathcal V(n,x)=\{0\}$. Hence nothing can be discharged, and the deficit is bought from the grid. Second, let the battery be full, $b=\overline b$, with a surplus, $R_n<0$. For $\eta_0>0$, self-discharge gives $\tilde b<\overline b$ and therefore $\underline a_n(\overline b)<0$. Consequently, the battery may be recharged by the small amount lost to self-discharge.} 

\begin{proposition}[Invariance and well-posedness]\label{prop:invariance}
Let $\eta_E^C,\eta_E^D$ be continuous and strictly positive on $[\underline b,\overline b]$. Then for every $n$, $x\in\mathcal K$ and $a\in\mathcal V(n,x)$:
\begin{itemize}
\item[(i)] $\mathcal T^B(n,x,a)\in[\underline b,\overline b]$ (invariance of the state constraint under every admissible control);
\item[(ii)] $\mathcal V(n,x)$ is a non-empty compact interval containing $0$, and the correspondence $x\mapsto\mathcal V(n,x)$ is continuous (in the Hausdorff metric) on $\mathcal K$, and Lipschitz continuous on every set of the form $[\underline b,\overline b]\times[-\Lambda,\Lambda]^2\times\mathcal F$, $\Lambda>0$ (hence on the truncated domain of Section~\ref{subsec:erroranalysis});
\item[(iii)] $\mathcal V(n,x)$ is the largest set of controls satisfying the power ratings, the operational requirement and~(i).
\end{itemize}
\end{proposition}
\noindent The proof is given in Appendix~\ref{appendix:invariance}. The continuity in Property~(ii) is what is needed to obtain continuity of the value function and a measurable selection of minimizers (Theorem~\ref{thm:bellman}); the Lipschitz property is used in the error analysis (Assumption~\ref{assum:lip}).

\subsection{Performance Criterion}
\label{subsec:performance}
Now, we want to describe the costs arising in the operation of
the microgrid equipped with renewable sources and a battery,  and derive a performance criterion
for the optimization problem. This summarizes
the expected total discounted costs from the operation of the
microgrid and the expected discounted terminal costs from the
evaluation of the stored energy in the battery.

\paragraph{Admissible controls} A control $\alpha=(\alpha_0,\ldots,\alpha_{N-1})$ is admissible if it is Markovian, $\alpha_n=\widetilde\alpha(n,X_n)$ for a measurable decision rule with $\widetilde\alpha(n,x)\in\mathcal V(n,x)$, that is,
\begin{align}
	\label{eq:admissible_set}
	\mathcal{A} := \Big\{\,
	\alpha = (\alpha_0, \ldots, \alpha_{N-1})
	\;\Big|\;
	\alpha_n = \widetilde{\alpha}(n, X_n),\
	\widetilde{\alpha}(n, x) \in \mathcal{V}(n, x)
	\ \ \forall (n, x) \in \{0, \ldots, N-1\} \times \mathcal{K}
	\,\Big\}.
\end{align}
Markovian controls are sufficient for optimality: Theorem~\ref{thm:bellman} shows that an optimal control exists in $\mathcal A$ and attains the minimum over the larger class of all {$\mathbb G$}-adapted controls with values in $\mathcal V$.

\paragraph{Prices and running cost} Let $\overline F(t)=\mu_F(t)+F(t)$ be the electricity price of Section~\ref{subsec:electricityprice}, interpreted as the price paid by the household. Constant network fees and taxes are absorbed in the level of $\mu_F$. The household buys at $F_{\rm buy}(t)=\overline F(t)$ and sells at the feed-in price $F_{\rm sell}(t)=\overline F(t)-{\iota_S}$. The buy/sell spread ${\iota_S}$ rules out round-trip arbitrage. The running cost is
\begin{align}
	\label{eq:runningcost}
	\varphi(t, x, a)
	&= \bigl(r - a\bigr)^{+} F_{\mathrm{buy}}(t)
	- \bigl(r - a\bigr)^{-} F_{\mathrm{sell}}(t)
	+ \bigl(r - a - R_{\mathrm{ref}}\bigr)^{+} {\iota_{\rm dev}}
	+ \gamma_{\mathrm{degr}}\,|a|,
\end{align}
Here $r=\overline D(t)-P_V(t)$ is the residual demand and the battery action $a\in\mathcal V(t,x)$ is positive for discharge. The first term is the cost of purchases. It applies when the residual demand exceeds the battery contribution, that is, $(r-a)^+=\max(r-a,0)$.
The second term is the revenue from selling the surplus, $(r-a)^-=\max(a-r,0)$.
The third term is a demand charge.
Consumption above the contractual level $R_{\rm ref}>0$ pays the surcharge ${\iota_{\rm dev}}>0$ \emph{in addition} to the retail price.
The fourth term penalizes battery wear linearly in $|a|$.

\begin{remark}[Sign of the feed-in price]
	With the Ornstein--Uhlenbeck price, $F_{\rm sell}$ may become negative, and exports are then penalized. Because PV generation is treated as exogenous, the model does not include curtailment as a decision variable, so any surplus not stored is exported. {Here, curtailment refers to deliberately reducing PV generation below available output, for instance to avoid exporting at a negative price.} Under the deterministic price in the numerical experiments, $F_{\rm sell}=\overline F-{\iota_S}>0$ (Table~\ref{tab:params}), so exporting is weakly profitable and curtailment would not be optimal even if it were available.
\end{remark}

\noindent\textbf{Terminal cost.} At the terminal time $T$, the state of the
battery determines an additional cost or profit  depending
on whether the terminal charge level falls below or above a
prescribed reference level $B_{\mathrm{ref}}$. Specifically, if
$B(T) < B_{\mathrm{ref}}$, the shortfall must be compensated at a
penalty price ${\gamma_{\rm pen}} > F_{\mathrm{buy}}(T)$,
accounting for the energy lost through charging inefficiency.
Conversely, if $B(T) > B_{\mathrm{ref}}$, the surplus charge is
liquidated at a price $0\le{}{\gamma_{\rm liq}} < F_{\mathrm{sell}}(T)$,
recovering part of the stored value while accounting for
discharging losses. The terminal cost function is therefore given by
\begin{equation}
	\label{terminalval}
	\phi(X(T)) = {\gamma_{\rm pen}}\,B_c
	\left(\int_{B(T)}^{B_{\mathrm{ref}}}
	\frac{db}{\eta^{C}_{E}(b)}\right)^{\!\!+}
	- \,{\gamma_{\rm liq}}\,B_c
	\left(\int_{B_{\mathrm{ref}}}^{B(T)}
	\eta_{E}^{D}(b)\,db\right)^{\!\!+}.
\end{equation}
In the notation~\eqref{eq:energycontent}, the terminal function reads
\[
{\phi(X(T))=\gamma_{\rm pen}B_c\,\big(H_C(B_{\rm ref})-H_C(B(T))\big)^+
-\gamma_{\rm liq}B_c\,\big(H_D(B(T))-H_D(B_{\rm ref})\big)^+ .}
\]
It is exactly the energy bill under the exact dynamics of Lemma~\ref{lem:exactflow}.
Restoring a given amount of energy costs the same in one step or in several steps. For $l_c=m_c=1$ and $C_1>0$, $\phi$ is decreasing but not convex in $b$ (it is concave on $(0.5,B_{\rm ref})$, where $\eta_E^C$ is decreasing).
The integral form of each term reflects the state-of-charge
dependence of the efficiency functions $\eta_E^C$ and $\eta_E^D$
introduced in Section~\ref{subsec:battery}, ensuring that
efficiency losses are correctly accounted for over the entire
range of charge adjustment.\\
 Combining the running cost
\eqref{eq:runningcost} and the terminal cost \eqref{terminalval},
the total continuous-time performance criterion is defined on $[0,T] \times
\mathcal{K} \times \mathcal{V}$ by
\begin{equation}
	\label{perc}
	J(t, x;\alpha) = \mathbb{E}_{t,x}\!\left[\,
	\int_{t}^{T} e^{-\rho(s-t)}\,
	\varphi\bigl(s, X(s), \alpha(s)\bigr)\,ds
	+ e^{-\rho(T-t)}\,\phi\bigl(X(T)\bigr)
	\right],
\end{equation}
where $\mathbb{E}_{t,x}[\,\cdot\,] = \mathbb{E}[\,\cdot\mid
X(t) = x]$ denotes the conditional expectation given the initial
state $x = (b, l, d, f) \in \mathcal{K}$ and $\rho \geq 0$ is
a constant discount rate reflecting the time preference of the
system manager.

\paragraph{Discrete-time performance criterion}
The discrete-time model is the primary model considered in this paper. On each interval $[t_k,t_{k+1})$, $k=0,\dots,N-1$, the control $\alpha_k$, the exogenous inputs $(L_k,D_k)$, and the seasonal coefficients are held constant (sample-and-hold), consistent with the hourly resolution of the data. Define $h_\rho=(1-e^{-\rho h_N})/\rho$, with $h_\rho=h_N$ if $\rho=0$. For a policy $\alpha\in\mathcal A$ starting from $(n,x)$, the performance criterion is
\begin{equation}
	\label{eq:discrete_perf}
	J(n,x;\alpha)
	=\mathbb E_{n,x}\!\left[
	\sum_{k=n}^{N-1}e^{-\rho(t_k-t_n)}
	\Psi(k,X_k,\alpha_k)
	+e^{-\rho(t_N-t_n)}\phi(X_N)
	\right]
\end{equation}
where $\Psi(k,x,a)=h_\rho\,\varphi(t_k,x,a), k=0,\dots,N-1$.  The step cost $\Psi$ is a left-point approximation of the running cost in~\eqref{perc}. Indeed, when $X$ is frozen at $x$ over the step, it approximates
$\mathbb E[\int_{t_k}^{t_{k+1}}e^{-\rho(s-t_k)}\varphi(s,X(s),a)\,ds\mid X_k=x]$
with an error of order $O(h_N^2)$. Section~\ref{subsec:budget} quantifies the resulting time-discretization and model-form errors, which arise from neglecting intra-step variations in $\mu_P$ and $\mu_D$ and demand noise, and from enforcing $a\in\mathcal V$ only at the discrete decision times.

\subsection{Dynamic Programming Equation}
\label{subsec:dynamic_programming}

The objective is to minimize the discrete-time performance criterion
\eqref{eq:discrete_perf} over all admissible controls $\alpha \in \mathcal{A}$.
To this end, the value function is defined, for each $x \in \mathcal{K}$ and
$n = 0, 1, \ldots, N$, by
\begin{align}
	V(n, x) = \inf\limits_{\alpha \in \mathcal{A}} J(n, x;\alpha),
\end{align}
and a control $\alpha^{*} \in \mathcal{A}$ is called optimal if
$V(n, x) = J(n, x; \alpha^{*})$ for all $(n,x)$.

\begin{assumption}[Growth]\label{assum:growth}
There exist a continuous function ${\Upsilon}:\mathcal K\to[1,\infty)$ and constants ${M_1,M_2}<\infty$ such that, for all $n\in\{0,\ldots,N-1\}$, $x\in\mathcal K$ and $a\in\mathcal V(n,x)$,
\[
|\varphi(t_n,x,a)|\le {M_1}\,{\Upsilon}(x)
\qquad\text{and}\qquad
\mathbb E\bigl[{\Upsilon}\bigl(\mathcal T(n,x,a,\mathcal E_{n+1})\bigr)\bigr]\le {M_2}\,{\Upsilon}(x).
\]
Moreover, for every $M\ge1$ there is a measurable $g_M:\mathbb R^3\to[0,\infty)$ with $\mathbb E[g_M(\mathcal E_{n+1})]<\infty$ such that ${\Upsilon}(\mathcal T(n,x,a,\varepsilon))\le g_M(\varepsilon)$ for all $\varepsilon\in\mathbb R^3$, all $x\in\mathcal K$ with ${\Upsilon}(x)\le M$ and all $a\in\mathcal V(n,x)$.
\end{assumption}
\noindent For the model of Section~\ref{sec:dynamicsstate}, the assumption is satisfied by the weight function ${\Upsilon}(x)=1+e^{2d}+f^2$, as the following lemma shows. The weight depends only on the demand and price components. The battery SoC is bounded, and the PV production satisfies $0\le P_V\le\mu_P$, that is, $L\le0$, as required in Section~\ref{subsec:PVproduction} and ensured by the choice of the parameters (Assumption~\ref{assum:Lneg}) and by the truncation of $\mathcal L$.

\begin{lemma}[Growth bound]\label{lem:growth}
Let ${\Upsilon}(x)=1+e^{2d}+f^2$ for $x=(b,l,d,f)^\top\in\mathcal K$. Then Assumption~\ref{assum:growth} holds with
\begin{equation}\label{eq:growthconst}
{M_1}=\max\Bigl\{\tfrac12(m_D{f_{\max}}+A)+A{f_{\max}}+\gamma_{\rm degr}\bar a,\ \tfrac12m_D(1+{f_{\max}}),\ \tfrac12(m_D+A)\Bigr\},
\qquad
{M_2}=1+e^{2\bar\Sigma_D^2}+\bar\Sigma_F^2,
\end{equation}
where  $m_D=\max\limits_n e^{\mu_D(t_n)},\quad
A=\max\limits_n\mu_P(t_n)+\bar a,\quad
{f_{\max}}=\max\limits_n|\mu_F(t_n)|+{\iota_S}+{\iota_{\rm dev}},$  $\bar a=\max\{\overline C_{ch},\overline C_{dis}\},$ and $\bar\Sigma_\dagger=\max\limits_n\Sigma_\dagger(n),\ \dagger\in\{D,F\}.$

\medskip\noindent
Moreover, the terminal cost satisfies $|\phi(x)|\le {M_T}\,{\Upsilon}(x)$ with $${M_T}=B_c\bigl[{\gamma_{\rm pen}}H_C(B_{\rm ref})+{\gamma_{\rm liq}}\bigl(H_D(\overline b)-H_D(B_{\rm ref})\bigr)\bigr].$$
Finally, the local domination holds for every $M\ge1$ with
$g_M(\varepsilon)=1+2M+M\,e^{2\bar\Sigma_D|\varepsilon^D|}+2\bar\Sigma_F^2(\varepsilon^F)^2$.
\end{lemma}
\noindent The proof is given in Appendix~\ref{appendix:growth}.

\begin{theorem}[Bellman equation]
	\label{thm:bellman}
	Under Proposition~\ref{prop:invariance} and Assumption~\ref{assum:growth}, for $n = 0, 1, \ldots, N-1$ the value
	function is continuous in $x$ and satisfies
	\begin{align}
		\label{eq:bellman}
		\begin{cases}
			\displaystyle V(n, x) = \min\limits_{a \in \mathcal{V}(n,x)}
			\Bigl\{
			\Psi(n, x, a)
			+ e^{-\rho h_N}\,\mathbb{E}\bigl[V(n+1,\,
			\mathcal{T}(n, x, a, \mathcal{E}_{n+1}))\bigr]
			\Bigr\}, \\[8pt]
			V(N, x) = \phi(x).
		\end{cases}
	\end{align}
	The minimum is attained by a measurable decision rule
	\begin{align}
		\label{eq:optimal_rule}
		\widetilde{\alpha}^{*}(n, x) \in \operatorname*{arg\,min}_{a \in
			\mathcal{V}(n,x)}
		\Bigl\{
		\Psi(n, x, a)
		+ e^{-\rho h_N}\,\mathbb{E}\bigl[V(n+1,\,
		\mathcal{T}(n, x, a, \mathcal{E}_{n+1}))\bigr]
		\Bigr\}.
	\end{align}
	The control $\alpha^*_n=\widetilde\alpha^*(n,X^*_n)$ is optimal among all feasible policies $\alpha \in \mathcal{A}$. Moreover, $V$ is the unique finite-valued solution of~\eqref{eq:bellman} for which the continuation expectations are well defined.
\end{theorem}

\begin{proof}
	The theorem follows from~\cite[Theorem~2.4.6]{bauerle2011markov}, together with the Verification Theorem~2.3.7 and the Structure Theorem~2.3.8 of the finite-horizon theory in~\cite[Sect.~2.3--2.4]{bauerle2011markov}.
	These results apply to the Markov decision process on $\mathcal K$ with transition kernel
	$$Q_n(\Theta\mid x,a)=\mathbb P\bigl(\mathcal T(n,x,a,\mathcal E_{n+1})\in\Theta\bigr)$$
	for Borel sets $\Theta\subset\mathcal K$,
	rewards $-q^n\Psi(n,\cdot,\cdot)$ and terminal reward $-q^N\phi$, where $q=e^{-\rho h_N}$; its value function is $-q^nV(n,\cdot)$.
	Lemma~\ref{lem:growth} shows that our model satisfies the required growth conditions: ${\Upsilon}$ bounds the positive parts of the rewards and satisfies the corresponding growth estimate for the transition kernel, while the local domination condition ensures the upper semicontinuity of
	$$(x,a)\longmapsto\int_{\mathcal K}v(y)\,Q_n(dy\mid x,a)$$
	for upper semicontinuous functions $v$ satisfying $v^+\le {c_v}{\Upsilon}$.
	Moreover, Proposition~\ref{prop:invariance} gives nonempty compact action sets $\mathcal V(n,x)$ depending continuously on $x$, and $\Psi$, $\phi$ and $\mathcal T$ are continuous.
	Consequently, the Bellman equation~\eqref{eq:bellman}, the measurable minimizer~\eqref{eq:optimal_rule} and the optimality of $\alpha^*$ among all feasible policies $\alpha \in \mathcal{A}$ follow.
	Continuity of $V$ follows by backward induction from Berge's maximum theorem and the dominated convergence theorem, using the two-sided bounds on $|\Psi|$ and $|\phi|$ (hence on $|V|$) together with the local domination bound $g_M$ from Lemma~\ref{lem:growth}.
	Finally, uniqueness among finite-valued solutions with well-defined continuation expectations follows by backward induction, since the right-hand side of~\eqref{eq:bellman} depends on $V(n+1,\cdot)$ only.
\end{proof}

In principle, the recursion~\eqref{eq:bellman} can be solved backward from $N$ to $0$. In practice, two difficulties arise: the conditional expectation has no closed form, and the minimization over the continuum $\mathcal V(n,x)$ must be discretized. Section~\ref{sec:numerical_bellman} discretizes the state space and the action set, approximates the expectation by two schemes, and analyses the resulting error; the resulting procedure is Algorithm~\ref{alg:backward_quantization}.

\section{Numerical Solution to the Bellman Equation}
\label{sec:numerical_bellman}

This section addresses the numerical resolution of the Bellman equation~\eqref{eq:bellman}.
Three steps structure the approach.
First, we discretize the state and action spaces.
The unbounded components of the state are truncated, and the state space is replaced by a finite grid $\widetilde{\mathcal{X}}$ in Section~\ref{subsec:state_discretization}.
The action set is replaced by $n_a$ equidistant points of $\mathcal V(n,x)$.
Second, we approximate the conditional expectation by two schemes.
The Markov chain scheme of Section~\ref{subsec:markov_chain} replaces the Gaussian kernel by its cell masses on the grid.
Optimal quantization, in Sections~\ref{subsec:optimal_quantization}--\ref{subsec:quantization_bellman}, replaces the Gaussian noise by a discrete variable on an optimal grid.
Third, Section~\ref{subsec:erroranalysis} analyses the error of both schemes, and Section~\ref{subsec:complexity} analyses their complexity.
Both schemes reduce the recursion to a pointwise minimization over a finite action set at every node and time step.

\subsection{State Space Discretization}
\label{subsec:state_discretization}

The state process comprises four components: $B_n$, $L_n$, $D_n$, and
$F_n$. Since $B_n$ represents the relative state of charge of the battery,
it naturally takes values in the bounded interval
$\overline{\mathcal{B}} = [\underline{b},\, \overline{b}]$. The remaining
components $L_n$, $D_n$, and $F_n$ are normally distributed and defined
on unbounded domains; a truncation is therefore required.
We confine each component to $k$ stationary standard deviations (the three-sigma rule~\cite{pukelsheim1994three} corresponds to $k=3$):
\begin{align}
	\overline{\mathcal{L}}
	= \Bigl[\mu_L - \frac{k\,\overline{\sigma}_L}{\sqrt{2\beta_L}},\;
	\min\Bigl\{0,\mu_L + \frac{k\,\overline{\sigma}_L}{\sqrt{2\beta_L}}\Bigr\}\Bigr],
	\quad
	\overline{\mathcal{D}}
	= \Bigl[-\frac{k\,\overline{\sigma}_D}{\sqrt{2\beta_D}},\;
	\frac{k\,\overline{\sigma}_D}{\sqrt{2\beta_D}}\Bigr],\quad
	\overline{\mathcal{F}}
	= \Bigl[-\frac{k\,\overline{\sigma}_F}{\sqrt{2\beta_F}},\;
	\frac{k\,\overline{\sigma}_F}{\sqrt{2\beta_F}}\Bigr],
\end{align}
where, for $\dagger \in \{L, D, F\}$, $\overline{\sigma}_{\dagger} = \max\limits_{t \in [0,T]} \sigma_{\dagger}(t)$ (for $L$ the effective volatility {$\lambda_L\sigma_L$}). The cap at $0$ in $\overline{\mathcal L}$ enforces $0\le P_V\le\mu_P$ on the grid (Assumption~\ref{assum:Lneg}). We use $k=4$. For the (essentially i.i.d.) hourly demand variable, the three-sigma box is left at some date of a week with probability $1-(1-0.0027)^{168}\approx0.37$, which clips the demand peaks that drive the demand-charge term $(r-a-R_{\rm ref})^+$; for $k=4$ this probability is about $1\%$. The effect of $k$ is quantified in Section~\ref{subsec:budget}.
\begin{remark}[Truncation of $L$]
	\label{rem:Ltrunc}
	The interval $\overline{\mathcal L}$ is bounded on both sides. Its lower end is $\mu_L-k\,\overline{\sigma}_L/\sqrt{2\beta_L}$. Its upper end is the smaller of $0$ and $\mu_L+k\,\overline{\sigma}_L/\sqrt{2\beta_L}$. On $\overline{\mathcal L}$ one has $0\le P_V\le\mu_P$ \emph{by construction}. With the calibrated values of Table~\ref{tab111} ($\mu_L=-0.58$, $\sigma_L=0.23$, $\beta_L=1.11$) and $\lambda_L=0.1$, the stationary standard deviation is $\lambda_L\sigma_L/\sqrt{2\beta_L}\approx0.0154$. For $k=4$ this gives $\overline{\mathcal L}\approx[-0.64,\,-0.52]$, and the cap at $0$ is not active since $\mu_L+4\,\lambda_L\sigma_L/\sqrt{2\beta_L}\approx-0.52<0$. For $k=3$ the upper end would be $\approx-0.53$. In stationarity, $\mathbb{P}(L<0)=\Phi(37.6)\approx1$. The cap therefore has no effect in the base case.
\end{remark}
The resulting truncated state space is $	\overline{\mathcal{X}}
= \overline{\mathcal{B}} \times \overline{\mathcal{L}} \times
\overline{\mathcal{D}} \times \overline{\mathcal{F}}.$
Each component interval is then covered by a uniform grid. Let $N_B$,
$N_L$, $N_D$, and $N_F$ denote the number of grid points assigned to
$\overline{\mathcal{B}}$, $\overline{\mathcal{L}}$, $\overline{\mathcal{D}}$,
and $\overline{\mathcal{F}}$, respectively, with grid nodes
\begin{align*}
	\underline{b} = b_1 < \cdots < b_{N_B} = \overline{b}, \quad
	\underline{l} = l_1 < \cdots < l_{N_L} = \overline{l}, \quad
	\underline{d} = d_1 < \cdots < d_{N_D} = \overline{d}, \quad
	\underline{f} = f_1 < \cdots < f_{N_F} = \overline{f}.
\end{align*}
The discretized state space is accordingly defined as $	\widetilde{\mathcal{X}}
= \widetilde{\mathcal{B}} \times \widetilde{\mathcal{L}} \times
\widetilde{\mathcal{D}} \times \widetilde{\mathcal{F}},$
where $\widetilde{\mathcal{B}} = \{b_1, \ldots, b_{N_B}\}$,
$\widetilde{\mathcal{L}} = \{l_1, \ldots, l_{N_L}\}$,
$\widetilde{\mathcal{D}} = \{d_1, \ldots, d_{N_D}\}$, and
$\widetilde{\mathcal{F}} = \{f_1, \ldots, f_{N_F}\}$. A generic element
of $\widetilde{\mathcal{X}}$ takes the form $x = (b_{m_1}, l_{m_2},
d_{m_3}, f_{m_4})$, with multi-index $(m_i)_{i=1}^{4} \in \mathcal{N}
= \prod_{\dagger \in \{B,L,D,F\}} \mathcal{N}_{\dagger}$ and
$\mathcal{N}_{\dagger} = \{1, \ldots, N_{\dagger}\}$.

The value function and the policy are computed at the nodes of $\widetilde{\mathcal X}$. Off-grid values are obtained as follows: in the \emph{deterministic} coordinate $b$ by linear interpolation, and in the stochastic coordinates $(l,d,f)$ by projection on the nearest node (induced by the cell masses or by the quantizer). Nearest-node projection in $b$ is avoided because the self-discharge per step ($\le 0.0041\,b \approx 0.003$ at $b=0.7$) and any charging increment below $\tfrac12\Delta b = 0.0102$ ($0.2$~kWh for $B_c = 20$~kWh) would be rounded to zero. Consequently, an idle battery would never self-discharge, introducing a systematic upward drift (quantified in Section~\ref{subsec:budget}). Linear interpolation instead introduces a numerical diffusion of order $\Delta b^2$.

\subsection{Markov Chain Approach}
\label{subsec:markov_chain}
The Markov chain scheme approximates the controlled process $X$ by a controlled Markov chain on the grid $\widetilde{\mathcal X}$.
In the stochastic coordinates, its transition probabilities are the \emph{cell masses} of the Gaussian transition law.
For $\dagger\in\{L,D,F\}$ and a node $y_p$ of the $\dagger$-grid, the cell $C^\dagger_p$ is the set of points of $\mathbb R$ that are closer to $y_p$ than to any other node.
The two outermost cells extend to $-\infty$ and $+\infty$, so that $\{C^\dagger_p\}_{p=1}^{N_\dagger}$ is a partition of $\mathbb R$.
The approximating chain is Markov by construction, since it is defined directly through the one-step law.

Let $x_i=(b_{i_1},l_{i_2},d_{i_3},f_{i_4})$ be a node and $a\in\mathcal V(n,x_i)$ an action.
Let $b'=\mathcal T^B(n,x_i,a)\in[\underline b,\overline b]$ be the new battery state, and let $b_k\le b'\le b_{k+1}$ ($1\le k\le N_B-1$) be the two neighbouring nodes.
The battery coordinate is not projected onto a node.
Its mass is split linearly between $b_k$ and $b_{k+1}$ with the weights
$$\omega_k(b')=\frac{b_{k+1}-b'}{b_{k+1}-b_k},\qquad \omega_{k+1}(b')=\frac{b'-b_k}{b_{k+1}-b_k},$$
and $\omega_{j_1}(b')=0$ for all other $j_1$.
Let $\mathbb P_{i,j}(n,a)$ be the probability of moving from $x_i$ at time $n$ to the node $x_j=(b_{j_1},l_{j_2},d_{j_3},f_{j_4})$ at time $n+1$.
With the notation of Proposition~\ref{prop:transition},
\begin{align}
	\label{eq:transition_prob}
	\mathbb{P}_{i,j}(n,a)
	&= \omega_{j_1}\bigl(\mathcal{T}^B(n,x_i,a)\bigr)
	\ \mathbb{P}\!\left(\mathcal{T}^L(n, x_i, a,
	\mathcal{E}_{n+1}) \in C_{j_2}^L\right)
	\ \mathbb{P}\!\left(\mathcal{T}^D(n, x_i, a,
	\mathcal{E}_{n+1}) \in C_{j_3}^D\right)\nonumber\\
	&\quad\times\ \mathbb{P}\!\left(\mathcal{T}^F(n, x_i, a,
	\mathcal{E}_{n+1}) \in C_{j_4}^F\right).
\end{align}
{The first factor in~$\mathbb P_{i,j}(n,a)$ is the interpolation weight of the battery node $b_{j_1}$, evaluated at the new state $b^\prime=\mathcal T^B(n,x_i,a)$. It is deterministic, since $\mathcal T^B$ does not depend on $\mathcal E_{n+1}$, and it is non-zero only for the two neighbouring nodes of $b^\prime$.}
The factorization uses that the components of $\mathcal E_{n+1}$ are independent.
The map $\mathcal T^L$ depends on $(x_i,a,\mathcal E_{n+1})$ only through $l_{i_2}$ and the $L$-component of $\mathcal E_{n+1}$, and likewise for $\mathcal T^D$ and $\mathcal T^F$.
Since $\omega_{j_1}\ge0$, $\sum_{j_1}\omega_{j_1}=1$ and the cells partition $\mathbb R$, the numbers $\mathbb P_{i,j}(n,a)$, $j\in\mathcal N$, form a probability distribution on $\widetilde{\mathcal X}$.
The conditional expectation is approximated by
\begin{align}
	\label{eq:expect_approx}
	\mathbb{E}\!\left[
	V\!\left(n+1,\,
	\mathcal{T}(n, x_i, a, \mathcal{E}_{n+1})\right)
	\right]
	\approx
	\sum_{j \in \mathcal{N}} \mathbb{P}_{i,j}(n,a)\,\widehat{V}(n+1, x_j).
\end{align}
This is equivalent to extending $\widehat{V}(n+1,\cdot)$ piecewise linearly in $b$ (for each $(L,D,F)$ grid node), evaluating that interpolant at $b'=\mathcal{T}^B(n,x_i,a)$, and taking the expectation with respect to the $(L,D,F)$ cell transition probabilities.
Hence the $(L,D,F)$-transition matrix is the Kronecker product of three small matrices, of sizes $N_L\times N_L$, $N_D\times N_D$ and $N_F\times N_F$, which is computed once; see Section~\ref{subsec:complexity}.

\subsection{Optimal Quantization}
\label{subsec:optimal_quantization}

Optimal quantization provides a framework for approximating
the distribution of a continuous random vector by that of a discrete
counterpart supported on a finite set of points. Given a random vector
$\xi$ taking values in $\mathbb{R}^d$ with finite $p$-th moment, defined
on $(\Omega, \mathcal{G}, \mathbb{P})$ with distribution $\mu$, the idea
is to approximate $\xi$ by a discrete random vector $\widehat{\xi}$
concentrated on a grid $\Gamma = \{\xi_1, \ldots, \xi_{N_q}\} \subset
\mathbb{R}^d$ of cardinality $N_q \in \mathbb{N}$, referred to as a
quantization grid.

\begin{definition}
	\label{def:quantizer}
	An $N_q$-quantizer is a Borel measurable mapping $g_{N_q} : \mathbb{R}^d \to
	\Gamma \subset \mathbb{R}^d$ defined by
	$$
		g_{N_q}(z) = \sum_{i=1}^{N_q} \xi_i\,
		\mathds{1}_{C_i(\Gamma)}(z),
		\quad z \in \mathbb{R}^d,
	$$
	where $\bigl(C_i(\Gamma)\bigr)_{1 \leq i \leq N_q}$ is a Borel partition
	of $(\mathbb{R}^d, \mathcal{B}^d)$ satisfying
	$$
		C_i(\Gamma) \subset
		\Bigl\{ z \in \mathbb{R}^d :
		|z - \xi_i| \leq \min\limits_{1 \leq j \leq N_q} |z - \xi_j|
		\Bigr\},
	$$
	with $|\cdot|$ denoting the Euclidean norm. Such a partition is called
	the Voronoi partition induced by $\Gamma$.
\end{definition}

The mapping $g_{N_q}$, also written $\widehat{\xi}$, is the nearest-neighbor
projection of $\xi$ onto $\Gamma$. Each weight $\mu_i = \mathbb{P}(\xi \in C_i(\Gamma))$
is the mass of the $i$-th Voronoi cell, and the quality of the approximation is measured by the $L^p$-quantization error
\begin{align}
	\label{eq:quant_error}
	e_{p,N_q}(\xi, \Gamma)
	= \bigl\|\xi - \widehat{\xi}\bigr\|_p
	= \left(
	\sum_{i=1}^{N_q} \int_{C_i(\Gamma)}
	|z - \xi_i|^p\, \mu(dz)
	\right)^{1/p}.
\end{align}
An \emph{optimal quantizer} $\Gamma^*$ minimizes $e_{p,N_q}$ over all grids of size at most $N_q$.

We recall the facts used below (see Graf and Luschgy~\cite{graf2000foundations} and Pag\`es~\cite{pages1998space}).
\begingroup
\renewcommand{\labelenumi}{(\roman{enumi})}
\begin{enumerate}
\item An optimal quantizer exists for every $N_q\le\mathrm{card}(\mathrm{supp}\,\mu)$ and $N_q\mapsto e_{p,N_q}(\xi,\Gamma^*)$ is strictly decreasing to $0$; it is unique in dimension one for log-concave densities, in particular for the Gaussian, but not in general in higher dimension.
\item (Zador) For $\mu$ with density and $\xi\in L^{p+\delta}$, $\lim_{N_q}N_q^{1/d}e_{p,N_q}(\xi,\Gamma^*)=Q_p(\mu)^{1/p}\in(0,\infty)$; together with Pierce's lemma this gives $e_{p,N_q}=O(N_q^{-1/d})$, with an explicit non-asymptotic constant.
\item (Stationarity, $p=2$ only) Any quadratic optimal quantizer, for the Euclidean norm and with $\mu$-null Voronoi boundaries, satisfies $\mathbb E[\xi\mid\widehat\xi]=\widehat\xi$; the Lloyd iteration is the associated fixed-point algorithm. Stationarity is what makes the quantization of a smooth functional second-order accurate (Remark~\ref{rem:rates}).
\end{enumerate}
\endgroup
\paragraph{Dimension} {The noise vector $\mathcal E_{n+1}=(\mathcal E^L_{n+1},\mathcal E^D_{n+1},\mathcal E^F_{n+1})^\top$ has three components. In the numerical experiments, however, the price is deterministic, so that the transition depends only on $(\mathcal E^L_{n+1},\mathcal E^D_{n+1})$. Consequently, the vector to be quantized has law $\mathcal N(0,I_2)$ and dimension $d=2$. We compute its quadratic optimal $N_q$-quantizers, for $N_q$ up to $1000$, by the deterministic Lloyd iteration. For this purpose, the Gaussian density is discretized on a fine tensor-product quadrature grid (mesh $0.05$, resp.\ $0.025$ for $N_q>300$), and the iteration is started from an equal-mass lattice. The weight $w_j$ is the quadrature mass of the $j$-th Voronoi cell. Precomputed optimal grids~\cite{pages1998space} can be used instead. For a stochastic price, the same procedure applies with $d=3$. Note that projecting a $3$-D optimal quantizer onto two coordinates does \emph{not} give an optimal $2$-D quantizer.}

\newpage
\subsection{Application to the Bellman Equation}
\label{subsec:quantization_bellman}
\begingroup
\setlength{\abovedisplayskip}{4pt plus 1pt minus 2pt}
\setlength{\belowdisplayskip}{4pt plus 1pt minus 2pt}
\setlength{\abovedisplayshortskip}{2pt}
\setlength{\belowdisplayshortskip}{4pt}

For a node $x_i$, a date $n$ and an action $a\in\mathcal V(n,x_i)$, let $\{\xi^*_1,\dots,\xi^*_{N_q}\}$ with weights $\{w_1,\dots,w_{N_q}\}$ be the optimal quantizer of the noise vector. The first-level approximation is
\begin{align}
	\label{eq:quant_approx1}
	\mathbb{E}\!\left[
	V\!\left(n+1,\, \mathcal{T}(n, x_i, a, \mathcal{E}_{n+1})\right)
	\right]
	\approx
	\sum_{j=1}^{N_q}
	V\!\left(n+1,\, \mathcal{T}(n, x_i, a, \xi_j^*)\right) w_j .
\end{align}
The image points $\mathcal T(n,x_i,a,\xi_j^*)$ are not nodes.
We replace $V(n+1,\cdot)$ by the computed approximation $\widehat V(n+1,\cdot)$.
Let $\mathrm{Proj}_j$ be the state whose battery coordinate is $\mathcal T^B(n,x_i,a)$ and whose coordinates $(l,d)$ are those of $\mathcal T(n,x_i,a,\xi_j^*)$ projected on the nearest node of $\widetilde{\mathcal L}\times\widetilde{\mathcal D}$.
For a stochastic price, the coordinate $f$ is projected as well.
The value $\widehat V(n+1,\mathrm{Proj}_j)$ is evaluated off the grid in $b$ by linear interpolation.
We obtain
\begin{align}
	\label{eq:quant_approx2}
	\mathbb{E}\!\left[
	V\!\left(n+1,\, \mathcal{T}(n, x_i, a, \mathcal{E}_{n+1})\right)
	\right]
	\approx
	\sum_{j=1}^{N_q} \widehat V\!\left(n+1,\, \mathrm{Proj}_j\right) w_j .
\end{align}
As $N_q\to\infty$ the right-hand side converges to the expectation of the nearest-node-projected value, which is the Markov chain expectation~\eqref{eq:expect_approx}.
Both schemes use the same grid and the same $\widehat V(n+1,\cdot)$, so their difference isolates the error of the expectation.
Substituting~\eqref{eq:quant_approx2} into~\eqref{eq:bellman} gives a pointwise minimization over the finite action grid $\widetilde{\mathcal V}(n,x_i)$, which is solved by Algorithm~\ref{alg:backward_quantization}.

\begin{algorithm}[H]
	\caption{Backward recursion with Markov chain or optimal quantization expectation}
	\label{alg:backward_quantization}
	\small
	\begin{spacing}{1.0}
		\noindent\textbf{Input:} Grids of $\widetilde{\mathcal{X}}$ and the $n_a$-point action grids $\widetilde{\mathcal V}(n,x)\subset\mathcal V(n,x)$, step cost $\Psi$, terminal cost $\phi$, transition operator $\mathcal{T}$, choice of expectation scheme (Markov chain cell-mass method or optimal quantization with $(\xi^*_j,w_j)_{j=1}^{N_q}$).\\
		\noindent\textbf{Output:} Approximate value function $\widehat{V}(n, x_i)$
		and decision rule $\widehat{\alpha}^*(n, x_i)$ for all
		$x_i \in \widetilde{\mathcal{X}}$, $n = 0, \ldots, N$.
		
		\vspace{0.3em}
		\noindent\textbf{Initialization.} Set $\widehat{V}(N, x_i) = \phi(x_i)$ for all nodes $x_i \in \widetilde{\mathcal{X}}$. Compute the cell-mass transition matrices (for the Markov chain scheme) or the nearest-node projection maps of the quantized transitions (for optimal quantization).
		
		\noindent\textbf{Backward pass.} For $n = N-1, \ldots, 0$:\\
		{\noindent\hspace*{1em}(a) at all nodes, compute the expected continuation
		$$\widehat U(n,b_{i_1},l_{i_2},d_{i_3})\approx\mathbb E\Bigl[\widehat V\Bigl(n+1,\bigl(b_{i_1},\,\mathcal T^L(n,x_i,a,\mathcal E_{n+1}),\,\mathcal T^D(n,x_i,a,\mathcal E_{n+1})\bigr)\Bigr)\Bigr]$$
		by~\eqref{eq:expect_approx} or~\eqref{eq:quant_approx2}, with $\mathcal T^B(n,x_i,a)$ replaced by the node value $b_{i_1}$ (since $\mathcal T^L$ and $\mathcal T^D$ do not depend on $a$, neither does $\widehat U$);\\
		\noindent\hspace*{1em}(b) for every node $x_i=(b_{i_1},l_{i_2},d_{i_3})$ and every candidate action $a\in\widetilde{\mathcal V}(n,x_i)$, evaluate $\mathcal T^B(n,x_i,a)$ and interpolate $\widehat U(n,\cdot,l_{i_2},d_{i_3})$ linearly in $b$ at this point;\\
		\noindent\hspace*{1em}(c) set
		\begin{align*}
			\widehat{V}(n, x_i)
			&= \min\limits_{a\in\widetilde{\mathcal V}(n,x_i)}
			\Bigl\{
			\Psi(n, x_i, a)
			+ e^{-\rho h_N}\,\widehat U\bigl(n,\mathcal T^B(n,x_i,a), l_{i_2}, d_{i_3}\bigr)
			\Bigr\},
		\end{align*}
		and record the minimizer $\widehat{\alpha}^*(n, x_i)$.}
	\end{spacing}
\end{algorithm}
\endgroup

\subsection{Complexity}
\label{subsec:complexity}
Let $N_x=N_BN_LN_D$ be the number of nodes. Step~(a) of Algorithm~\ref{alg:backward_quantization} costs, per time step, $O(N_B\,N_LN_D(N_L+N_D))$ for the Markov chain scheme (two small matrix products per value of $b$, because the $(L,D,F)$-kernel is a Kronecker product), and $O(N_B\,N_LN_D\,N_q)$ for quantization (a weighted sum of $N_q$ values per node, that is, a sparse matrix of $N_q$ non-zeros per row). Steps~(b)--(c) cost $O(N_x\,n_a)$ for both. With $N_B=N_L=N_D=50$ the Markov chain step costs about $1.3\cdot10^7$ operations per time step, against $6\cdot10^7$ for $N_q=500$ and $1.3\cdot10^8$ for $N_q=1000$. \emph{For independent noise components quantization is therefore not cheaper than the Markov chain scheme} (CPU times in Table~\ref{tab:conv}). Quantization becomes advantageous in two cases. The first is correlated noise components: the kernel then no longer factorizes, and the Markov chain scheme needs the full $(N_LN_D)^2$ transition matrix. The second is a larger noise dimension. The cost of quantization does not depend on the correlation structure, since a correlated Gaussian vector is obtained from a standard one by a Cholesky factor.

\subsection{Error analysis}
\label{subsec:erroranalysis}
Let $V$ be the value function of~\eqref{eq:bellman} and $\widehat V$ the one computed by Algorithm~\ref{alg:backward_quantization} on $\widetilde{\mathcal X}$ (extended to $\overline{\mathcal X}$ by linear interpolation in $b$ and nearest node in $(l,d)$). The error has six sources: (1)~truncation of the state space; (2)~the state grid, with spacings $\Delta b,\Delta l,\Delta d$; (3)~the action grid, with spacing ${\Delta_a}\le(\overline C_{ch}+\overline C_{dis})/(n_a-1)$; (4)~the expectation: cell masses or quantization with error $e_{2,N_q}$; (5)~the time step $h_N$ (left-point rule, Lie splitting); (6)~the model-form error of the sample-and-hold interpretation of the exogenous inputs. The terms (5)--(6) are properties of the discrete model and are quantified numerically in Section~\ref{subsec:budget}; the following result controls (1)--(4).

\begin{assumption}[Lipschitz regularity]\label{assum:lip}
	For every $n \in \{0,\dots,N\}$, $V(n,\cdot)$ is Lipschitz continuous on $\overline{\mathcal X}$ with constant ${\mathfrak L_n}$ with respect to the Euclidean norm of $(b,l,d)$, and ${\mathfrak L}:=\max\limits_{0\le n\le N}\mathfrak L_n<\infty$.
\end{assumption}
\noindent Assumption~\ref{assum:lip} is natural on the truncated domain: the terminal cost $\phi$ and the stage cost $\Psi$ are Lipschitz on $\overline{\mathcal X}$ (piecewise linear in $(r,a)$ and $C^1$ in $b$ since $\eta_E^C,\eta_E^D$ are bounded away from zero), $\mathcal T$ is Lipschitz, and $\mathcal V$ is non-empty, compact-valued, and Lipschitz in the Hausdorff metric on bounded sets (Proposition~\ref{prop:invariance}(ii)), so pointwise minimization preserves Lipschitz continuity at each backward step; demand enters through $e^{d}$, which is Lipschitz only on bounded sets, hence the truncation.

\begin{proposition}[Total approximation error]\label{prop:error}
	Let Assumption~\ref{assum:lip} hold, and put ${V_{\max}}:=\sup\limits_{n,\,y\in\overline{\mathcal X}}|V(n,y)|$, $\Delta_{\rm grid}=\tfrac12(\Delta l^2+\Delta d^2)^{1/2}$ and ${\bar\Sigma}:=\max\limits_n\max\{\Sigma_L(n),\Sigma_D(n)\}$. Let $\Pi$ be the Euclidean projection of $(b,l,d)$ onto $\overline{\mathcal B}\times\overline{\mathcal L}\times\overline{\mathcal D}$, $\overline V(k+1,\cdot):=V(k+1,\Pi(\cdot))$, and
	\begin{equation}\label{eq:tau}
		\tau_k:=\sup\limits_{x\in\widetilde{\mathcal X},\,a\in\mathcal V(k,x)}\mathbb E\bigl[\,\bigl|(V-\overline V)\bigl(k+1,\mathcal T(k,x,a,\mathcal E_{k+1})\bigr)\bigr|\,\bigr].
	\end{equation}
	Then, for all $n$,
	\begin{equation}\label{eq:err_bound}
		\max\limits_{x\in\widetilde{\mathcal X}}\bigl|V(n,x)-\widehat V(n,x)\bigr|\le\sum_{k=n}^{N-1}e^{-\rho(k-n)h_N}\bigl({\epsilon_{\rm exp}}+{\epsilon_{\rm grid}}+{\epsilon_{\rm act}}+\tau_k\bigr),
	\end{equation}
	where
	\begin{equation}\label{eq:eps}
		{\epsilon_{\rm grid}}={\mathfrak L}\bigl(\Delta_{\rm grid}+\tfrac12\Delta b\bigr),\qquad
		{\epsilon_{\rm act}}={\mathfrak L_a}{\Delta_a},\qquad
		{\epsilon_{\rm exp}}=\begin{cases}{\mathfrak L}\,{\bar\Sigma}\,e_{2,N_q} & \text{(quantization)},\\ 0 & \text{(Markov chain)},\end{cases}
	\end{equation}
	with ${\mathfrak L_a}:=\sup\limits_{k,x}\bigl([\Psi(k,x,\cdot)]_{\rm Lip}+{\mathfrak L}\,[\mathcal T^B(k,x,\cdot)]_{\rm Lip}\bigr)$. For the Markov chain scheme the cell-mass error is contained in ${\epsilon_{\rm grid}}$.
	
	Let $\pi_k:=\sup\limits_{x\in\widetilde{\mathcal X},\,a\in\mathcal V(k,x)}\mathbb P\bigl(\mathcal T(k,x,a,\mathcal E_{k+1})\notin\overline{\mathcal X}\bigr)$, that is, the probability that $(L_{k+1},D_{k+1})$ leaves $\overline{\mathcal L}\times\overline{\mathcal D}$ (the battery component stays in $\overline{\mathcal B}$ by Proposition~\ref{prop:invariance}(i)). If $|V|\le {V_{\max}}$ on $\mathcal K$, then $\tau_k\le2{V_{\max}}\pi_k$. In general, let ${\bar{M}_N=M_T}$, ${\bar{M}_n=h_\rho M_1+e^{-\rho h_N}M_2\,\bar{M}_{n+1}}$ and ${\bar{M}=\max\limits_n\bar{M}_n}$, with ${M_1,M_2,M_T}$ from Lemma~\ref{lem:growth}. Then $|V|\le {\bar{M}}{\Upsilon}$ and
	\begin{equation}\label{eq:tau_bound}
		\tau_k\le {V_{\max}}\pi_k+{\bar{M}}\,S_k\,\pi_k^{1/2},\qquad S_k:=\sup\limits_{x\in\widetilde{\mathcal X},\,a\in\mathcal V(k,x)}\bigl(\mathbb E\bigl[{\Upsilon}(\mathcal T(k,x,a,\mathcal E_{k+1}))^2\bigr]\bigr)^{1/2}<\infty.
	\end{equation}
	In particular, for quantization of $\mathcal N(0,I_2)$, $e_{2,N_q}\sim c\,N_q^{-1/2}$ (Zador). The quantization error then decreases like $N_q^{-1/2}$, and the error saturates at the level $\sum_k({\epsilon_{\rm grid}}+{\epsilon_{\rm act}}+\tau_k)$ fixed by the grid, the action set and the truncation.
\end{proposition}
\noindent The proof is given in Appendix~\ref{appendix:error}.
\begin{remark}[Rates]\label{rem:rates}
The $N_q^{-1/2}$ rate is the worst case for Lipschitz $V$. If $V(n+1,\cdot)$ were $C^{1,1}$ and the quantizer stationary, the first-order term of the Taylor expansion vanishes by $\mathbb E[\xi\mid\widehat\xi]=\widehat\xi$ and the error is $O(e_{2,N_q}^2)=O(N_q^{-1})$ \cite{pages2004optimal}. Here $V$ is piecewise $C^{1,1}$ with kinks (at $r=a$, at the power limits, and at $B_{\rm ref}$), and the nearest-node projection of the grid makes the integrand piecewise constant; Section~\ref{subsec:convergence} reports the rates that are actually observed.
\end{remark}

\section{Numerical Results}
\label{sec:numerical_results}
This section reports the numerical solution of the control problem of Sections~\ref{sec:mathematicalmodel}--\ref{sec:numerical_bellman}. The conditional expectation in the Bellman equation~\eqref{eq:bellman} is approximated by the Markov chain scheme of Section~\ref{subsec:markov_chain}, which serves as benchmark, and by optimal quantization in Section~\ref{subsec:optimal_quantization}. We first fix the parameters in Section~\ref{subsec:parameter_setting} and then show the value function and the decision rule in Section~\ref{subsec:numerical_quantization}. Next, we study the convergence of quantization for $N_q$ up to $1000$ in Section~\ref{subsec:convergence} and quantify the remaining error sources in Section~\ref{subsec:budget}. Finally, we discuss the battery capacity in Section~\ref{subsec:battery_sensitivity}.
All numerical computations of this section were done in MATLAB (R2025b) on a standard workstation. The code reproducing every table and figure is available on request. The calibrated parameters of Appendix~\ref{sec:calibration} are estimated in Python.

\subsection{Parameter Setting}
\label{subsec:parameter_setting}

 {In} all numerical computations, we take the price deterministic and equal to its seasonal component $\mu_F(t)$ in Section~\ref{subsec:calib_price}. The state is $x=(b,l,d)$. We consider four representative weeks, starting on day 15 (winter), 100 (spring), 199 (summer), and 289 (autumn), with horizon $T=168$\,h and hourly decision dates ($N=168$). The calibrated photovoltaic, demand, and price parameters are those of Section~\ref{sec:calibration}; the PV volatility is shrunk by the factor $\lambda_L=0.1$, and the sensitivity to $\lambda_L=1$ is reported in Section~\ref{subsec:budget}. The operating parameters are collected in Table~\ref{tab:params}. They are \emph{modeling assumptions} and not calibrated, that is, ${\iota_S}$, ${\iota_{\rm dev}}$, ${\gamma_{\rm pen}}$, ${\gamma_{\rm liq}}$ and $B_{\rm ref}$ have to be set from the actual tariff and operating contract of the microgrid, and their influence is quantified in Section~\ref{subsec:budget}. The price paid by the household is $F_{\rm buy}=\overline F=\mu_F+0.25$\,EUR/kWh, where $0.25$\,EUR/kWh stands for the network fees and taxes added to the calibrated wholesale seasonality $\mu_F$. The feed-in price is $F_{\rm sell}=\overline F-{\iota_S}=\mu_F+0.10$\,EUR/kWh, which stays positive and below the purchase price.

\begin{table}[h]
	\centering
	\begin{tabular}{l l c l}
		\toprule
		\textbf{Parameter} & \textbf{Symbol} & \textbf{Value} & \textbf{Unit} \\
		\midrule
		\multicolumn{4}{l}{\textbf{Battery storage}} \\
		Capacity & $B_c$ & $20$ & kWh \\
		C-rates (power ratings) & $C_{ch},\,C_{dis}$ & $1,\ 1$ & $\text{h}^{-1}$ ($20$~kW) \\
		Self-discharge rate & $\eta_0$ & $0.0041$ & $\text{h}^{-1}$ \\
		Charging efficiency & $C_0^C,\ C_1^C,\ l_c,\ m_c$ & $0.90,\ 0.20,\ 1,\ 1$ & -- \\
		Discharging efficiency & $C_0^D,\ C_1^D,\ l_d,\ m_d$ & $0.90,\ 0.20,\ 1,\ 1$ & -- \\
		\midrule
		\multicolumn{4}{l}{\textbf{Cost functions}} \\
		Discount rate & $\rho$ & $0$ & -- \\
		Reference consumption & $R_{\rm ref}$ & $2$ & kW \\
		Degradation coefficient & $\gamma_{\rm degr}$ & $0.0005$ & EUR/kWh \\
		Buy--sell spread & ${\iota_S}$ & $0.15$ & EUR/kWh \\
		Demand-charge above $R_{\rm ref}$ & ${\iota_{\rm dev}}$ & $0.10$ & EUR/kWh \\
		Penalty, liquidation price & ${\gamma_{\rm pen}},\ {\gamma_{\rm liq}}$ & $0.45,\ 0.05$ & EUR/kWh \\
		Reference storage level & $B_{\rm ref}$ & $0.7$ & -- \\
		\midrule
		\multicolumn{4}{l}{\textbf{Discretization}} \\
		Horizon, time step & $T,\ h_N$ & $168,\ 1$ & h, h \\
		Grid points $(b,l,d)$, actions & $N_B=N_L=N_D,\ n_a$ & $50,\ 41$ & -- \\
		Truncation, quantizer size & $k,\ N_q$ & $4,\ 200$ (study: $10$--$1000$) & std, -- \\
		\bottomrule
	\end{tabular}
\caption{Operating and discretization parameters of the base setting. The calibrated photovoltaic, demand, and price parameters are given in Appendix~\ref{sec:calibration}.}
\label{tab:params}
\end{table}

\subsection{Value Function and Optimal Decision Rule}
\label{subsec:numerical_quantization}

In this subsection, we show the value function $V$ and the optimal decision rule $\alpha^\star$ computed by optimal quantization ($N_q=200$) for the four seasons, using the calibrated parameters of Appendix~\ref{sec:calibration} and the operating parameters of Table~\ref{tab:params}. Starting from the terminal time $N$, we go backward in time and consider three snapshots: the terminal cost (time $N$), the situation shortly before the end of the horizon ($n=N-12=156$\,h, midday of the last day), and the initial time $t=0$ (midnight). Although the state space is formulated in terms of the deseasonalized demand $d$, we represent the numerical results against $\bar d$ in kWh (hourly energy), since the deseasonalized variable does not provide direct physical intuition for interpreting the value function. The surface plots show $V$ as a function of the battery SoC $b$ and of $\bar d$ {at the mean level $l=\mu_L$ of the latent process, that is, $P_V\approx0.44\,\mu_P$}. Below them, the contour plots show the decision rule $\alpha^\star$ in kW (positive: discharge, negative: charge) over the same $(b,\bar d)$ plane.

\paragraph{Seasonal profiles and terminal time $N$}
\begin{figure}[H]
	\centering
	\includegraphics[width=0.48\linewidth, height=0.3\linewidth]{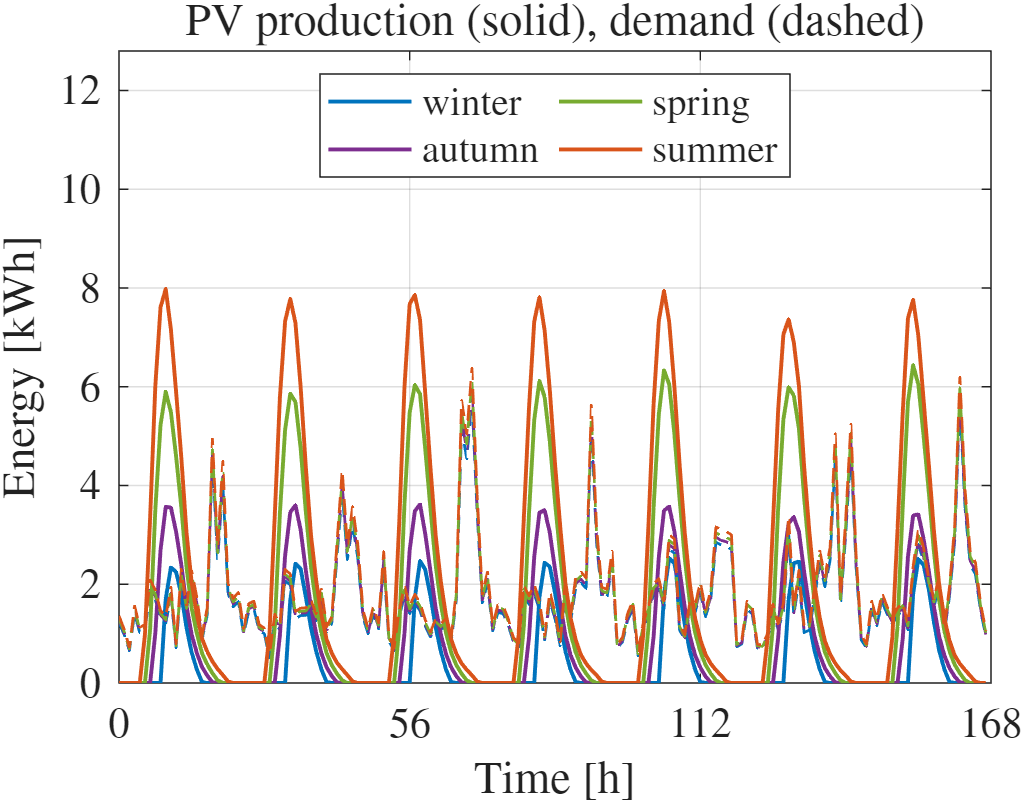}
	\hfill
	\includegraphics[width=0.48\linewidth, height=0.3\linewidth]{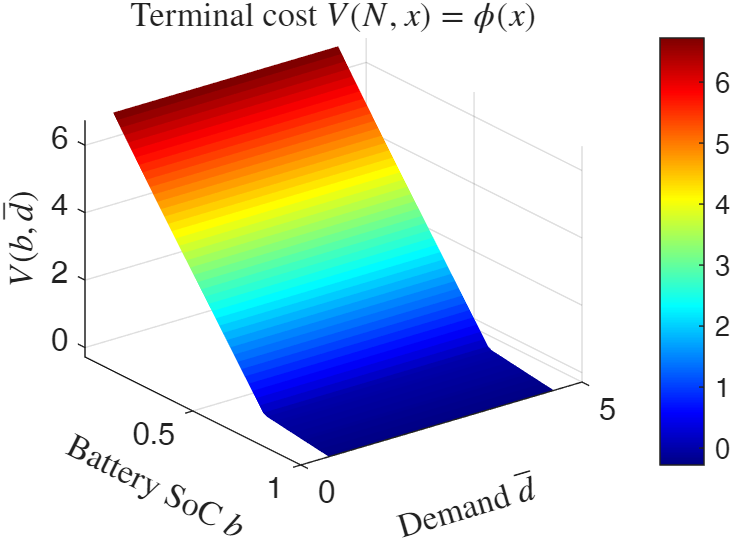}
	\caption{Left: photovoltaic production $P_V$ (solid) and demand $\bar d$ (dashed) in kWh along one simulated week for the four seasons. Right: terminal value function $V(N,x)=\phi(x)$ [EUR] as a function of the battery SoC $b$ and the demand $\bar d$. It vanishes at the reference level $B_{\rm ref}=0.7$, rises linearly as $b$ decreases below $B_{\rm ref}$ (shortfall penalized at ${\gamma_{\rm pen}}$), and decreases slowly as $b$ increases above $B_{\rm ref}$ (surplus credited at ${\gamma_{\rm liq}}$).}
	\label{fig:pv_and_terminal}
\end{figure}

The left panel of Figure~\ref{fig:pv_and_terminal} illustrates the photovoltaic production and the demand $\bar d$ over one simulated week across the four seasons, generated with identical noise paths. Photovoltaic production is strongly seasonal, reaching daily maxima of about $2.5$\,kWh in winter and $8$\,kWh in summer, and vanishing at night. By contrast, demand exhibits a similar level across all seasons with distinct morning and evening peaks. Consequently, the battery can be refilled around midday in spring and summer, whereas midday recharging is scarce in winter. This seasonal asymmetry drives the differences in both the value function and the optimal decision rule analyzed below.

At the terminal time $N$, the value function coincides with the terminal cost $\phi$ defined in Section~\ref{subsec:performance}. As shown in Figure~\ref{fig:pv_and_terminal} (right), $V(N,\cdot)$ is independent of the demand $\bar d$ and decreases with the battery SoC $b$. An empty battery at the end of the week incurs a cost of $\phi(0)=6.72$\,EUR, corresponding to the shortfall below $B_{\rm ref}=0.7$ priced at ${\gamma_{\rm pen}}$. The cost vanishes at $b=B_{\rm ref}$. Above $B_{\rm ref}$, it becomes slightly negative, reaching $\phi(1)=-0.28$\,EUR, because surplus energy is credited only at the low liquidation price ${\gamma_{\rm liq}}$. This kink at $B_{\rm ref}$ strongly shapes the optimal decision rule during the final hours of the horizon.

\newpage
\paragraph{Time $N-12=156$\,h}
\begin{figure}[H]
\centering
\includegraphics[width=0.95\linewidth, height=0.35\linewidth]{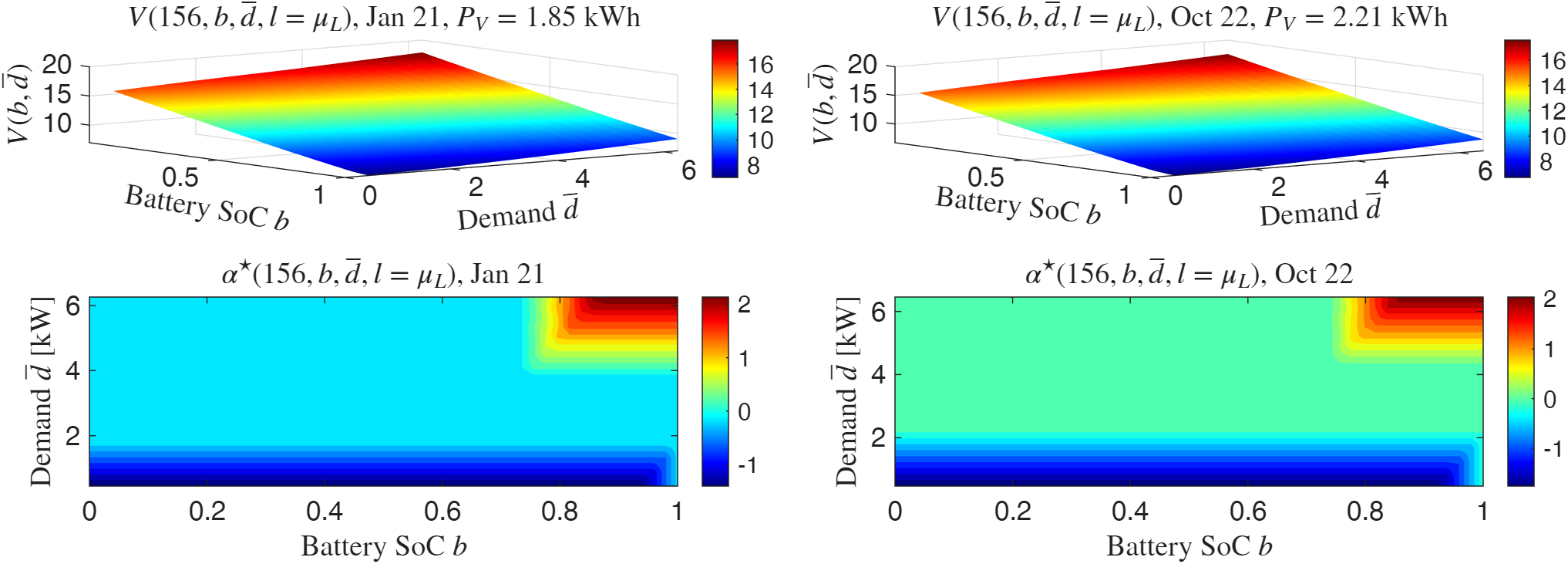}\\[2pt]\vspace*{0.5cm}
\includegraphics[width=0.95\linewidth, height=0.35\linewidth]{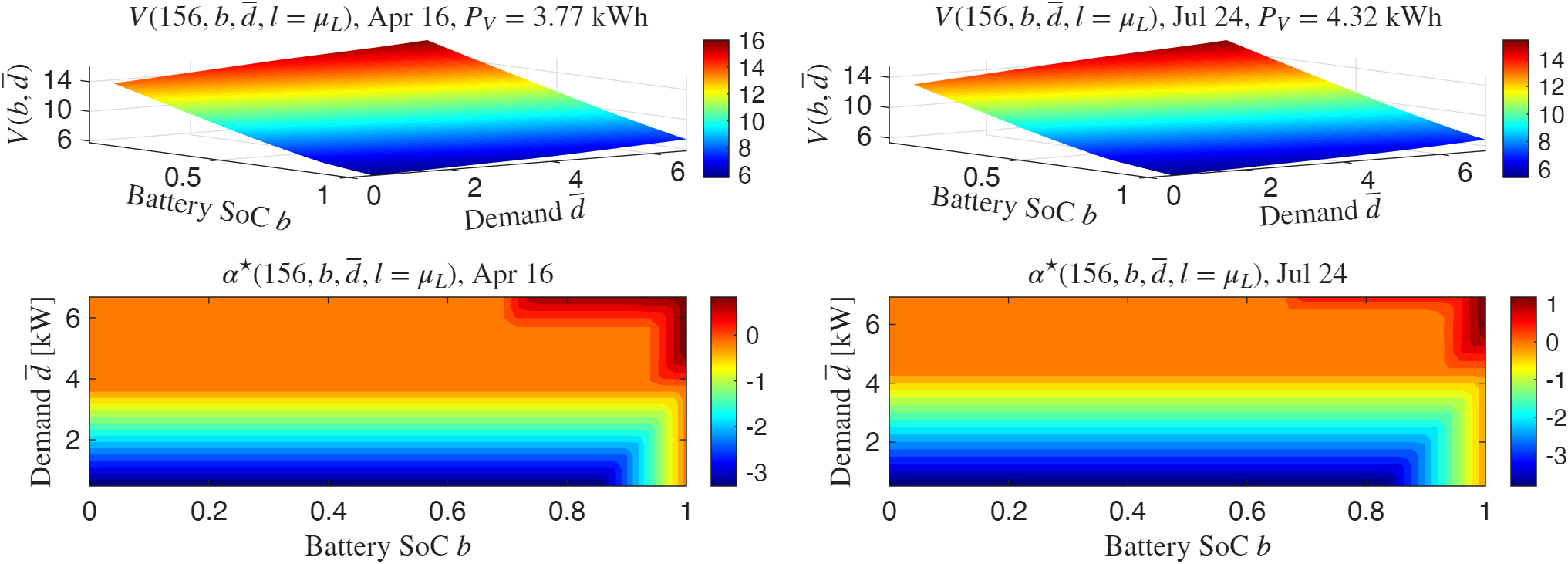}
\caption{Value function $V$ (surface plots) and optimal decision rule $\alpha^\star$ (contour plots, $\alpha^\star>0$ discharge, $\alpha^\star<0$ ), both as functions of the battery SoC $b$ and the demand $\bar d$ {at the mean level $l=\mu_L$ of the latent process, that is, $P_V\approx0.44\,\mu_P$}, at $t_n=156$\,h. Top-left: winter (January 21). Top-right: autumn (October 22). Bottom-left: spring (April 16). Bottom-right: summer (July 24).}
\label{fig:vp156}
\end{figure}
Figure~\ref{fig:vp156} shows the value function and the decision rule at midday of the last day, when the photovoltaic production is $1.85$ (winter), $2.21$ (autumn), $3.77$ (spring) and $4.32$\,kWh (summer) {at the mean level $l=\mu_L$ of the latent process (that is, $P_V\approx0.44\,\mu_P$)}. The value function is increasing in the demand and decreasing in the battery SoC. It ranges from about $7$--$18$\,EUR in winter to $5$--$15$\,EUR in summer, that is, the seasonal differences are small, since only $12$ hours remain. 
The lower panels show the decision rule, with three regimes. First, for intermediate and high demand $\alpha^\star\approx0$: the production covers the demand and the battery is left untouched. Second, for low demand the surplus is stored, $\alpha^\star<0$. The charging power reaches about $-1.4$, $-1.75$, $-3.3$ and $-3.8$\,kW in winter, autumn, spring and summer, and it vanishes as $b\to1$ since only the energy up to the capacity can be stored. Third, for high demand and $b\gtrsim0.7$ the battery discharges, up to about $2.3$\,kW in winter and $1.4$\,kW in summer. The energy above $B_{\rm ref}$ is credited only at ${\gamma_{\rm liq}}=0.05$\,EUR/kWh, so it is more valuable to replace purchases now. Below $b\approx0.7$ there is no discharge, because the energy is needed to reach $B_{\rm ref}$ at the end.

\paragraph{Initial time $t=0$}
\begin{figure}[!t]
	\centering
	\includegraphics[width=0.95\linewidth, height=0.35\linewidth]{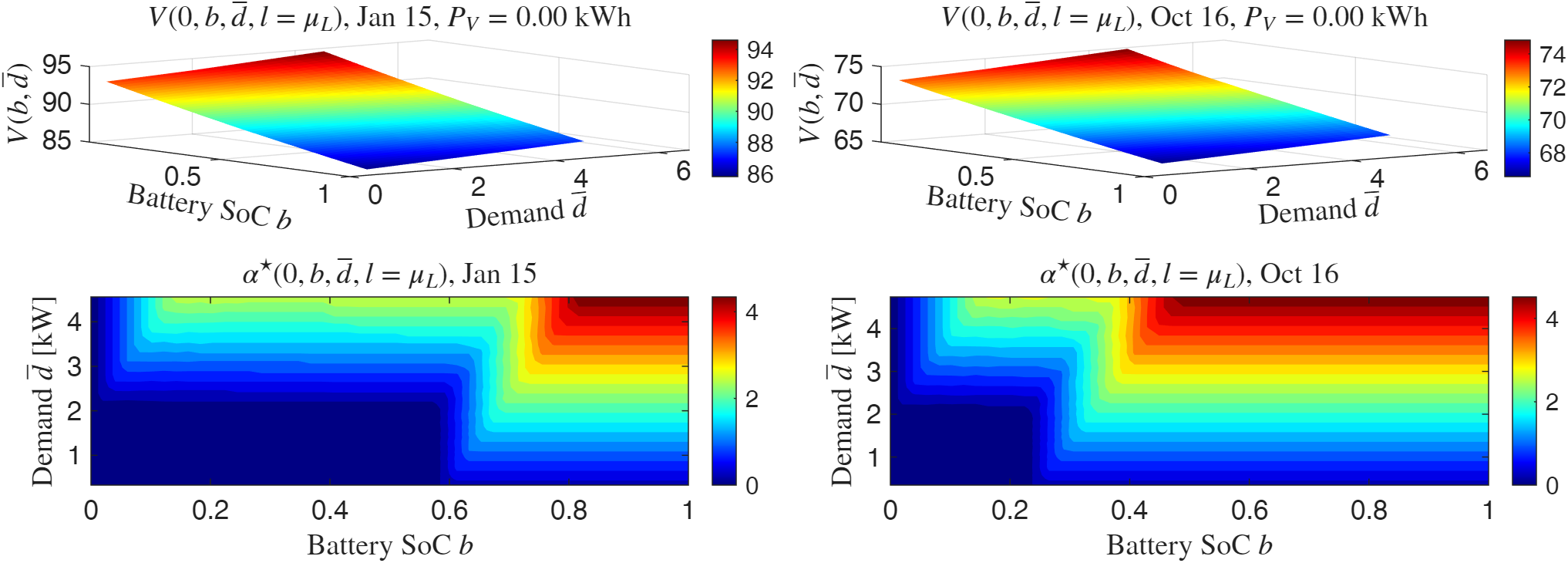}\\[2pt]\vspace*{0.5cm}
	\includegraphics[width=0.95\linewidth, height=0.35\linewidth]{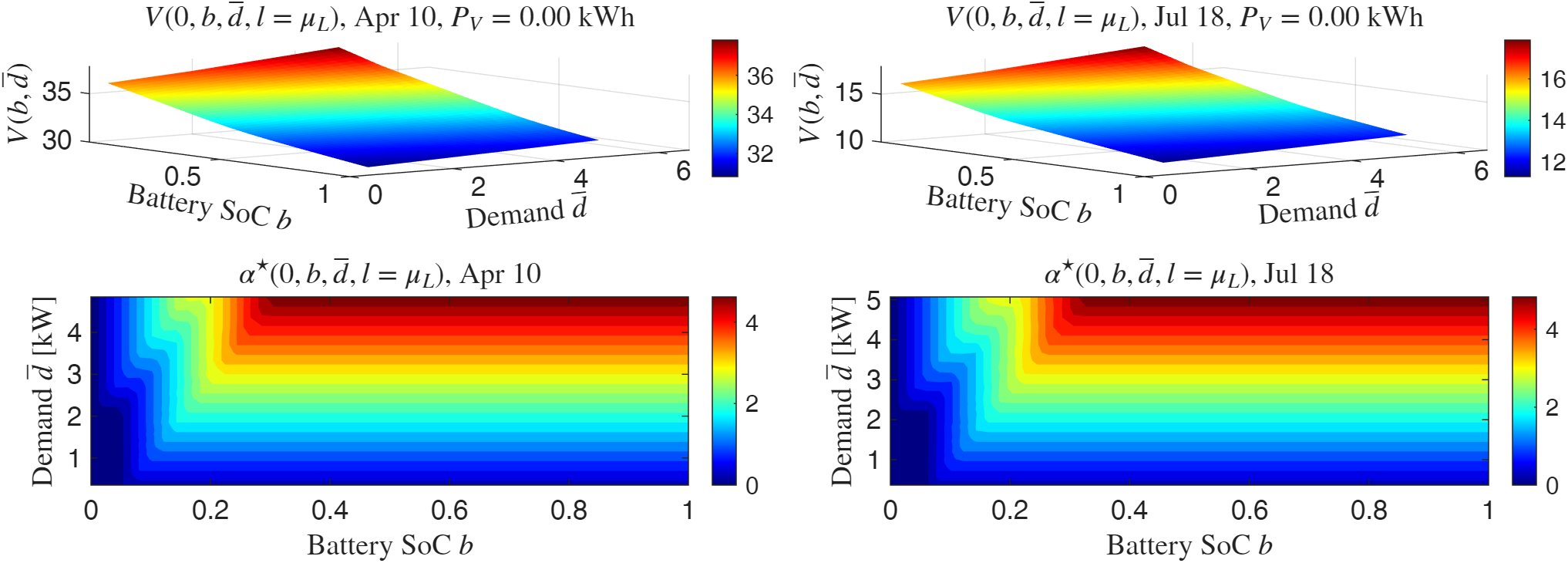}
	\caption{Value function $V$ (surface plots) and optimal decision rule $\alpha^\star$ (contour plots, $\alpha^\star>0$ discharge, $\alpha^\star<0$ charge), both as functions of the battery SoC $b$ and the demand $\bar d$ {at the mean level $l=\mu_L$ of the latent process, that is, $P_V\approx0.44\,\mu_P$}, at the initial time $t=0$ (midnight, $n=0$), computed by optimal quantization with $N_q=200$. Top-left: winter (January 15). Top-right: autumn (October 16). Bottom-left: spring (April 10). Bottom-right: summer (July 18).}
	\label{fig:vp0}
\end{figure}
Figure~\ref{fig:vp0} shows the situation at midnight, without photovoltaic production. The value function is strongly seasonal. It lies between about $86$ and $95$\,EUR in winter, $67$ and $75$\,EUR in autumn, $31$ and $38$\,EUR in spring and $11$ and $18$\,EUR in summer. In winter the battery cannot be refilled and the grid supplies most of the week. The week is therefore much more expensive than in the other seasons. The winter value function is roughly $1.3$ times the autumn level, $2.6$ times the spring level and $6$ times the summer level.
The value function is increasing in the demand and decreasing in the battery SoC. In spring and summer the surface becomes less steep for $b\gtrsim0.3$, since a larger energy content is no longer needed to cover the night. Additional stored energy is then worth mainly the photovoltaic surplus that it frees for sale.\\
The decision rule is monotone in both variables. The battery discharges only if the demand is high and the stored energy is sufficient. The threshold in $b$ depends strongly on the season. In winter no discharge takes place for $b\lesssim0.6$ at demands up to $2$\,kW, and the maximum discharge power is $4.6$\,kW. In autumn the threshold is $b\approx0.25$. In spring and summer the battery discharges already for $b\gtrsim0.1$--$0.2$ at moderate demand, with about $5$\,kW at the highest demands, because the photovoltaic production of the next morning refills the battery. In winter, by contrast, the stored energy is scarce and is kept for the demand peaks.

\paragraph{Optimal control along a simulated week}
\begin{figure}[!t]
	\centering
	\includegraphics[width=0.98\linewidth]{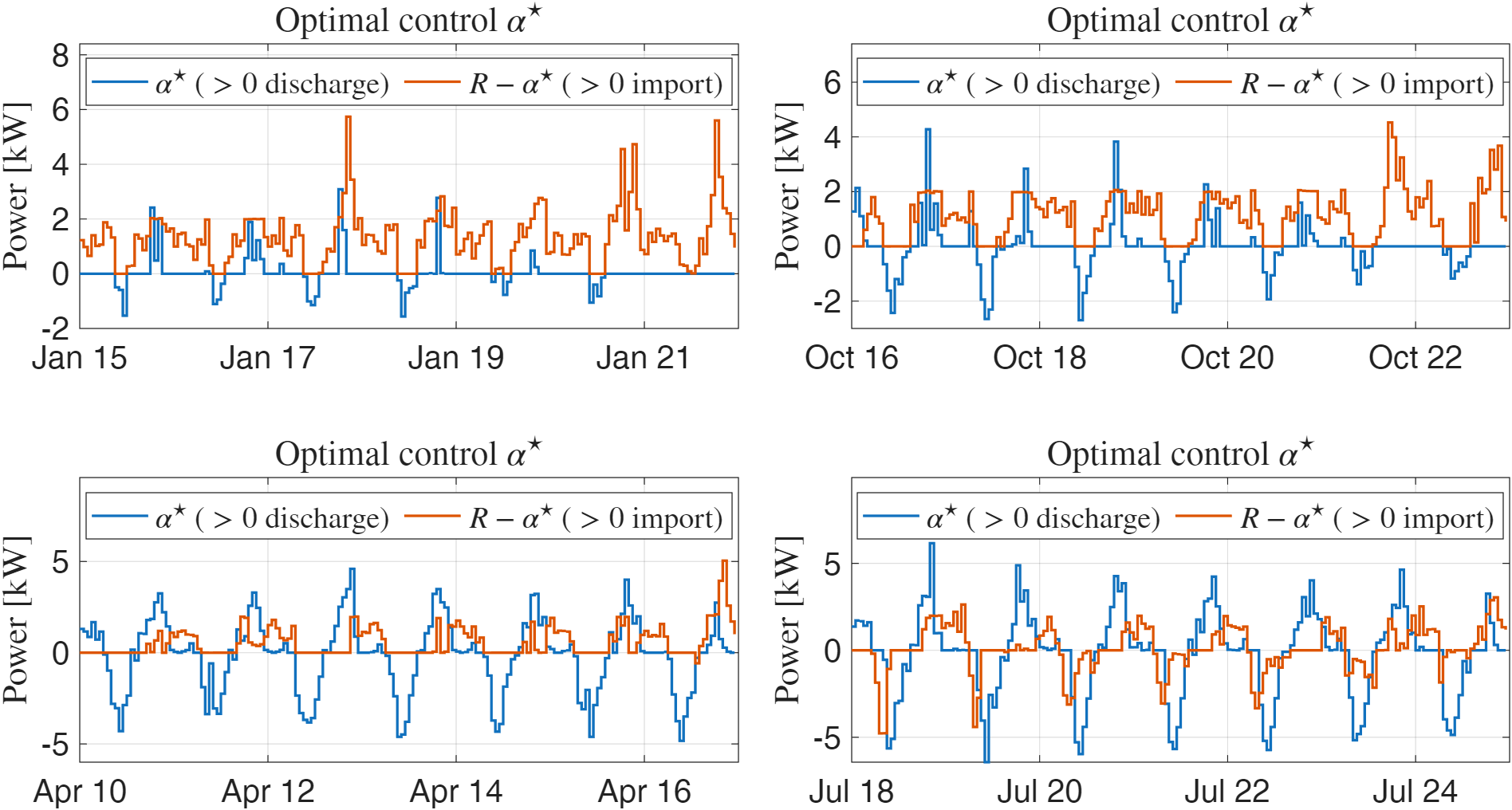}
	\caption{Optimal control $\alpha^\star$ in kW ($>0$: discharge, $<0$: charge) and grid exchange $R-\alpha^\star$ in kW ($>0$: import, $<0$: feed-in) along a simulated one-week trajectory of the photovoltaic production and the demand, for each of the four representative weeks, with $N_q=200$. Top-left: winter (January 15--22). Top-right: autumn (October 16--23). Bottom-left: spring (April 10--17). Bottom-right: summer (July 18--25).}
	\label{fig:control}
\end{figure}
Figure~\ref{fig:control} shows the optimal control $\alpha^\star$ and the resulting grid exchange $R-\alpha^\star$ along one simulated week per season. The grid exchange is positive for import from the grid and negative for feed-in.
In spring and summer the battery is charged at midday, when the photovoltaic surplus occurs. It is discharged in the morning and evening demand peaks. Imports are therefore limited to short periods. In winter the battery is rarely used and the grid supplies most of the demand.
At the end of the week the control is shaped by the terminal cost, as discussed above.

\subsection{Convergence of the Quantization Scheme for $N_q$ up to 1000}
\label{subsec:convergence}

For the solver of Section~\ref{sec:numerical_bellman} using the same grids, Table~\ref{tab:conv} reports the error of the quantization scheme relative to the Markov chain scheme for quantizer sizes $N_q\in\{10,20,50,100,200,500,1000\}$. Alongside the quantization error $e_{2,N_q}$, computed via deterministic Lloyd iterations on a quadrature of the two-dimensional Gaussian, the table reports four error metrics. The first two are the relative $L^2$ and $L^\infty$ differences in $V$ over the grid at $t=0$ and $t=156$\,h. The third is the percentage of grid points where the optimal actions differ by more than $\tau=0.1$\,kW. The fourth is the cost difference $J_Q-J_{\mathrm{MC}}$ between the two policies, where both costs are evaluated via Monte Carlo simulation in the exact discrete-time model using common random numbers ($4000$ paths, paired difference, with the $95\%$ half-width reported).
\begin{table}[ht!]
\centering
\setlength{\tabcolsep}{6pt}\renewcommand{\arraystretch}{1.3}
\resizebox{\textwidth}{!}{\begin{tabular}{r r r r r r r r r}
\toprule
$N_q$ & $e_{2,N_q}$ & CPU [s] & $\|\Delta V\|_2^{\rm rel}$ & $\|\Delta V\|_\infty^{\rm rel}$ & $\|\Delta V\|_2^{\rm rel}$ & pol.\ diff.\ & $J_Q-J_{MC}$ & $\pm$ \\
 & & & ($t=0$) & ($t=0$) & ($t=156$) & [\%] ($t=0$) & [EUR] & [EUR] \\
\midrule
\multicolumn{9}{l}{\textit{Summer}\; (Markov chain: $V(0,x_0)=13.509$, $J_{MC}=13.458\pm0.093$)}\\
10 & 0.574 & 46 & 5.94\% & 4.65\% & 1.01\% & 8.7 & +0.0223 & 0.0016 \\
20 & 0.420 & 64 & 7.04\% & 5.49\% & 1.23\% & 6.6 & +0.0045 & 0.0009 \\
50 & 0.274 & 60 & 2.07\% & 1.62\% & 0.35\% & 0.1 & +0.0007 & 0.0005 \\
100 & 0.198 & 51 & 0.95\% & 0.74\% & 0.18\% & 0.1 & -0.0001 & 0.0002 \\
200 & 0.146 & 52 & 0.94\% & 0.74\% & 0.16\% & 0.1 & -0.0000 & 0.0001 \\
500 & 0.093 & 55 & 0.46\% & 0.36\% & 0.08\% & 0.0 & +0.0000 & 0.0000 \\
1000 & 0.069 & 63 & 0.23\% & 0.18\% & 0.04\% & 0.1 & -0.0001 & 0.0001 \\
\midrule
\multicolumn{9}{l}{\textit{Winter}\; (Markov chain: $V(0,x_0)=89.534$, $J_{MC}=89.475\pm0.108$)}\\
10 & 0.574 & 46 & 1.12\% & 1.08\% & 0.74\% & 8.0 & +0.0001 & 0.0000 \\
20 & 0.420 & 64 & 1.30\% & 1.26\% & 0.91\% & 7.9 & +0.0001 & 0.0000 \\
50 & 0.274 & 60 & 0.39\% & 0.37\% & 0.26\% & 0.9 & +0.0000 & 0.0000 \\
100 & 0.198 & 51 & 0.19\% & 0.18\% & 0.13\% & 6.6 & -0.0000 & 0.0000 \\
200 & 0.146 & 52 & 0.17\% & 0.17\% & 0.12\% & 0.7 & +0.0000 & 0.0000 \\
500 & 0.093 & 55 & 0.09\% & 0.09\% & 0.06\% & 6.6 & +0.0000 & 0.0000 \\
1000 & 0.069 & 63 & 0.04\% & 0.04\% & 0.03\% & 0.5 & -0.0000 & 0.0000 \\
\midrule
\multicolumn{9}{l}{CPU time of the Markov chain scheme: 50 s (same grid, same machine)}\\
\bottomrule
\end{tabular}
}
\caption{Convergence of optimal quantization with respect to the Markov chain scheme (benchmark) in summer and winter, for $N_q$ from $10$ to $1000$. Columns: quantization error $e_{2,N_q}$; CPU time of the full backward recursion including the quantizer lookup; relative $L^2$ and $L^\infty$ differences of $V$ over the grid at $t=0$, and relative $L^2$ difference at $t=156$\,h; percentage of grid points at $t=0$ where the optimal actions differ by more than $0.1$\,kW (pol.\ diff.), and the cost difference $J_Q-J_{MC}$ of the quantization and Markov chain policies in EUR.}
\label{tab:conv}
\end{table}
\begin{table}[ht!]
\centering
\setlength{\tabcolsep}{6pt}\renewcommand{\arraystretch}{1.3}
\resizebox{\textwidth}{!}{\begin{tabular}{l l r r r r r r  r}
\toprule
Point & & $N_q=10$ & $N_q=50$ & $N_q=100$ & $N_q=200$ & $N_q=500$ & $N_q=1000$ & Markov chain \\
\midrule
P1: $t=0$\,h, $b=0.2$ & $V$ & 14.342 & 14.884 & 15.308 & 15.042 & 15.238 & 15.206 & 15.174 \\
 & $\alpha^\star$ [kW] & 1.363 & 1.363 & 1.363 & 1.363 & 1.363 & 1.363 & 1.363 \\
P2: $t=12$\,h, $b=0.5$ & $V$ & 16.628 & 17.146 & 17.551 & 17.297 & 17.485 & 17.454 & 17.423 \\
 & $\alpha^\star$ [kW] & -3.150 & -3.150 & -3.150 & -3.150 & -3.150 & -3.150 & -3.150 \\
P3: $t=18$\,h, $b=0.9$, $d=1$ std & $V$ & 15.221 & 15.719 & 16.108 & 15.864 & 16.044 & 16.015 & 15.985 \\
 & $\alpha^\star$ [kW] & 4.007 & 4.007 & 4.007 & 4.007 & 4.007 & 4.007 & 4.007 \\
P4: $t=156$\,h, $b=B_{\rm ref}$ & $V$ & 7.155 & 7.218 & 7.269 & 7.236 & 7.260 & 7.255 & 7.251 \\
 & $\alpha^\star$ [kW] & -2.454 & -2.454 & -2.454 & -2.454 & -2.454 & -2.454 & -2.454 \\
\bottomrule
\end{tabular}
}
\caption{Value function $V$ and optimal decision rule $\alpha^\star$ ($>0$: discharge) at four characteristic points of the state space in summer, for quantizers of size $N_q=10,\ldots,1000$ and for the Markov chain scheme (last column). P1: start of the week, low battery SoC; P2: morning, medium SoC; P3: evening, high SoC and high demand; P4: close to the terminal time ($t=156$\,h, day time) at $b=B_{\rm ref}$. {The latent level is $l=\mu_L$, that is, $P_V\approx0.44\,\mu_P$,} and, unless stated, the demand is $d=0$. The optimal actions are identical for all schemes, and from $N_q=100$ on $V$ is within $1\%$ of the Markov chain value.}
\label{tab:convpoints}
\end{table}
\begin{figure}[ht!]
\centering
\includegraphics[width=0.98\linewidth]{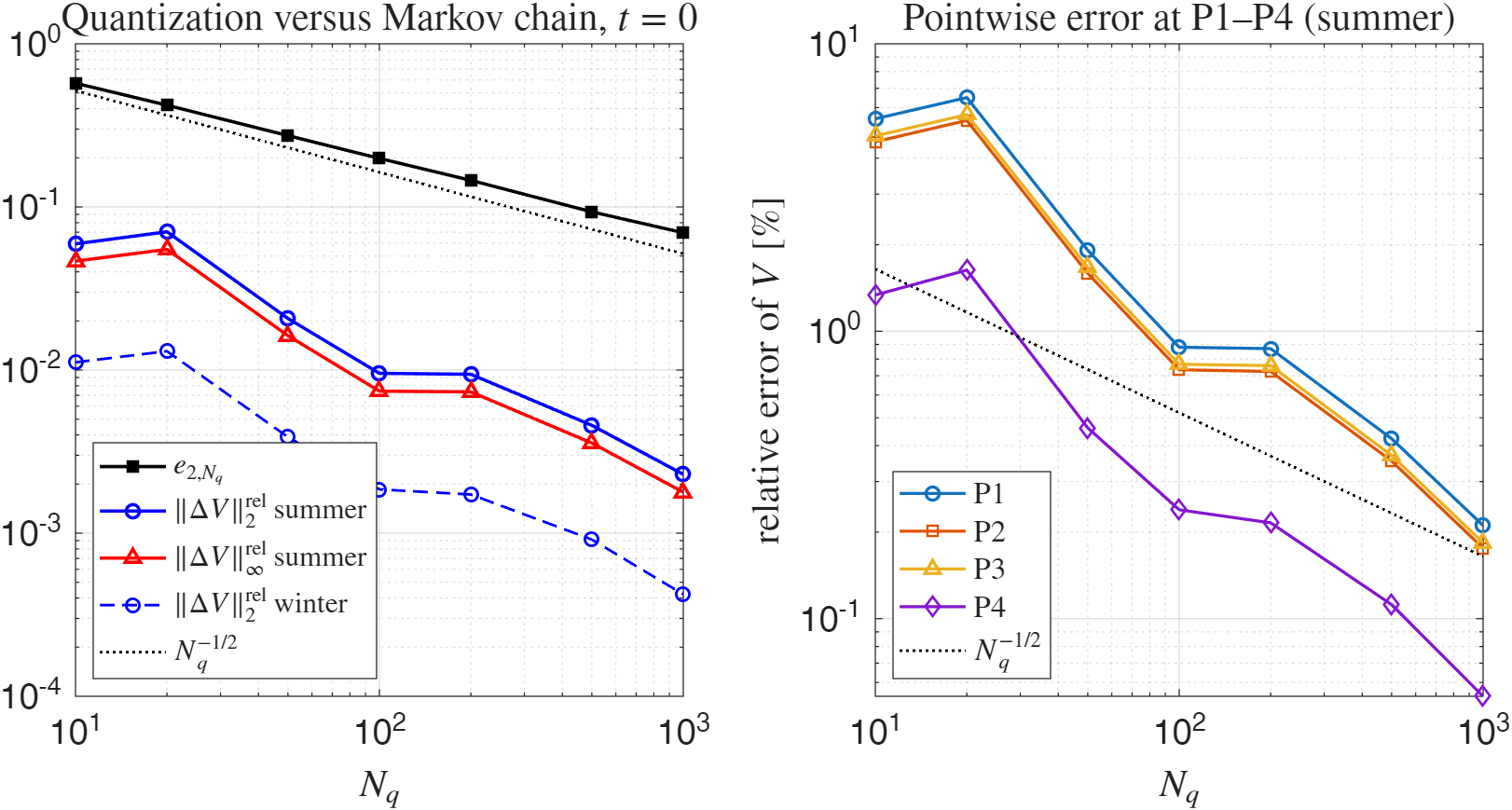}
\caption{Convergence of optimal quantization with respect to the Markov chain scheme on log--log axes. Left: quantization error $e_{2,N_q}$ and relative error of $V$ at $t=0$ in summer and winter as functions of $N_q$, with the reference slope $N_q^{-1/2}$. Right: relative error of $V$ at the points P1--P4 of Table~\ref{tab:convpoints} as a function of $N_q$.}
\label{fig:convergence}
\end{figure}
Table~\ref{tab:conv} and Figure~\ref{fig:convergence} show an overall decay of the value-function error with $N_q$. In summer, the relative $L^2$ error at $t=0$ falls from $5.9\%$ ($N_q=10$) to $2.1\%$ ($50$), $0.95\%$ ($100$--$200$), $0.46\%$ ($500$), and $0.23\%$ ($1000$). In winter, it falls from $1.1\%$ to $0.04\%$.
A log--log fit for $N_q\ge50$ gives a slope of $-0.68$ for the error in $V$, both in summer and in winter. For $e_{2,N_q}$ itself, the slope is $-0.46$. This is in line with the Zador rate $N_q^{-1/2}$ of Remark~\ref{rem:rates}. The error in $V$ decays faster than $e_{2,N_q}$, as expected for a smooth functional of the noise and a stationary quantizer. Between $N_q=100$ and $200$, the decay is non-monotone. This stems from the nearest-node projection of the quantizer onto the $(l,d)$-grid, which introduces an error of the same magnitude as the quantization error in that range.
The cost of the policies is much less sensitive than $V$. The paired difference $J_Q-J_{\mathrm{MC}}$ in summer is $+0.022\pm0.002$\,EUR ($0.17\%$) for $N_q=10$, $+0.005$\,EUR for $20$, and $+0.001$\,EUR for $50$. For $N_q\ge100$, it is zero within Monte Carlo accuracy ($\le10^{-4}$\,EUR). In winter, it is at most $10^{-4}$\,EUR for all $N_q$ because the decision rule is nearly insensitive to the noise.
At the characteristic points (Table~\ref{tab:convpoints}), the optimal actions are identical for all schemes, and from $N_q=100$ onward the value function is within $1\%$ of the Markov chain value. Hence, $N_q=200$ (our base value) is a safe choice, and larger quantizers do not further improve the policy.
The CPU time in Table~\ref{tab:conv} is practically independent of $N_q$, ranging from $46$ to $64$\,s versus $50$\,s for the Markov chain scheme. For these grids, the computational cost is dominated by the minimization over the $41$ actions and the interpolation in $b$, rather than by the expectation.
Table~\ref{tab:conv} also illustrates the theoretical complexity result of Section~\ref{subsec:complexity}: the Markov chain scheme has a cost comparable to that of quantization because the noise has a diagonal covariance.

\subsection{Error Budget and Sensitivity}
\label{subsec:budget}
Quantization is only one of several error and modeling sources. Table~\ref{tab:budget} varies the discretization parameters one at a time around the base setting using the Markov chain scheme (summer). It reports $V(0,x_0)$ and the relative changes of the values at P1--P4. Unless stated otherwise, the percentages below refer to P1. The grid, action-grid, and truncation errors are all below $0.35\%$ at P1, which is smaller than the relative quantization error for $N_q\le500$. Specifically, refining $N_B$ from $50$ to $100$ changes $V$ by $0.08\%$, and halving $N_L=N_D$ changes it by $0.27\%$.
The projection in $b$ is by far the most important numerical choice. Using a nearest-node projection instead of linear interpolation changes $V$ by $-52\%$. This happens because the battery state moves by far less than a grid cell per step, which motivates the interpolation scheme in Section~\ref{sec:numerical_bellman}.
The time discretization is the next error source. Setting ${h_N=0.5}$\,h changes the value by $-1.5\%$ at $t=0$, but by $+5\%$ at P4 close to the terminal time. Moreover, the sample-and-hold control of the hourly model differs from a continuously rebalanced battery. Evaluating the hourly policy with four intra-hour sub-steps (using hourly-constant inputs) yields $14.65$\,EUR instead of the $13.46$\,EUR obtained from Monte-Carlo evaluation in the exact discrete model. Using intra-hour OU sub-steps yields $17.06$\,EUR. This model-form error of $9$--$27\%$ is larger than all numerical errors of the base setting and should be kept in mind when reading these figures as predictions for a physical system.
The modeling choices have the largest effect. Removing the PV volatility shrinkage ($\lambda_L=1$) raises $V$ by $9.7\%$. Setting the reference level to $B_{\rm ref}=0.5$ or $0.9$ changes $V$ by $-10\%$ and $+11\%$, respectively, and by more than $20\%$ at P4. Doubling ${\gamma_{\rm pen}}$ changes $V$ by $0.5\%$. Finally, dropping the terminal cost ($\phi\equiv0$) lowers $V$ by $32\%$ (and by $69\%$ at P4), since the battery is then emptied for free at the end of the week.\\
In summary, the total numerical error is of order $1\%$ for the base setting, dominated by the grids in $(l,d)$ and $b$. By contrast, the choices of the terminal condition, $\lambda_L$, and operating parameters matter at the $10$--$30\%$ level.

\begin{table}[ht!]
\centering
\setlength{\tabcolsep}{6pt}\renewcommand{\arraystretch}{1.3}
\resizebox{\textwidth}{!}{\begin{tabular}{l l r r r r r}
\toprule
Variation & type & $V(0,x_0)$ & $\Delta$P1 & $\Delta$P2 & $\Delta$P3 & $\Delta$P4 \\
 & & [EUR] & [\%] & [\%] & [\%] & [\%] \\
\midrule
base (50,50,50; $n_a=41$; ${\color{nwgreen}h_N=1}$\,h; $k=4$; linear in $b$) & -- & 13.509 & -- & -- & -- & -- \\
\midrule
$N_B$ = 25 & grid & 13.562 & +0.34 & +0.29 & +0.31 & +0.45 \\
$N_B$ = 100 & grid & 13.496 & -0.08 & -0.07 & -0.07 & -0.09 \\
$N_L$ = $N_D$ = 25 & grid & 13.550 & +0.27 & +0.23 & +0.24 & +0.07 \\
$N_L$ = $N_D$ = 100 & grid & 13.499 & -0.07 & -0.06 & -0.06 & -0.02 \\
$n_a$ = 21 & action & 13.512 & +0.02 & +0.02 & +0.02 & +0.01 \\
$n_a$ = 81 & action & 13.507 & -0.01 & -0.01 & -0.01 & -0.00 \\
truncation 3 std & trunc & 13.466 & -0.29 & -0.24 & -0.25 & -0.06 \\
truncation 5 std & trunc & 13.517 & +0.06 & +0.05 & +0.05 & +0.02 \\
nearest-node projection in $b$ & proj & 5.850 & -51.51 & -42.07 & -44.17 & -9.83 \\
time step ${\color{nwgreen}h_N=0.5}$\,h & time & 13.291 & -1.46 & +0.55 & -3.17 & +5.02 \\
$\sigma_L$ unshrunk (${\color{nwgreen}\lambda_L}$ = 1) & model & 14.970 & +9.70 & +7.53 & +7.94 & +0.65 \\
$B_{\rm ref}$ = 0.5 & model & 11.984 & -10.05 & -8.75 & -9.54 & -22.29 \\
$B_{\rm ref}$ = 0.9 & model & 15.152 & +10.83 & +9.43 & +10.28 & +23.66 \\
${\color{nwgreen}\gamma_{\rm pen}}$ = 0.90 ($\times2$) & model & 13.589 & +0.53 & +0.46 & +0.50 & +1.16 \\
no terminal cost ($\phi\equiv0$) & model & 8.696 & -31.72 & -27.62 & -30.11 & -69.10 \\
\bottomrule
\end{tabular}
}
\caption{Error budget: one-at-a-time variations around the base setting (summer, Markov chain scheme, $N_B=N_L=N_D=50$ grid points, $n_a=41$ actions, ${h_N=1}$\,h, truncation at $k=4$ standard deviations, linear interpolation in $b$). Variations: number of grid points $N_B$ and $N_L=N_D$, number of actions $n_a$, truncation width, nearest-node projection instead of linear interpolation in $b$, time step, unshrunk PV volatility ({$\lambda_L=1$}), reference level $B_{\mathrm{ref}}$, penalty ${\gamma_{\rm pen}}$, and removal of the terminal cost. Columns: variation type (numerical: grid, action, truncation, projection, time; model), resulting value $V(0,x_0)$ in EUR, and relative change $\Delta\mathrm{P}i$ of $V$ (in \%) at the points $\mathrm{P}i$ of Table~\ref{tab:convpoints}.}
\label{tab:budget}
\end{table}

\subsection{Comparison along Simulated Trajectories}
\label{subsec:comparison}

\begin{figure}[ht!]
\centering
\includegraphics[width=0.98\linewidth]{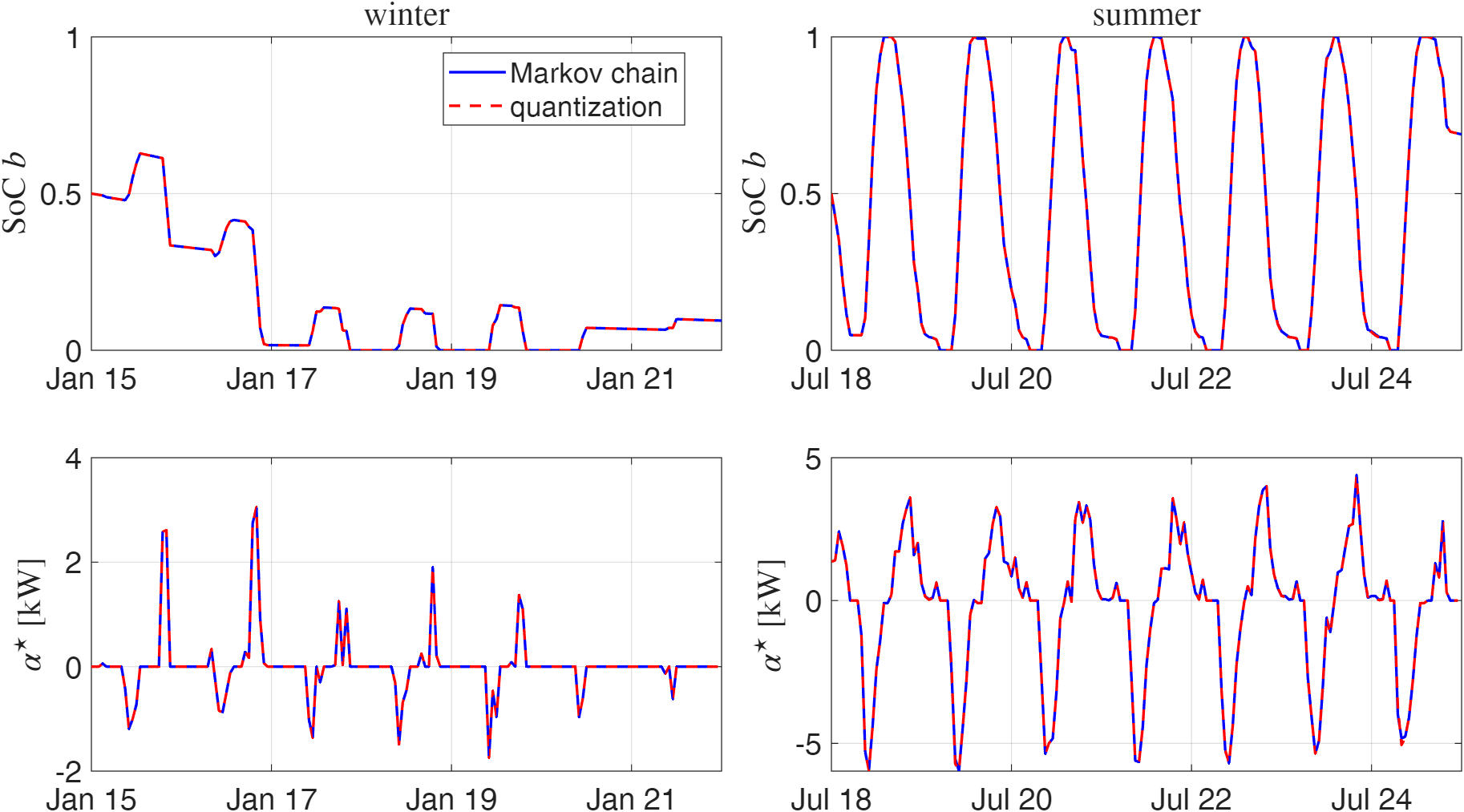}
\caption{Battery SoC $b$ (top panel) and optimal decision rule $\alpha^\star$ in kW (bottom panel) along one simulated week. Left panel: winter. Right panel: summer. Quantization scheme ($N_q=200$, dashed red) and Markov chain scheme (solid blue), under the same noise realization.}
\label{fig:paths}
\end{figure}

Figure~\ref{fig:paths} compares the state of charge and the optimal decision rule along one simulated week (same noise realization) for both schemes. In winter the two paths coincide exactly; in summer the largest difference of the control is $0.25$\,kW at isolated hours, the largest difference of the battery SoC is $0.012$, and the weekly costs are $9.7403$ (Markov chain) and $9.7391$\,EUR (quantization). The conclusion is consistent with Table~\ref{tab:conv}, that is, for $N_q\ge100$ the two schemes lead to the same policy for practical purposes.

\subsection{Choice of Battery Capacity $B_c$}
\label{subsec:battery_sensitivity}
The capacity $B_c$ enters the state constraint and, since the C-rates equal one, also sets the power ratings. For $B_c\in\{10,20,30,50,100\}$\,kWh, we solve the problem across all four seasons starting from $b_0=B_{\mathrm{ref}}$, so that the net stored-energy change over the horizon is neutral. In this setting, $V(0,x_0)$ gives the weekly operating cost (Table~\ref{tab:bc}). The annual cost is approximated as $13$ times the sum of the four representative seasonal weeks. 
In spring and summer, increasing the capacity from $10$ to $20$\,kWh reduces the weekly operating cost by ${15\%}$ in spring and by $36\%$ in summer. Moving from $20$ to $30$\,kWh still saves $4.5$\,EUR per week in summer, but essentially nothing in spring. Beyond $30$\,kWh the cost rises in spring and summer, whereas in autumn and winter it increases with $B_c$ over the whole range. This behavior comes from self-discharge ($\eta_0=0.0041$\,h$^{-1}$). A battery held around $B_{\mathrm{ref}}$ loses roughly $\eta_0 B_{\mathrm{ref}}B_c\,T\approx0.48\,B_c$\,kWh per week, and in autumn and winter there is too little PV surplus to offset this loss.\\
Across the full year, the marginal saving per additional kWh is $14$\,EUR/yr from $10$ to $20$\,kWh and $2.7$\,EUR/yr from $20$ to $30$\,kWh, becoming negative above $30$\,kWh. The annual cost reaches its minimum at $30$\,kWh ($2592$\,EUR/yr, or $1\%$ below $20$\,kWh). Whether a larger battery is preferable depends on the annualized marginal investment cost. With an illustrative installed cost of $300$\,EUR/kWh and an annuity factor of $0.08$, the annualized cost is $24$\,EUR per kWh and year. This exceeds both marginal savings, so that $10$\,kWh is economically preferable among the capacities considered. The value $B_c=20$\,kWh used in the numerical experiments pays off only for installed costs below about $170$\,EUR/kWh, and $30$\,kWh only below about $34$\,EUR/kWh. These findings depend on the tariff in Table~\ref{tab:params} and the PV calibration, and should not be taken as a general sizing rule.
\begin{table}[ht!]
\centering
\setlength{\tabcolsep}{6pt}\renewcommand{\arraystretch}{1.3}
\resizebox{\textwidth}{!}{\begin{tabular}{r r r r r r r r}
\toprule
$B_c$ [kWh] & winter & spring & summer & autumn & annual [EUR/yr] & saving vs.\ previous & per added kWh \\
\midrule
10 & 86.98 & 38.04 & 19.60 & 67.56 & 2758.3 & -- & -- \\
20 & 88.03 & 32.18 & 12.59 & 68.67 & 2619.1 & 139.1 & 13.91 \\
30 & 89.16 & 32.18 & 8.06 & 70.00 & 2592.2 & 26.9 & 2.69 \\
50 & 91.56 & 34.08 & 9.18 & 72.73 & 2698.2 & -105.9 & -5.30 \\
100 & 98.08 & 41.25 & 15.50 & 79.90 & 3051.5 & -353.3 & -7.07 \\
\bottomrule
\end{tabular}
}
\caption{Choice of the battery capacity $B_c$ (Markov chain scheme). Columns: weekly operating cost $V(0,x_0)$ in EUR for each of the four representative weeks, starting at $x_0=(B_{\rm ref},\mu_L,0)$; annual cost in EUR/yr, approximated by $13\times$ the sum of the four weekly costs; annual saving relative to the previous (smaller) capacity, in total and per added kWh of capacity (a negative value means that the larger battery increases the annual cost).}
\label{tab:bc}
\end{table}

\section{Summary and Outlook}
\label{sec:conclusion}

In this paper, we investigated the cost-optimal management of a
photovoltaic-based microgrid with battery storage and grid connection. The
photovoltaic production, electricity demand, and electricity price
were modeled by Ornstein--Uhlenbeck-type processes with deterministic
seasonal components calibrated from real-world data. Additionally, the battery
dynamics incorporate self-discharge and state-of-charge-dependent
efficiencies. The resulting stochastic optimal control problem was
reformulated as a finite-horizon Markov decision process, whose Bellman
equation was solved by backward recursion. The conditional expectations
were approximated using a Markov chain scheme and optimal quantization of
the Gaussian noise. The numerical experiments show that the value function is decreasing in the
state of charge and increasing in the demand, with the highest costs occurring in
winter. The optimal decision rule follows the daily photovoltaic cycle. In	spring and summer, the battery shifts the midday surplus to the evening and night hours, whereas in winter, it acts only as a short-term buffer{. The} convergence study for $N_q$ up to $1000$ shows that the quantization error of the value function decreases at about the rate of the quantizer itself, $N_q^{-1/2}$ (Table~\ref{tab:conv}). Furthermore, the policy is already indistinguishable from the Markov chain policy in terms of cost for $N_q \ge 100$. In the present setting, however, the noise is only two-dimensional with a diagonal covariance. This makes the Markov chain scheme cheaper than quantization. Optimal quantization is not claimed to be computationally superior here. Its advantages are structural. It applies to correlated noise, non-Gaussian marginals and higher-dimensional shocks, where the tensor structure of the Markov chain is lost. These advantages are to be exploited in future work.
The error budget of Section~\ref{subsec:budget} shows that the dominant uncertainty is not the quantization. It comes from the interpolation of the value function in the battery state, the choice of the terminal cost, and the modeling of the tariff and the PV volatility.

Limitations include the following. First, the price is deterministic in the numerics. Consequently, price risk{, such as spikes, volatility, and uncertainty in arbitrage gains,} does not enter the value function or the decision rule. Second, the PV, demand, and price parameters were calibrated on one household and one year of data per series ($2016$ for production; $2023$ for demand and price). Their transferability to other sites and years, as well as inter-annual variability, were not tested. Third, the operating parameters in Table~\ref{tab:params} are chosen close to realistic values, yet they remain assumptions and were not calibrated on a specific device or tariff. Finally, the sample-and-hold (hourly) discretization of the control introduces a model-form error. The effects of both the assumed parameters and this discretization are quantified in Section~\ref{subsec:budget}.

{Several directions remain open for future work. First, the electricity price can be made stochastic, and the PV and demand shocks can be correlated. A stochastic price adds a third noise dimension, whereas correlation breaks the factorization of the Markov chain kernel; the structural advantages of optimal quantization can therefore be tested in these settings. Second, the model can be extended to include PV curtailment as an additional control, a cyclic terminal condition, and longer time horizons. Finally, on the theoretical side, it remains to establish the Lipschitz regularity in Assumption~\ref{assum:lip} and derive rigorous convergence rates for the full scheme, accounting for interpolation in the battery state.}

\bigskip
\begin{small}
	\smallskip\noindent\textbf{Acknowledgments~}
The authors thank Ralf Wunderlich (BTU Cottbus-Senftenberg) and Wilfried Kenmoe Nzali (Weierstrass Institute Berlin)
for valuable discussions that improved this paper.	\\
	\smallskip\noindent
	\textbf{Funding~} P.H.~Takam gratefully acknowledges the support by the Federal Ministry of Education and Research (BMBF), award number 05M2022. {K.W.~Mbouche Nzali gratefully acknowledges the support of a ten-month Young African Mathematicians (YAM) Fellowship of MATH+, The Berlin Mathematics Research Center, and the Berlin Mathematical School, Germany.}\\
	\bl{\textbf{Code availability~} The MATLAB code reproducing all numerical results, tables and figures of Section~\ref{sec:numerical_results} is available from the authors on request and will be deposited in a public repository. An interactive demonstration with precomputed results is available at \url{https://paulhonore.github.io/pv-microgrid-demo/} and is archived on Zenodo, \url{https://doi.org/10.5281/zenodo.24730564}.}
	
\end{small}

\bibliographystyle{acm}

\appendix
\small
\section{Calibration of Model Parameters}
\label{sec:calibration}

\begin{greentext}
The three stochastic inputs of Section~\ref{sec:dynamicsstate} (photovoltaic production, household demand and electricity price) are calibrated independently from hourly open data. For each of them we only recall the model equations of the main text and describe the estimation. The estimates are collected in Tables~\ref{tab111}, \ref{tab222}--\ref{tab333} and~\ref{tabelec}.
\end{greentext}

\subsection{Photovoltaic Production}
\label{subsec:calib_pv}
\begin{greentext}
We use the hourly production of a household in a suburban area of Germany for the calendar year 2016, from the open-power-system-data repository\footnote{\url{https://data.open-power-system-data.org/household_data/}}.

\paragraph{Envelope} The maximal production $\mu_P$ is defined in~\eqref{eq:muP}, with the sunrise and sunset times of~\eqref{eq:sun} and the harmonic function $\theta(t)$ of~\eqref{eq:seasonality}. The coefficients $\theta_0^s$, $s\in\{wint,spr,sum,aut\}$, and $\theta_1,\dots,\theta_4$ are estimated by quantile regression at the $98\%$ conditional quantile, restricted to the hours with positive output:
$$
\log P_V(t) - \log\!\bigl((t-t^{\rm rise}(t))(t^{\rm set}(t)-t)\bigr) = \theta(t) + \upsilon_t,
$$
where $\upsilon_t$ captures cloud cover, humidity and related atmospheric effects.

\paragraph{Latent process} Given the estimated envelope, we invert~\eqref{phequ} and recover
$$
L(t) = \log\!\left(1 - \frac{P_V(t)}{\mu_P(t)}\right).
$$
The estimation is restricted to the central daylight hours $t\in[t^{\rm rise}(t)+1,\,{t^{\rm set}(t)-1}]$. The ratio $P_V(t)/\mu_P(t)$ is clipped to $(\epsilon_{\rm clip},1-\epsilon_{\rm clip})$ with $\epsilon_{\rm clip}=10^{-6}$ to avoid numerical instability near sunrise and sunset. The series $L(t)$ is then smoothed with a centered rolling average.

\paragraph{Ornstein--Uhlenbeck parameters} Discretizing the OU equation~\eqref{eq:LOU} at hourly frequency gives the AR(1) representation $L_{t+1}=\kappa_0+\kappa_1L_t+\upsilon_t$, fitted by ordinary least squares. The continuous-time parameters are
$$
\beta_L = -\log(\kappa_1), \qquad
\mu_L = \frac{\kappa_0}{1-\kappa_1}, \qquad
\sigma_L = \sqrt{\frac{2\beta_L\,\sigma_\upsilon^2}{1-e^{-2\beta_L}}},
$$
where $\sigma_\upsilon^2$ is the variance of the regression residuals. The estimates are given in Table~\ref{tab111}. Synthetic production paths are obtained by simulating $L$ and reconstructing $P_V$ with~\eqref{phequ}.
\end{greentext}

\begin{table}[h]
	\centering
	\begin{tabular}{lccccccccccc}
		\hline
		Parameter & ${\theta_0}^{wint}$ & ${\theta_0^{spr}}$ & ${\theta_0^{sum}}$ & ${\theta_0}^{aut}$ & ${\theta_1}$ 
		& ${\theta_2}$ & ${\theta_3}$ & ${\theta_4}$ & $\sigma_L$ & $\mu_L$ & $\beta_L$ \\[2pt]
		Value & $-1.30 $ & $ -2.66$ & $ -3.12$ & $ -2.01$ & $ -0.74$ 
		& $0.19 $ & $ -0.56$ & $1.37$ & $0.23$ & $-0.58$ & $1.11$  \\
		\hline
	\end{tabular}
	\caption{Calibrated parameters of the photovoltaic production model: seasonal intercepts ${\theta_0^s}$ (winter, spring, summer, autumn), common harmonic coefficients ${\theta_1},\ldots,{\theta_4}$ of the annual and daily cycles, and the parameters $\sigma_L,\mu_L,\beta_L$ of the Ornstein--Uhlenbeck component, estimated from the hourly PV production of a German household in the Open Power System Data household data set (Appendix~\ref{subsec:calib_pv}).}
	\label{tab111}
\end{table}

\begin{remark}[Volatility shrinkage]
    In practice, the volatility obtained from the regression of the latent Ornstein--Uhlenbeck process generates simulated production paths that fluctuate more than the observed ones. This reflects measurement error, misspecification of the envelope and the nonlinear transformation used to recover $L$, so that the estimated volatility mixes intrinsic variability and estimation noise. \bl{We introduce a shrinkage factor ${\lambda_L}\in(0,1]$, $\sigma_L^{\mathrm{eff}}={\lambda_L}\sigma_L$, and use ${\lambda_L}=0.1$ in the base case. This value was chosen by path RMSE, which is minimized by vanishing noise, hence it must be understood as a sensitivity parameter and not as an estimate: with ${\lambda_L}=0.1$ the stationary standard deviation of $L$ is $0.015$ instead of $0.154$ and PV production is nearly deterministic. The case ${\lambda_L}=1$ is reported in Section~\ref{subsec:budget}.}
\end{remark}

\begin{bluetext}
\begin{figure}[H]
	\centering
	\includegraphics[width=0.98\linewidth,height=0.35\linewidth]{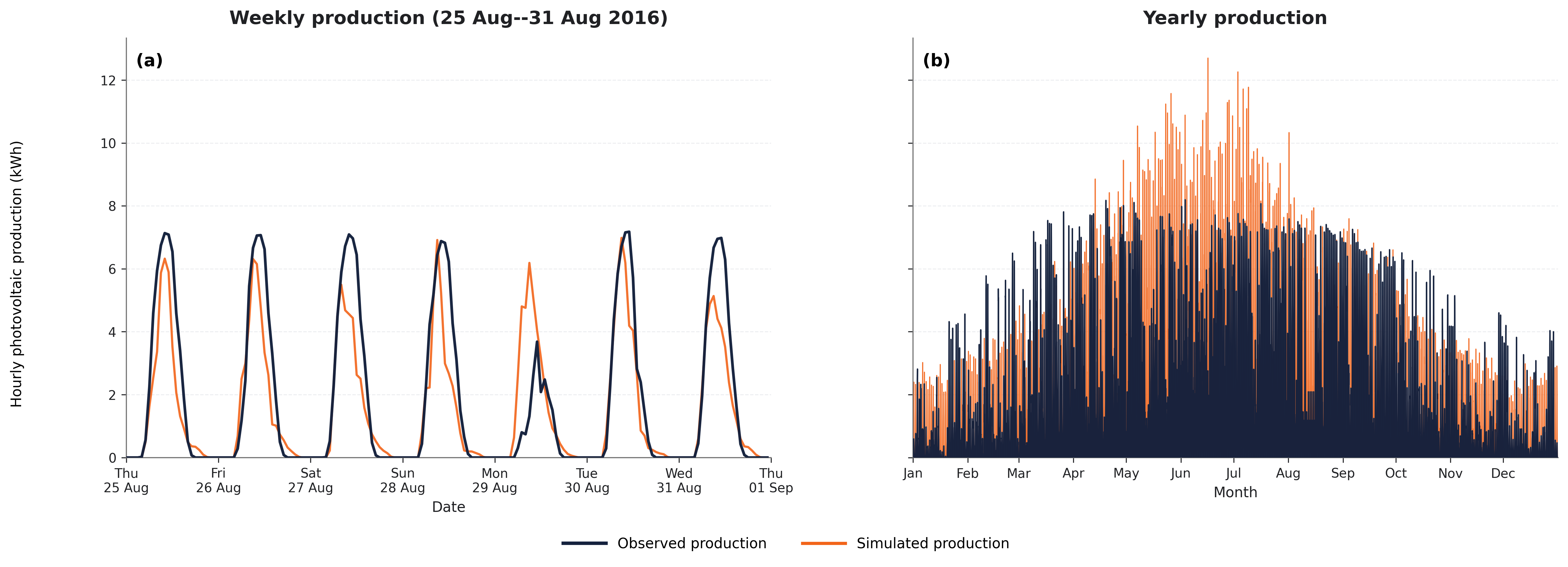}
	\caption{Photovoltaic production of a residential household in 
		Germany. \textit{Left}: one-week illustration from August 25 to 
		August 31, 2016. \textit{Right}: annual illustration comparing 
	 the simulated production (in kWh), and the observed data. Model parameters are calibrated 
		as described in Section~\ref{subsec:calib_pv}.}
	\label{fig:pvproduction}
\end{figure}

\begin{figure}[H]
	\centering
	\includegraphics[width=0.98\linewidth,height=0.25\linewidth]{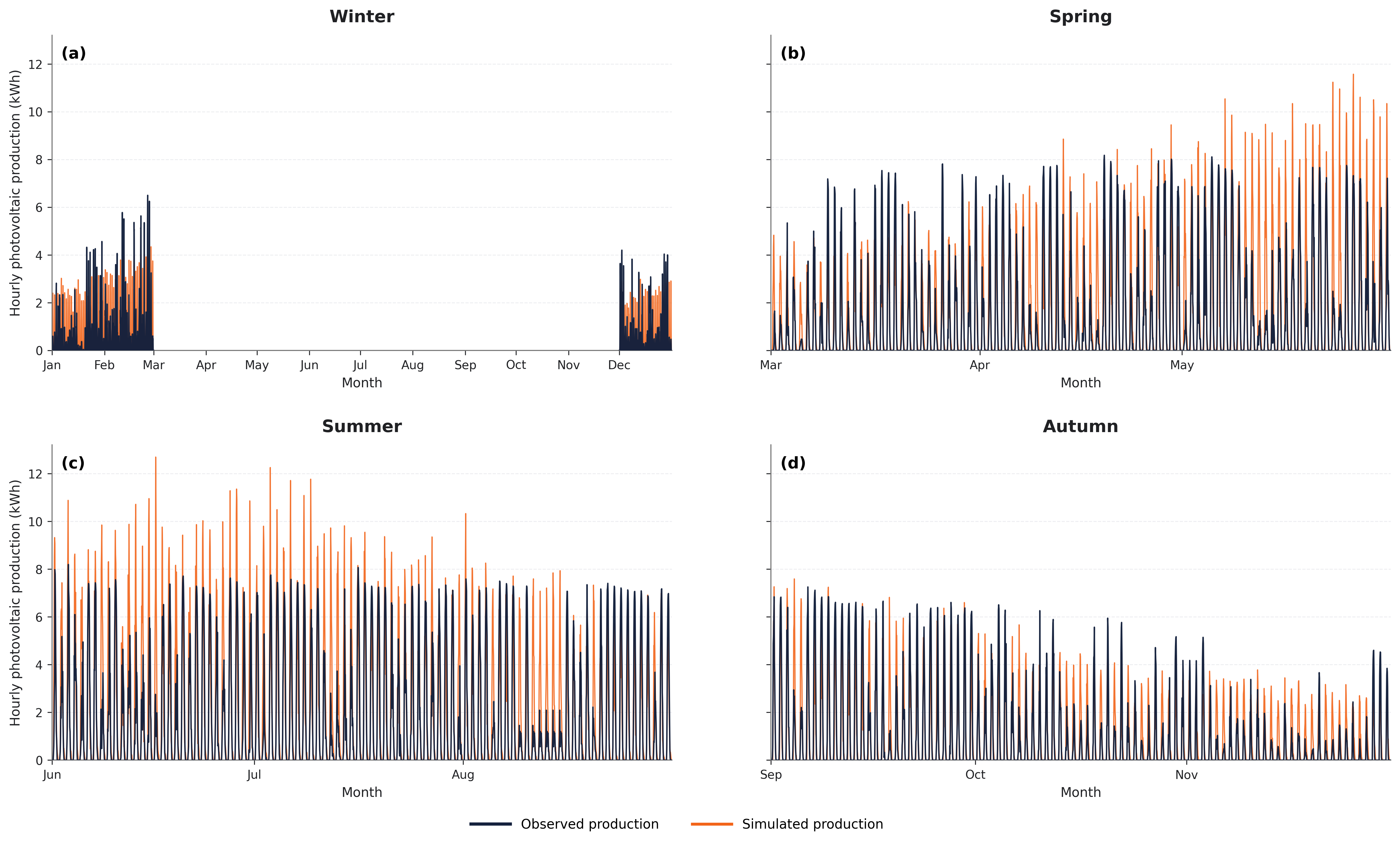}
	\caption{Photovoltaic production of a residential household in 
		Germany, Illustration of the observed and simulated production in [kWh] during   \textit{\textbf{(a)}}:  Winter (January, February and December ). \textit{\textbf{(b)}}: Spring (March, April, May).
        \textit{\textbf{(c)}}: Summer (June, July, August).
        \textit{\textbf{(d)}}: Autumn (September, October, November). Model parameters are calibrated 
		as described in Section~\ref{subsec:calib_pv}.}
	\label{fig:pvproduction1}
\end{figure}
\end{bluetext}

\subsection{Household Electricity Demand}
\label{subsec:calib_demand}
\begin{greentext}
We use hourly household consumption for the calendar year 2023 from an open data set\footnote{\url{https://rskworld.in/data-science/datasets/energy-consumption/}}. The log-demand $Y(t)=\mu_D(t)+D(t)$ of~\eqref{eq:logdemand} is calibrated in two steps.

\paragraph{Seasonal component} The deterministic part $\mu_D$ is given by~\eqref{eq:seasonalitydemand}--\eqref{eq:Fourier}. It is linear in its parameters $\mu_0$, $\mu_1$ and $a_{k,\dagger},b_{k,\dagger}$, so they are estimated jointly by ordinary least squares on the observed series $\{Y(t_i)\}$.

\paragraph{Stochastic component} The deseasonalized residuals are $\widehat D(t_i)=Y(t_i)-\widehat\mu_D(t_i)$. They follow the OU equation~\eqref{eq:demandOU}, whose exact transition over a step $\Delta t$ is
$$
D_{i+1} = e^{-\beta_D\Delta t}D_i + \upsilon_i, \qquad
\upsilon_i\sim\mathcal N(0,q_i), \qquad
q_i = \frac{\sigma_D(t_i)^2}{2\beta_D}\bigl(1-e^{-2\beta_D\Delta t}\bigr),
$$
with $\sigma_D(t_i)$ given by~\eqref{eq:demandvol}. With {$A_i=\mu_{2,\mathrm{wd}}(t_i)+\mu_{2,\mathrm{we}}(t_i)\in\{0,1\}$} it reads $\sigma_D(t_i)=\bar\sigma_D\,[A_i+\lambda_D(1-A_i)]$. The parameters $\vartheta_D=(\beta_D,\bar\sigma_D,\lambda_D)$ are estimated jointly by maximum likelihood, that is, by minimizing the negative conditional log-likelihood (NLL)
$$
{\mathrm{NLL}}(\vartheta_D)
= \frac12\sum_{i=0}^{N_{\rm obs}-1}\left[\log(2\pi q_i)
+ \frac{\bigl(\widehat D_{i+1}-e^{-\beta_D\Delta t}\widehat D_i\bigr)^2}{q_i}\right]
$$
subject to $\beta_D>0$, $\bar\sigma_D>0$ and $0<\lambda_D<1$. The estimates are given in Tables~\ref{tab222}--\ref{tab333}. {The model allows a lower demand volatility in the off periods, $\lambda_D\in(0,1)$. For the present data set, however, the maximum-likelihood estimate $\lambda_D=0.9999$ (Table~\ref{tab333}) lies at the upper boundary, so the volatilities of the active and off periods are practically equal. We therefore set $\lambda_D=1$ in~\eqref{eq:demandvol} in the numerics, that is, $\sigma_D(t)=\bar\sigma_D$.}
\end{greentext}

\begin{table}[h]
	\centering
	\begin{tabular}{lcccccc}
		\hline
		Parameter & $\mu_0$ & $\mu_1$ & $a_{1,\mathrm{wd}}$
		& $a_{2,\mathrm{wd}}$ & $b_{1,\mathrm{wd}}$
		& $b_{2,\mathrm{wd}}$ \\[2pt]
		Value & $0.2567$ & $-0.0551$ & $-0.1158$ & $-0.4742$
		& $-0.3730$ & $-0.5846$ \\
		\hline
	\end{tabular}
	\caption{Calibrated seasonal parameters (working-day component) of the deterministic part of the log-demand model $Y(t)=\log\overline{D}(t)$, estimated from the hourly energy-consumption data of the open data set described in Appendix~\ref{subsec:calib_demand}.}
	\label{tab222}
\end{table}
\begin{table}[h]
	\centering
	\begin{tabular}{lccccccc}
		\hline
		Parameter & $a_{1,\mathrm{we}}$ & $a_{2,\mathrm{we}}$
		& $b_{1,\mathrm{we}}$ & $b_{2,\mathrm{we}}$
		& $\beta_D$ & {$\bar\sigma_D$} & {$\lambda_D$} \\[2pt]
		Value & $-0.6153$ & $-0.3004$ & $-0.7179$ & $-0.6749$
		& $10.8848$ & $1.5323$ & $0.9999$ \\
		\hline
	\end{tabular}
	\caption{Calibrated seasonal parameters (weekend component) and
		Ornstein--Uhlenbeck parameters for the log-demand model.}
	\label{tab333}
\end{table}

\begin{bluetext}
\begin{figure}[H]
	\centering
	\includegraphics[width=0.98\linewidth,height=0.22\linewidth]{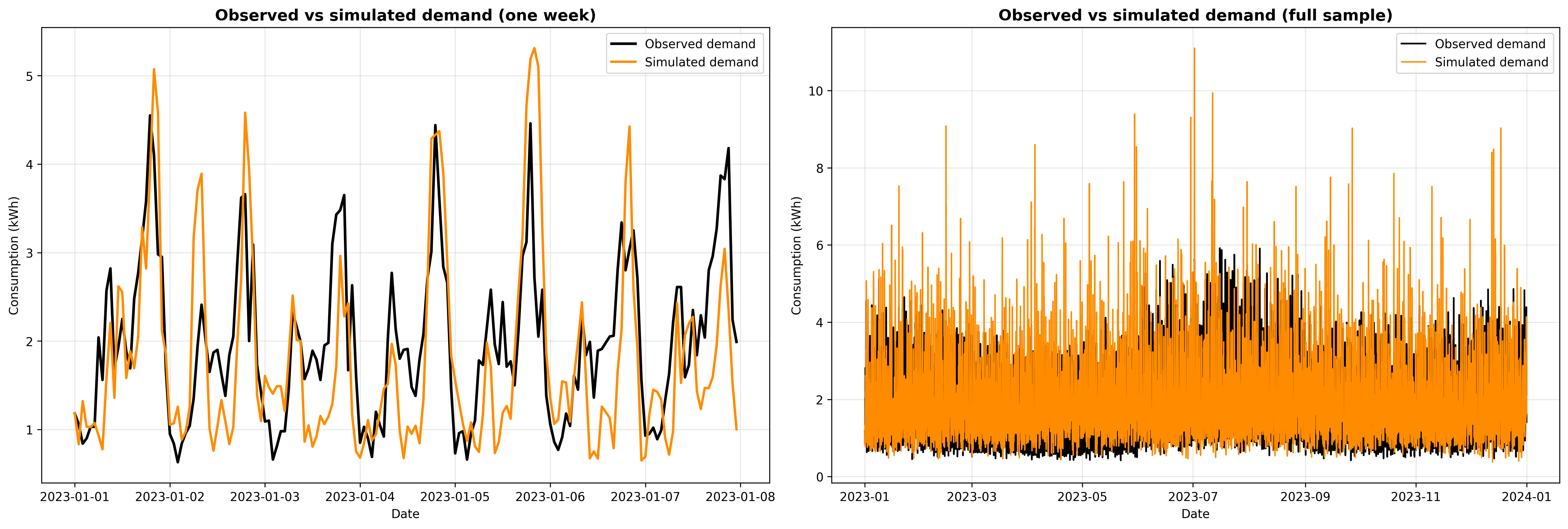}
	\caption{Comparison of observed and simulated household electricity 
		demand using calibrated model parameters. \textit{Left}: weekly 
		illustration showing intraday and weekday/weekend consumption 
		patterns. \textit{Right}: annual illustration capturing 
		seasonal demand variations over the full year. Model parameters 
		are estimated as described in Section~\ref{subsec:calib_demand}.}
	\label{fig:demand}
\end{figure}
\end{bluetext}

\subsection{Electricity Price}
\label{subsec:calib_price}
\begin{greentext}
We use hourly German wholesale prices for the calendar year 2023 from the Ember Energy open dataset\footnote{\url{https://ember-energy.org/data/european-wholesale-electricity-price-data/}}. The price $\overline F(t)=\mu_F(t)+F(t)$ of~\eqref{eq:electricityprice} is calibrated in two steps.

\paragraph{Seasonal component} The coefficients $({\theta_0^F},{\theta_1^F},{\theta_2^F})$ of~\eqref{eq:priceseasonality} are estimated by ordinary least squares on the observed series $\{\overline F(t_i)\}$. The deseasonalized series is $\widehat F(t_i)=\overline F(t_i)-\widehat\mu_F(t_i)$.

\paragraph{Ornstein--Uhlenbeck parameters} Discretizing~\eqref{eq:priceOU} at hourly frequency gives the AR(1) model $F_{i+1}=\hat\kappa_F\,F_i+\upsilon_i$ with $\hat\kappa_F=e^{-\beta_F\Delta t}$ and $\Delta t=1$~h. The mean-reversion speed and the volatility are recovered by
$$
\widehat{\beta}_F = -\frac{\log \hat\kappa_F}{\Delta t},
\qquad
\widehat{\sigma}_F
= \sqrt{\frac{2\widehat{\beta}_F\,\widehat{\sigma}_\upsilon^{2}}{1-e^{-2\widehat\beta_F\Delta t}}},
\qquad
\widehat{\sigma}_\upsilon^{2}=\frac{1}{N_{\rm obs}-1}
	\sum_{i=1}^{N_{\rm obs}-1}\bigl(F_{i+1} - \hat\kappa_F\,F_i\bigr)^2 .
$$
Table~\ref{tabelec} is computed from the estimates $\hat\kappa_F=0.9473$ and $\widehat\sigma_\upsilon=0.0145$. No standard errors are reported because the underlying series are not part of this document.
\end{greentext}

\begin{table}[h]
	\centering
	\begin{tabular}{lccccc}
		\hline
		Parameter & ${\theta_0^F}$ & ${\theta_1^F}$ & ${\theta_2^F}$ & $\beta_F$ & $\sigma_F$ 
		\\[2pt]
		Value & $0.0951$ & $0.0037$ & $0.0075$ & \bl{$0.0541$} & \bl{$0.0149$} \\
		\hline
	\end{tabular}
	\caption{Calibrated parameters of the electricity price model $\overline{F}(t) = \mu_F(t) + F(t)$: coefficients of the deterministic seasonal component $\mu_F(t)$ and parameters of the Ornstein--Uhlenbeck component $F(t)$, estimated from German wholesale price data.}
	\label{tabelec}
\end{table}

\begin{figure}[H]
	\centering
	\includegraphics[width=0.85\linewidth,height=0.25\linewidth]{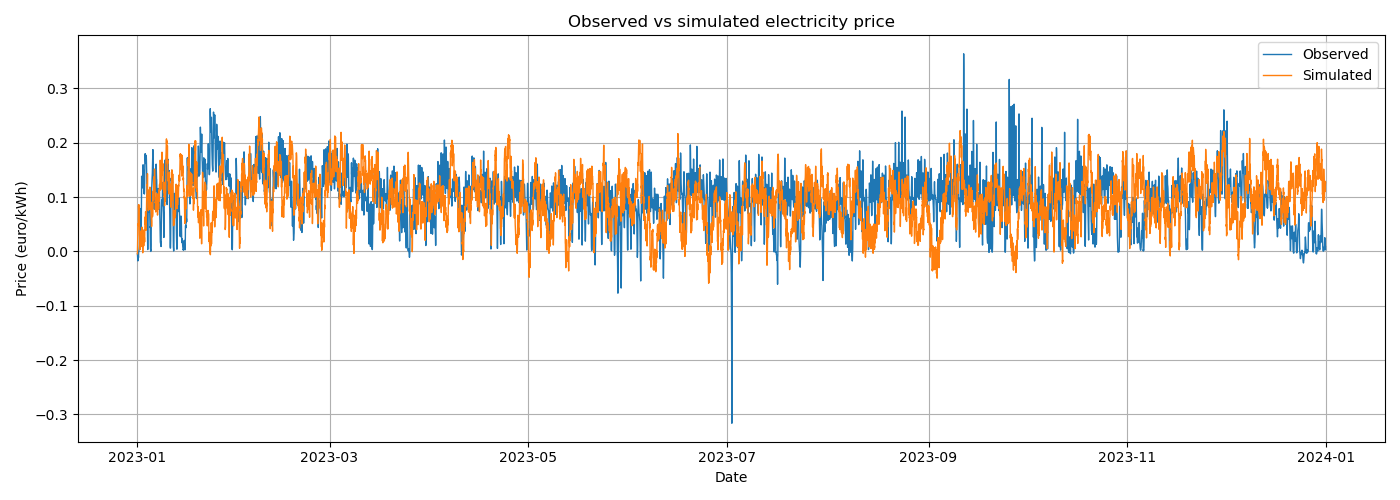}
	\caption{Observed and simulated electricity price in EUR/kWh for 
		Germany over the year 2023, using parameters calibrated as 
		described in Section~\ref{subsec:calib_price}.}
	\label{fig:electricityprice}
\end{figure}

	\section{Derivation of the battery transition~\eqref{eq:TB}}
	\label{appendix:TB}
	\begin{proof}
		Fix a step $[t_n,t_{n+1}]$, a state $b=B(t_n)$ and a constant control $a$. By~\eqref{eq:battery}, $\dot B=-\eta_0B-\frac{a}{B_c}\eta_E(B)$, where $\eta_E=\eta_E^C$ if $a<0$ and $\eta_E=1/\eta_E^D$ if $a\ge0$. Each of the two right-hand terms alone yields an ODE that can be solved in closed form, whereas their sum cannot, since the control term is linear only in the energy-content coordinate of~\eqref{eq:energycontent}. We therefore solve the two ODEs consecutively on $[t_n,t_{n+1}]$ (Lie splitting).
		
		\smallskip\noindent
		The solution of $\dot B^{(1)}=-\eta_0B^{(1)}$, $B^{(1)}(t_n)=b$, is $B^{(1)}(t)=b\,e^{-\eta_0(t-t_n)}$. Its value at the end of the step is the intermediate state
		\[
		\tilde b:=B^{(1)}(t_{n+1})=b\,e^{-\eta_0h_N}.
		\]
		
		\smallskip\noindent
		Let $B^{(2)}$ solve $\dot B^{(2)}=-\frac{a}{B_c}\eta_E(B^{(2)})$ on $[t_n,t_{n+1}]$ with $B^{(2)}(t_n)=\tilde b$; the control acts on the battery already depleted by self-discharge, hence the initial value $\tilde b$ and not $b$. Let $g_a=H_C$ if $a<0$ and $g_a=H_D$ if $a\ge0$. In both cases $g_a'=1/\eta_E$, so that $y(t):=g_a(B^{(2)}(t))$ satisfies
		\[
		\dot y(t)=\frac{\dot B^{(2)}(t)}{\eta_E(B^{(2)}(t))}=-\frac{a}{B_c},
		\qquad\text{that is,}\qquad
		y(t)=g_a(\tilde b)-\frac{a}{B_c}(t-t_n).
		\]
		
		\smallskip\noindent
		Since $g_a'>0$, $g_a$ is strictly increasing and invertible. Evaluating $y$ at $t=t_{n+1}$ and applying $g_a^{-1}$ gives
		\[
		\mathcal T^B(n,x,a):=B^{(2)}(t_{n+1})=g_a^{-1}\Bigl(g_a\bigl(b\,e^{-\eta_0h_N}\bigr)-\frac{a\,h_N}{B_c}\Bigr),
		\]
		which is~\eqref{eq:TB}. For $\eta_0=0$ we have $\tilde b=b$ and this is the exact flow of Lemma~\ref{lem:exactflow}; for $a=0$ it returns $\tilde b$.
		
		\smallskip\noindent
		The argument of $g_a^{-1}$ lies in the range of $g_a$ if and only if $B^{(2)}$ stays in $[\underline b,\overline b]$, which is guaranteed for $a\in\mathcal V(n,x)$ by Proposition~\ref{prop:invariance}; the corresponding conditions are~\eqref{eq:discretebounds}. The splitting differs from the exact solution on a step by a leading commutator term of order $\tfrac12h_N^2\,\eta_0\bigl|\tfrac{a}{B_c}(\eta_E-b\,\eta_E')\bigr|$ (within each branch of $a$), so that the local error is $O(h_N^2)$, the global error over $[0,T]$ is $O(h_N)$, and the splitting error vanishes for $\eta_0=0$.
	\end{proof}

\section{Proofs of propositions and lemmas}
\label{appendix:proofs}
\label{app:trans_op_details}

\subsection{Proof of Proposition~\ref{prop2}}
\label{appendix:prop2}

\begin{proof}
	Since $L$ is an Ornstein--Uhlenbeck process satisfying
	\begin{align}
		dL(t) = \beta_L\bigl(\mu_L(t) - L(t)\bigr)dt
		+ \sigma_L(t)\,dW_L(t),
		\qquad L(0) = l_0 \in \mathcal{L} \subset \mathbb{R},
	\end{align}
	its marginal distribution at time $t$ is Gaussian: $	L(t) \sim \mathcal{N}\!\left(
	\mu_L - e^{-\beta_L t}(\mu_L - l_0),\;
	\frac{\sigma_L^2}{2\beta_L}
	\bigl(1 - e^{-2\beta_L t}\bigr)
	\right).$\\
	Define the standardized variable $Z(t)
	= \frac{L(t) - \bigl(\mu_L - e^{-\beta_L t}(\mu_L - l_0)\bigr)}
	{\dfrac{\sigma_L}{\sqrt{2\beta_L}}
		\sqrt{1 - e^{-2\beta_L t}}},$
	so that $Z(t) \sim \mathcal{N}(0,1)$. Then condition $\mathbb{P}(L(t) < 0) \geq 1 - \delta$ is therefore 
	equivalent to
	\begin{align}
		\mathbb{P}(L(t) < 0)
		&= \mathbb{P}\!\left(
		Z(t) < \frac{-\bigl(\mu_L - e^{-\beta_L t}
			(\mu_L - l_0)\bigr)}
		{\dfrac{\sigma_L}{\sqrt{2\beta_L}}
			\sqrt{1 - e^{-2\beta_L t}}}
		\right) 
		= \Phi\!\left(
		\frac{-\bigl(\mu_L - e^{-\beta_L t}
			(\mu_L - l_0)\bigr)\sqrt{2\beta_L}}
		{\sigma_L\sqrt{1 - e^{-2\beta_L t}}}
		\right) \geq 1 - \delta.
	\end{align}
	Hence the result follows from the application of  $\Phi^{-1}$ to both sides of the inequality and the use of the symmetry relation 
	$\Phi^{-1}(1-\delta) = -\Phi^{-1}(\delta):=\gamma_\delta$.
\end{proof}

\subsection{Proof of Proposition~\ref{prop:invariance}}
\label{appendix:invariance}
\begin{proof}
Let $\tilde b=be^{-\eta_0h_N}\in[\underline b,\overline b]$ and recall $\underline b=0$, so that $H_D(\underline b)=0$.

\emph{(i)} Let $a\in\mathcal V(n,x)$. If $a<0$, then $R_n<0$ and $a\ge\underline a_n(b)$, hence
$H_C(\tilde b)\le H_C(\tilde b)-a h_N/B_c\le H_C(\tilde b)-\underline a_n(b)h_N/B_c=H_C(\overline b)$.
The argument of $g_a^{-1}=H_C^{-1}$ in~\eqref{eq:TB} thus lies in $[H_C(\tilde b),H_C(\overline b)]$, and $\mathcal T^B(n,x,a)\in[\tilde b,\overline b]$. If $a\ge0$, then $a\le\overline a_n(b)$ and
$0=H_D(\underline b)\le H_D(\tilde b)-\overline a_n(b)h_N/B_c\le H_D(\tilde b)-ah_N/B_c\le H_D(\tilde b)$,
so $\mathcal T^B(n,x,a)\in[\underline b,\tilde b]$. In both cases $\mathcal T^B\in[\underline b,\overline b]$.

\emph{(ii)} $H_C,H_D$ are strictly increasing and $C^1$, with derivatives $1/\eta_E^C$ and $\eta_E^D$ that are continuous and positive on $[\underline b,\overline b]$, hence bounded; so $H_C,H_D$ are Lipschitz. Since $b\mapsto\tilde b$ is Lipschitz, $b\mapsto\underline a_n(b)\le0$ and $b\mapsto\overline a_n(b)\ge0$ are Lipschitz, in particular continuous. The endpoints of $\mathcal V(n,x)=[\ell(x),u(x)]$ are
$$\ell(x)=\min\{0,\max\{R_n,\underline a_n(b),-\overline C_{ch}\}\},\qquad u(x)=\max\{0,\min\{R_n,\overline a_n(b),\overline C_{dis}\}\}.$$
Indeed, if $R_n<0$ the inner maximum is $\le0$, and if $R_n\ge0$ it is $\ge0$, so $\ell=0$; symmetrically for $u$ (note $\overline a_n\ge0$, so for $R_n<0$ the inner minimum is $\le R_n<0$). Since $R_n=\exp(\mu_D(t_n)+d)-\mu_P(t_n)(1-e^{l})$ is continuous in $(l,d)$, and locally Lipschitz (Lipschitz on $[-\Lambda,\Lambda]^2$), $\ell$ and $u$ are continuous on $\mathcal K$, and Lipschitz on $[\underline b,\overline b]\times[-\Lambda,\Lambda]^2\times\mathcal F$, as compositions of Lipschitz maps with $\max$ and $\min$. This includes the passage through $R_n=0$. For compact intervals the Hausdorff distance is $d_H(\mathcal V(n,x),\mathcal V(n,y))=\max\{|\ell(x)-\ell(y)|,|u(x)-u(y)|\}$, which gives the continuity and the Lipschitz bound in~(ii). Finally $\ell\le0\le u$, so $\mathcal V(n,x)$ is non-empty and contains $0$.

\emph{(iii)} Let $a$ satisfy the power ratings and the operational requirement (so $a\in[\max(R_n,-\overline C_{ch}),0]$ if $R_n<0$ and $a\in[0,\min(R_n,\overline C_{dis})]$ if $R_n>0$, $a=0$ if $R_n=0$) and $\mathcal T^B\in[\underline b,\overline b]$. If $a<0$, $\mathcal T^B\le\overline b$ requires $H_C(\tilde b)-ah_N/B_c\le H_C(\overline b)$, that is, $a\ge\underline a_n(b)$; if $a>0$, $\mathcal T^B\ge\underline b$ requires $H_D(\tilde b)-ah_N/B_c\ge H_D(\underline b)$, that is, $a\le\overline a_n(b)$. Hence $a\in\mathcal V(n,x)$.
\end{proof}

\subsection{Proof of Lemma~\ref{lem:growth}}
\label{appendix:growth}
\begin{proof}
Let $x=(b,l,d,f)^\top$ and $n\in\{0,\ldots,N-1\}$; there are finitely many $n$, so the maxima over $n$ in the definition of the constants are finite.

\smallskip\noindent
\emph{Running cost.}
The residual demand is $r=\overline D(t_n)-P_V(t_n)$ with $\overline D(t_n)=e^{\mu_D(t_n)+d}\le m_De^{d}$ and $0\le P_V(t_n)\le\max\limits_n\mu_P(t_n)$.
Since $a\in\mathcal V(n,x)\subset[-\overline C_{ch},\overline C_{dis}]$, we have $|a|\le\bar a$, and therefore $|r-a|\le m_De^{d}+A$.
The buying and selling prices satisfy $|F_{\rm buy}|,|F_{\rm sell}|\le|f|+{f_{\max}}-{\iota_{\rm dev}}$.
In~\eqref{eq:runningcost}, at most one of $(r-a)^+$ and $(r-a)^-$ is non-zero, both are bounded by $|r-a|$, and $(r-a-R_{\rm ref})^+\le|r-a|$ because $R_{\rm ref}>0$.
Hence
\[
|\varphi(t_n,x,a)|\le|r-a|\,\bigl(|f|+{f_{\max}}\bigr)+\gamma_{\rm degr}\bar a
\le m_D\,e^{d}|f|+m_D{f_{\max}}\,e^{d}+A\,|f|+A{f_{\max}}+\gamma_{\rm degr}\bar a .
\]
By Young's inequality, $e^{d}|f|\le\tfrac12(e^{2d}+f^2)$, $e^{d}\le\tfrac12(1+e^{2d})$ and $|f|\le\tfrac12(1+f^2)$.
Collecting the coefficients of $1$, $e^{2d}$ and $f^2$ gives $|\varphi(t_n,x,a)|\le {M_1}\,{\Upsilon}(x)$ with ${M_1}$ as in~\eqref{eq:growthconst}.

\smallskip\noindent
\emph{Moment bound.}
By~\eqref{eq:TD}--\eqref{eq:TF}, $D_{n+1}=e^{-\beta_Dh_N}d+\Sigma_D(n)\varepsilon^D$ and $F_{n+1}=e^{-\beta_Fh_N}f+\Sigma_F(n)\varepsilon^F$ with $\varepsilon^D,\varepsilon^F$ standard Gaussian.
For $Z\sim\mathcal N(m,s^2)$ one has $\mathbb E[e^{2Z}]=e^{2m+2s^2}$, hence
\[
\mathbb E\bigl[e^{2D_{n+1}}\bigr]=e^{2e^{-\beta_Dh_N}d+2\Sigma_D(n)^2}\le e^{2\bar\Sigma_D^2}\max\{1,e^{2d}\}\le e^{2\bar\Sigma_D^2}(1+e^{2d}),
\]
where we used $e^{-\beta_Dh_N}\in(0,1)$.
Since $\varepsilon^F$ is centred, $\mathbb E[F_{n+1}^2]=e^{-2\beta_Fh_N}f^2+\Sigma_F(n)^2\le f^2+\bar\Sigma_F^2$.
Consequently
\[
\mathbb E[{\Upsilon}(\mathcal T(n,x,a,\mathcal E_{n+1}))]
\le\bigl(1+e^{2\bar\Sigma_D^2}+\bar\Sigma_F^2\bigr)+e^{2\bar\Sigma_D^2}e^{2d}+f^2\le {M_2}\,{\Upsilon}(x),
\]
because ${M_2}$ dominates the constant term and the coefficients of $e^{2d}$ and $f^2$.
The components $b$ and $l$ do not enter ${\Upsilon}$, so their transitions play no role.

\smallskip\noindent
\emph{Terminal cost.}
$\phi$ depends on $b$ only and, for $b\in[\underline b,\overline b]$, $0\le(H_C(B_{\rm ref})-H_C(b))^+\le H_C(B_{\rm ref})$ and $0\le(H_D(b)-H_D(B_{\rm ref}))^+\le H_D(\overline b)-H_D(B_{\rm ref})$.
So $|\phi(x)|\le {M_T}\le {M_T}{\Upsilon}(x)$, since ${\Upsilon}\ge1$.

\smallskip\noindent
\emph{Local domination.}
Let $M\ge1$ and ${\Upsilon}(x)\le M$, so that $e^{2d}\le M$ and $f^2\le M$.
Since $e^{-\beta_Dh_N}\in(0,1)$, $e^{2D_{n+1}}\le\max\{1,e^{2d}\}\,e^{2\bar\Sigma_D|\varepsilon^D|}\le M\,e^{2\bar\Sigma_D|\varepsilon^D|}$.
Also $F_{n+1}^2\le2f^2+2\bar\Sigma_F^2(\varepsilon^F)^2\le2M+2\bar\Sigma_F^2(\varepsilon^F)^2$.
Hence ${\Upsilon}(\mathcal T(n,x,a,\varepsilon))\le g_M(\varepsilon)$ for all $n$, $a\in\mathcal V(n,x)$ and $\varepsilon\in\mathbb R^3$.
Since $\mathbb E[e^{2\bar\Sigma_D|\varepsilon^D|}]\le2e^{2\bar\Sigma_D^2}<\infty$, we have $\mathbb E[g_M(\mathcal E_{n+1})]<\infty$, uniformly in $n$.
\end{proof}

\subsection{Proof of Proposition~\ref{prop:error}}
\label{appendix:error}
\begin{proof}
	Let $\mathfrak B_n W(x)=\min\limits_{a\in\mathcal V(n,x)}\{\Psi(n,x,a)+e^{-\rho h_N}\mathbb E\bigl[W(\mathcal T(n,x,a,\mathcal E))\bigr]\}$ be the exact Bellman operator and $\widehat{\mathfrak B}_n$ the operator of Algorithm~\ref{alg:backward_quantization}. Since $\widehat{\mathfrak B}_n$ uses $W$ only through nodal values with non-negative weights summing to one, it is monotone and $\widehat{\mathfrak B}_n(W+c)=\widehat{\mathfrak B}_nW+e^{-\rho h_N}c$ for constants $c$. Hence $W\le W'+\|W-W'\|_\infty$ implies $\widehat{\mathfrak B}_nW\le\widehat{\mathfrak B}_nW'+e^{-\rho h_N}\|W-W'\|_\infty$, so $\widehat{\mathfrak B}_n$ is a contraction of modulus $e^{-\rho h_N}$ in the sup norm on $\widetilde{\mathcal X}$ (Blackwell's sufficient conditions~\cite[Theorem ~5]{blackwell1965discounted}, \cite[Proposition ~6.2.4]{puterman1994markov}). With $e_n=\max\limits_{x\in\widetilde{\mathcal X}}|V(n,x)-\widehat V(n,x)|$ and $e_N=0$,
	$$e_n\le\|\mathfrak B_nV(n+1,\cdot)-\widehat{\mathfrak B}_nV(n+1,\cdot)\|_{\infty,\widetilde{\mathcal X}}+e^{-\rho h_N}e_{n+1}=:{\epsilon_n}+e^{-\rho h_N}e_{n+1},$$
	so that $e_n\le\sum_{k=n}^{N-1}e^{-\rho(k-n)h_N}{\epsilon_k}$. It remains to show ${\epsilon_k}\le{\epsilon_{\rm exp}}+{\epsilon_{\rm grid}}+{\epsilon_{\rm act}}+\tau_k$, which gives~\eqref{eq:err_bound}.
	
	Fix $k$ and a node $x\in\widetilde{\mathcal X}$, and let $W=V(k+1,\cdot)$, so that $[W]_{\rm Lip}\le {\mathfrak L}$ (Assumption~\ref{assum:lip}) and $|W|\le {V_{\max}}$ on $\overline{\mathcal X}$ (definition of ${V_{\max}}$). Let $\overline W:=W\circ\Pi$. Since $\Pi$ is $1$-Lipschitz, $[\overline W]_{\rm Lip}\le {\mathfrak L}$ and $|\overline W|\le {V_{\max}}$ everywhere. The nearest-node projection satisfies $\mathrm{Proj}=\mathrm{Proj}\circ\Pi$, since the extreme grid nodes coincide with the endpoints of the box.
	
	For $a\in\mathcal V(k,x)$ let
	$$g(a)=\Psi(k,x,a)+e^{-\rho h_N}\mathbb E\bigl[W(\mathcal T(k,x,a,\mathcal E))\bigr].$$
	Further, let $\overline g$ be the same with $\overline W$ and let $\widehat g$ be the approximation computed by Algorithm~\ref{alg:backward_quantization}. We use $e^{-\rho h_N}\le1$ and bound the four error sources separately, following the standard approach of~\cite{whitt1978approximations} (contraction and one-step errors) and~\cite{bally2003quantization,pages2004optimal} (propagation of quantization errors through the dynamic programming recursion).
	\begingroup
	\renewcommand{\labelenumi}{(\alph{enumi})}
	\begin{enumerate}
		\item \emph{Tail.} $W=\overline W$ on $\overline{\mathcal X}$, so $\sup\limits_a|g-\overline g|\le\tau_k$ by~\eqref{eq:tau}. On $\{\mathcal T\notin\overline{\mathcal X}\}$, $|W-\overline W|\le|W|+{V_{\max}}$. If $|V|\le {V_{\max}}$ this gives $\tau_k\le2{V_{\max}}\pi_k$. In general, Lemma~\ref{lem:growth} and backward induction give $|V|\le {\bar{M}}{\Upsilon}$. The Cauchy--Schwarz inequality then yields~\eqref{eq:tau_bound}. Moreover $S_k<\infty$, since ${\Upsilon}^2\le3(1+e^{4d}+f^4)$ and $\mathbb E\bigl[e^{4D_{k+1}}\bigr]=e^{4e^{-\beta_Dh_N}d+8\Sigma_D(k)^2}$ is bounded on the compact set $\widetilde{\mathcal X}$.
		\item \emph{Noise.} $\mathcal T^L,\mathcal T^D$ are affine in the noise with slopes $\le{\bar\Sigma}$ and $\mathcal T^B$ does not depend on it, so $[\overline W\circ\mathcal T(k,x,a,\cdot)]_{\rm Lip}\le {\mathfrak L}{\bar\Sigma}$. With $\mathbb E\|\mathcal E-\widehat{\mathcal E}\|\le\|\mathcal E-\widehat{\mathcal E}\|_2=e_{2,N_q}$ (see~\cite{pages1998space}), $\bigl|\mathbb E\bigl[\overline W(\mathcal T(\mathcal E))\bigr]-\mathbb E\bigl[\overline W(\mathcal T(\widehat{\mathcal E}))\bigr]\bigr|\le {\mathfrak L}{\bar\Sigma}\,e_{2,N_q}={\epsilon_{\rm exp}}$, see~\eqref{eq:eps}. \\For the Markov chain scheme, the Voronoi cells of $\widetilde{\mathcal L}\times\widetilde{\mathcal D}$ coincide with the level sets of $\mathrm{Proj}$, so the cell-mass expectation equals $\mathbb E[\overline W(b',\mathrm{Proj}(L_{k+1},D_{k+1}))]$ under the exact noise and ${\epsilon_{\rm exp}}=0$.
		\item \emph{Grid.} Both schemes evaluate $\overline W$ at $y=(b',l',d')$ through the linear interpolation in $b$ of the values $\overline W(b_m,\mathrm{Proj}(l',d'))$ (averaged against the quantized noise or the exact noise, respectively). The projection moves $(l',d')$ by at most $\Delta_{\rm grid}$, which costs at most ${\mathfrak L}\Delta_{\rm grid}$. The interpolation with weights $\omega,1-\omega$ costs at most $2{\mathfrak L}\omega(1-\omega)\Delta b\le\tfrac12{\mathfrak L}\Delta b$. Combining this with~(b) via the triangle inequality gives $\sup\limits_a|\overline g-\widehat g|\le{\epsilon_{\rm exp}}+{\epsilon_{\rm grid}}$ with ${\epsilon_{\rm grid}}$ as in~\eqref{eq:eps}.
		\item \emph{Action grid.} $\overline g$ is Lipschitz in $a$ with constant ${\mathfrak L_a}$, since $\mathcal T^L,\mathcal T^D$ do not depend on $a$. Every point of $\mathcal V(k,x)$ lies within ${\Delta_a}$ of $\widetilde{\mathcal V}(k,x)$, hence $0\le\min\limits_{\widetilde{\mathcal V}}\overline g-\min\limits_{\mathcal V}\overline g\le {\mathfrak L_a}{\Delta_a}={\epsilon_{\rm act}}$, see~\eqref{eq:eps}.
	\end{enumerate}
	\endgroup
	Since $\mathfrak B_kW(x)=\min\limits_{\mathcal V}g$ and $\widehat{\mathfrak B}_kW(x)=\min\limits_{\widetilde{\mathcal V}}\widehat g$, the triangle inequality and (a)--(d) give ${\epsilon_k}\le\tau_k+{\epsilon_{\rm act}}+{\epsilon_{\rm exp}}+{\epsilon_{\rm grid}}$. Inserting this in the recursion for $e_n$ gives~\eqref{eq:err_bound}.
\end{proof}

\end{document}